\documentclass[reqno,11pt]{amsart}
\usepackage{amssymb}
\usepackage{amsmath}
\usepackage{amsthm}
\usepackage[usenames]{color}
\usepackage{graphicx}
\usepackage{cite}
\usepackage{bbm}
\allowdisplaybreaks[4]
\usepackage{verbatim}

\usepackage[colorlinks,linkcolor=blue,anchorcolor=black,citecolor=red]{hyperref}
\usepackage[margin=1.1in]{geometry} 
\usepackage{hyperref}
\usepackage{marginnote}
\usepackage{mathrsfs}
\usepackage{color}

\newtheorem{thm}{Theorem}[section]

\newtheorem{lem}[thm]{Lemma}
\newtheorem{prop}[thm]{Proposition}
\newtheorem{rem}{Remark}[section]

\numberwithin{equation}{section}

\newcommand{\vertiii}[1]{{\left\vert\kern-0.25ex\left\vert\kern-0.25ex\left\vert #1
		\right\vert\kern-0.25ex\right\vert\kern-0.25ex\right\vert}}

\makeatletter
\@namedef{subjclassname@2020}{%
	\textup{2020} Mathematics Subject Classification}
\makeatother

\begin{document}

\title[Navier-Stokes limit of 3D exterior Boltzmann flows] 
{Macroscopic Lorentz estimates with application to the Navier-Stokes limit of 3D exterior kinetic gas flows}

 \author[H. Dong]{Hongjie Dong}
\address[HJD]{Division of Applied Mathematics, Brown University, Providence, USA} 
\email{hongjie\_dong@brown.edu}
 
\author[J. Ni] {Jinkai Ni}
\address[JKN]{Department of Applied Mathematics, The Hong Kong Polytechnic University, Hong Kong}
\email{jinkaini123@gmail.com}

\author[Z. Zhang]{Zhu Zhang}
\address[ZZ]{Department of Applied Mathematics, The Hong Kong Polytechnic University, Hong Kong}
\email{zhuama.zhang@polyu.edu.hk}

\begin{abstract}
Consider a rarefied gas in the exterior of a smooth obstacle $\Omega\subset\mathbb{R}^3$, with the flow driven by a small tangential wall velocity and at rest in the far field. For small mean-free paths, we construct a unique nonnegative solution to the Boltzmann equation and prove its convergence to the corresponding Navier-Stokes flow in $L^{p}(\Omega^c\times \mathbb{R}^3)$, for $3<p\leq 6,$ as the mean free paths tend to zero. The main difficulty is that the spatial $L^3$-bound, which is critical for controlling both the nonlinear collision terms and the error in the Navier-Stokes approximation, is absent due to the slow decay of the flow at scaling critical rate $|x|^{-1}$. To overcome this criticality, we establish a new endpoint estimate for the kinetic remainder in the Lorentz space $L^{3,\infty}\cap L^{6,2}$.

\end{abstract}

\date{\today}
	

\maketitle
\thispagestyle{empty}

\tableofcontents
\section{Introduction and main results}

\subsection{Background}
Let 
$\Omega\subset\mathbb R^3$ be a $C^{2,\alpha}$ $(0<\alpha<1)$ bounded domain with a connected complement $\Omega^c=\mathbb R^3\setminus\overline\Omega$.  Consider a rarefied gas around this obstacle and let $F(t,x,v)\geq 0$ be its density 
distribution function with position $x\in \Omega^c$ and velocity $v\in \mathbb R^3$. The motion of this rarefied gas is governed by the stationary Boltzmann equation:
\begin{align}
v\cdot\nabla_x F=\frac{1}{\varepsilon} Q(F,F),\quad\text{in}\,\,\Omega^c\times \mathbb{R}^3.  \label{I1}
\end{align}
Here $\varepsilon>0$ is the Knudsen number,  proportional to the mean-free path. In this paper, we consider the regime $0<\varepsilon\ll 1$. The Boltzmann collision operator on the right-hand side of \eqref{I1} takes the following bilinear form:
\begin{align*} 
 Q(F,G)(v)
 =
 \int_{\mathbb R^3}\int_{\mathbb S^2}
 |(v-v_*)\cdot\omega|
 \big[
 F(v')G(v_*')-F(v)G(v_*)
 \big]
 \,{\rm d}\omega\,{\rm d}v_*=Q^{+}(F,G)-Q^{-}(F,G),
\end{align*}
where the post-collision velocity pair $(v',v_*')$ is determined by the pre-collision pair $(v,v_*)$ in terms of the relation:
\begin{align*}
v^\prime=v-[(v-v_*)\cdot\omega]\omega,\quad v_{*}^\prime= v_{*}   +[(v-v_{*})\cdot\omega]\omega,\quad \omega\in \mathbb{S}^2.
\end{align*}

We assume that the rarefied gas is at rest in the far-field, namely,
\begin{align}
\lim_{|x|\rightarrow\infty}F(x,v)=\mu(v)=\frac{1}{(2\pi)^{\frac32}}e^{-\frac{|v|^2}{2}}.\label{far}
\end{align}

Let $n(x)$ be the normal vector on $\partial\Omega$, pointing into $\Omega$. We introduce the phase boundary
$\gamma=\partial\Omega\times\mathbb R^3
=\gamma_+\cup\gamma_-\cup\gamma_0$, where
\begin{align*}
 \gamma_\pm
 =
 \big\{(x,v)\in\gamma:\ \pm n(x)\cdot v>0\big\},
 \qquad
 \gamma_0=
 \big\{(x,v)\in\gamma:\ n(x)\cdot v=0\big\}.
\end{align*}
On the incoming boundary, $F$ satisfies the diffuse reflection
condition:
\begin{align}
 F(x,v)|_{\gamma_-}
 =
 M^w(x,v)
 \int_{n(x)\cdot v'>0}
 F(x,v')\,\{n(x)\cdot v'\}\,{\rm d}v'.\label{BC}
\end{align}
Here $M^w(x,v)$ is a wall Maxwellian with a rescaled boundary velocity $u_b=u_b(x)\not\equiv0$:\begin{align*} 
 M^w(x,v)
 =
\sqrt{2\pi} \mu(v-\varepsilon u_b(x))=\frac1{2\pi}
 \exp\bigg\{-\frac{|v-\varepsilon u_b(x)|^2}{2}\bigg\}.
\end{align*}
We assume that the rarefied gas is driven by a tangential wall motion, namely,
\begin{align}
u_b\cdot n=0\qquad \text{on}~~ \partial \Omega.\label{BC1}
\end{align}
Thanks to \eqref{BC1}, the wall Maxwellian $M^w$ satisfies the normalization condition:
\begin{align*}
 \sqrt{2\pi}
 \int_{\pm n(x)\cdot v>0}
 M^w(x,v)|n(x)\cdot v|\,{\rm d}v
 =1.
\end{align*}

The hydrodynamic limit is a fundamental problem in the kinetic theory, which aims to rigorously establish the connection between the Boltzmann equation and various macroscopic fluid models. In the diffusive scaling, solutions of the Boltzmann equation are expected to converge to those of Navier-Stokes equations. Over the past decades, there are extensive studies on the rigorous justification of this limit, either through the truncated Hilbert expansion \cite{BU-M3AS-1991,DEL-CPAM-1989,Gy-CPAM-2006,GJJ-2010-CPAM}, or
within the framework of the Diperna-Lions' renormalized solutions; see \cite{BGL-CPAM-1993,GS-IM-2004,JM-CPAM-2017,MS-CPAM-2003,LM1-2021,LM2-2021}.  In the presence of physical boundaries, the entropy production alone is generally not sufficient to control the stationary flows. In slab geometries, Esposito, Lebowitz, and Marra \cite{ELM-CMP-1994} justified the Navier-Stokes limit of the 1D stationary Boltzmann equation. In channels with suitable symmetries, Arkeryd, Esposito, Marra and Nouri \cite{AEMN-2010} applied the Fourier analysis to construct the Boltzmann solution near bifurcation profiles of Navier-Stokes flow. For general bounded domains where the Fourier method is no longer directly applicable, Guo   \cite{Gy-2010-ARMA} developed an $L^p-L^\infty$ framework for the Boltzmann equation. This technique turns out to be an efficient tool in the study of hydrodynamic limit problems with boundaries, including the stability and Navier-Stokes limit of stationary solutions \cite{EGKM-2013-CMP,EGKM-2018-AnnPDE} in the bounded domain, boundary layers \cite{GW-ARMA-2017,W}, and the ghost effect \cite{EGMW-CPAM}. Recently, there are many interesting works on hydrodynamic limit in the high-Reynolds-number regime, where the limiting fluid flows exhibit singular structures/singular dependence on the Knudsen number. In this direction, we refer to studies of shock waves \cite{Y}, inviscid limits \cite{JK-2021,KL}, Hilbert expansion involving Prandtl layers \cite{KN2} and point-vortex dynamics \cite{KN1}.  For the diffusive limit toward large-data Navier-Stokes solutions, we refer to \cite{GT,CGT}. We also refer to \cite{CDH} for the study the boundary value problem of Boltzmann equation based on the Fredholm alternative approach.

\begin{comment}
Our kinetic boundary-value problem is
\begin{equation}\label{I1}\left\{
\begin{aligned}
&v\cdot\nabla_xF^\varepsilon=\varepsilon^{-1}Q(F^\varepsilon,F^\varepsilon), \qquad\qquad\qquad\qquad\qquad\qquad\,  (x,v)\in \Omega^c\times\mathbb R^3,\\
& F^\varepsilon(x,v)=M^\omega(x,v)
        \int_{n(x)\cdot  \omega>0}F^\varepsilon(x, \omega)n(x)\cdot  \omega\, {\rm d} \omega,
       \qquad (x,v)\in\gamma_-,\\
& F^\varepsilon\rightarrow\mu, \qquad \qquad \qquad \qquad \qquad \qquad \qquad \qquad \qquad \qquad |x|\rightarrow\infty.
\end{aligned}\right.
\end{equation}
where  $\varepsilon>0$ is the Knudsen number.
\end{comment}

In this paper, we consider the hydrodynamic limit $\varepsilon\rightarrow 0^+$ of the exterior Boltzmann flow \eqref{I1}, supplemented with the far field condition \eqref{far} and boundary condition \eqref{BC}. In this limit, the Boltzmann solution is expected to converge to that of incompressible Navier-Stokes system:
\begin{equation}\label{DLNG1.3}
 \left\{
 \begin{aligned}
& u\cdot\nabla u+\nabla p
 =
 \mathfrak v\Delta u,
 \qquad
 \nabla\cdot u=0,
 \qquad\qquad x\in\Omega^c,
 \\
& u|_{\partial\Omega}
 =
 u_b,
 \\
& u(x)
 \longrightarrow0,
\qquad\qquad\qquad\qquad\qquad\qquad\qquad|x|\longrightarrow\infty.
 \end{aligned}
 \right.
\end{equation}

The mathematical theory for the exterior Navier-Stokes flow \eqref{DLNG1.3} has a very long history, beginning with the seminal work of Leray \cite{L1933}, who constructed a weak solution with finite energy. When $u_b\ll 1$, Finn \cite{F} established the existence, uniqueness and $O(|x|^{-1})$ decay of solution. Subsequent studies are devoted to the well-posedness theory within the scaling critical framework. In this direction,  Borchers-Miyakawa \cite{BM-ACTA-1995} studied the existence and dynamical stability of stationary solution $u$ in the class $|u(x)|\lesssim C|x|^{-1}$ and $|\nabla u(x)|\lesssim C|x|^{-2}$. Kozono and Yamazaki \cite{HY-Math ann-1998} established the well-posedness of stationary solution in the Lorentz space $L^{3,\infty}$. Korolev and \v{S}ver\'ak \cite{KS-2011} studied the large $x$ asymptotic of \eqref{DLNG1.3} to the famous Landau solution. Kaneko, Kozono and Shimizu \cite{KKS-2019} considered the stationary problem within the critical Besov framework in the whole space $\mathbb{R}^n$. In two dimensions, Hillairet and Wittwer \cite{HW} constructed the stationary solution with large circulation near the boundary, Maekawa \cite{Mae2017} established the asymptotic stability of small circular flows under $L^2$-perturbations, Maekawa and Tsurumi \cite{MT2023} constructed the stationary solution around the small circular flow in the whole space $\mathbb{R}^2$, 
and Fujii \cite{Fu} proved the ill-posedness of steady problem in the scaling-critical Besov spaces. The case of $u_\infty\neq 0$ and flows around rotating obstacles have been also extensively studied. For a comprehensive review of these topics, we refer to the monograph \cite{Galdi-Book-2011} by Galdi and the survey paper by Hishida \cite{H2018}. 

Although the exterior-domain problems have been extensively studied in the community of fluid mechanics, their kinetic counterparts are much less understood. The first result in this direction was established by Ukai and Asano \cite{UA-ARMA-1983,UA-PRIMS-1986} who investigated the existence and dynamical stability of steady solutions to the Boltzmann equation for a fixed Knudsen number. Ukai, Yang and Zhao \cite{UYZ-DCDS-2009,UYZ-CPAA-2009} extended the analysis to the case of sufficiently small temperature variations. Dong, Yang and Zhong \cite{DYZ} investigated the corresponding exterior-domain problem for the linearized Vlasov-Poisson-Boltzmann equation. Esposito, Guo and Marra \cite{EGM-2018-CMP} established the diffusive limit to the steady incompressible Navier-Stokes equations, while the corresponding time-dependent problem was investigated by Guo and Jung \cite{GJ-2024} and Jung \cite{JJ2025}. Very recently, Kim and Lee \cite{KLe} studied the local-in-time regularity of the solution with the specular reflection boundary condition.

It is worth stressing that the aforementioned results of exterior Boltzmann flows were established for a {\it non-zero} macroscopic velocity $u_\infty\neq 0$ prescribed at infinity, except for \cite{JJ2025} and \cite{KLe} where time-dependent problem with $u_b=0$ and specular reflection on the boundary were studied respectively (In these two cases, no stationary motion forms). Indeed, at the fluid level, a non-zero far field leads to favourable low-frequency estimates for the Oseen operator, which can be used to construct the steady solution of 3D Boltzmann equation in $L^p$-space with $p>2$ around the far-field Maxwellian $\mu_{u_\infty}$; see \cite{EGM-2018-CMP}.  Note that the case $u_\infty=0$ studied in this work has additional challenges since the Oseen operator reduces to the Stokes operator. In this setting, the $L^3(\Omega^c)$-space, which is essential for controlling the nonlinear terms of the Boltzmann equation, becomes critical. Moreover, as established in  \cite{F,BM-ACTA-1995,KS-2011}, the solution exhibits a scaling critical decay $u\sim O(|x|^{-1})$, which makes the error estimates in the Navier-Stokes limit more delicate. To overcome this criticality, we establish a macroscopic $L^{3,\infty}-L^{6,2}$ estimate and rigorously justify the diffusive limit to the Kozono-Yamazaki solution \cite{HY-Math ann-1998} from Boltzmann theory.

Before stating our main result, we present some notations and basic facts on the linearized collision and boundary operators. Associated with the far-field Maxwellian $\mu(v)$, we introduce the linearized collision operator $L$:
\begin{align}
Lf=-\frac{1}{\sqrt{\mu}}\left\{Q(\mu,\sqrt{\mu}f)+Q(\sqrt{\mu}f,\mu)\right\}.\nonumber
\end{align}
It is well-known that $L$ is a self-adjoint and nonnegative definite operator in $L^2_v(\mathbb{R}^3)$,  with a five-dimensional kernel
$$
\text{Ker}\,L=\text{span}\,\{\psi_0,\cdots \psi_4\},
$$
where $\{\psi_i(v)\}_{i=0}^4$ is the normal basis of $\text{Ker}\,L$ defined by
\begin{align}
\psi_0=(2\pi)^{-\frac14}\sqrt{\mu},~~\psi_i=(2\pi)^{-\frac14}v_i\sqrt{\mu},\,i=1,2,3,\,~~\psi_4=\frac{(2\pi)^{-\frac14}}{\sqrt{6}}(|v|^2-3)\sqrt{\mu}.\nonumber
\end{align}
For any $f\in L^{2}_v(\mathbb{R}^3)$, we denote by $\mathbf Pf$ the macroscopic projection of $f$ onto $\text{Ker}\,L$, namely,
$$
\mathbf{P}f:=\sum_{i=0}^4\langle f,\psi_i\rangle\psi_i,
$$
where $\langle\cdot,\cdot\rangle$ represents the standard inner product in $L^2(\mathbb{R}^3)$. The microscopic part of $f$ is denoted by $\{\mathbf I-\mathbf P\}f$. For any $f=f(x,v)$ and any spatial norm $\|\cdot\|_{\mathcal Y_x}$, we define
$$
\|\mathbf Pf\|_{\mathcal Y_x}:=\sum_{i=0}^4\|\langle f,\psi_i\rangle\|_{\mathcal Y_x}.
$$

For any function $f$ defined on the phase boundary $\partial\Omega\times\mathbb{R}^3$, we introduce the mapping:
\begin{align}
  P_\gamma f&\,:=\sqrt{2\pi \mu}\,Z_{\gamma_+}(f),\label{p_gamma}
\end{align}
where $Z_{\gamma_\pm}(f)(x)$ being the outgoing/incoming flux of $f$ at $x\in \partial \Omega$:
\begin{align}%\label{z_gamma}
 Z_{\gamma_\pm}(f)(x)
  =\int_{\pm n(x)\cdot v>0}
       f(x,v)\sqrt\mu(v)|n(x)\cdot v|\,{\rm d}v.\nonumber
\end{align}
We also define 
\begin{align}\label{p_gammau}
P_\gamma^u f&\,=\sqrt{\frac{2\pi}{\mu}}M^u(x,v)\,Z_{\gamma_+}(f).
\end{align}

Fix a velocity weight function 
\begin{align}
w(v)=(1+|v|^2)^{\frac{\beta'}{2}}e^{\beta|v|^2},\label{weight}
\end{align}
 where $\beta'>0$ and $0<\beta\ll \frac14$. We introduce the solution norm $\|\cdot\|_{\mathcal X}$:
\begin{align}\label{f-norm}
\|f\|_{\mathcal X}=&\,
 \varepsilon^{-1}\|\{\mathbf I-\mathbf P\}f\|_\nu
 +\varepsilon^{-1/2}|(1-P_\gamma)f|_{2,+} +\|\mathbf Pf\|_{ L^{6,2} }+\sqrt\varepsilon\|\mathbf Pf\|_{ L^{3,\infty} }
 +\sqrt\varepsilon\|w f\|_\infty.
\end{align}

\subsection{Main results}
Denote $\mathbb{Y}:=W^{2,\infty}(\Omega^c)\times W^{1,\infty}(\Omega^c)$. Let $(u,p)$ be a small solution to the Navier-Stokes system \eqref{DLNG1.3} with the following critical integrability:
\begin{align}\label{Yns}
\mathbb{Y}_{\text{NS}}:=\{(u,p)\in \mathbb{Y} \mid u\in L^{3,\infty}(\Omega^c),(\nabla u,p)\in L^{3/2,\infty}(\Omega^c),(\nabla^2u,\nabla p)\in L^{6/5,2}(\Omega^c)\}.
\end{align}
The well-posedness of \eqref{DLNG1.3} in  $\mathbb{Y}_{\text{NS}}$ is established in Propositions \ref{LA.1} and \ref{LA.4}. Let $f_2$ be the higher-order correction defined in \eqref{G7.3}. Our result now reads:
\begin{thm}\label{T1.1}
Let
  $u_b\in C^{2,\alpha}(\partial\Omega;\mathbb R^3)$ with $\alpha\in (0,1)$, and $u_b\cdot n=0$. Set $$\delta:=\|u_b\|_{C^{2,\alpha}(\partial\Omega)}.$$ There exists a positive constant $\delta_0$ such that, whenever $0<\delta\leq\delta_0$ and $\varepsilon>0$ is suffciently small, the Boltzmann equation \eqref{I1}, subject to the far field condition \eqref{far} and boundary condition \eqref{BC} admits a unique nonnegative mild solution $F^{\varepsilon}$ of the form
\begin{align*}
 F^\varepsilon(x,v)
 =&\,
 \mu(v)+\varepsilon\mu(v)(u\cdot v)+
 \sqrt{\mu(v)}
 \left(\varepsilon^2f_2(x,v)
 +\varepsilon^{\frac{3}{2}} f_R^\varepsilon(x,v)
 \right).
\end{align*}
Here the remainder $f_R^\varepsilon(x,v)$ satisfies the following uniform estimate:
\begin{align}\label{LNZT1.4}
\|f_R^\varepsilon\|_{\mathcal{X}}
 \leq C\delta.
\end{align}
Moreover, for any $3<p\leq 6$, it holds that
\begin{align} \label{LNZT1.5}
 \left\|
 \frac{F^\varepsilon-\mu}{\varepsilon\sqrt\mu}
 -\sqrt\mu(u\cdot v)
 \right\|_{L^p(\Omega^c\times\mathbb R^3)}
 \leq C\delta\varepsilon^{\frac{p-3}{p}}.
\end{align}
\end{thm}
\begin{rem}
From \eqref{LNZT1.4} and the following interpolation
$$\|\nu^{\frac12}\{\mathbf I-\mathbf P\}f_R^\varepsilon\|_{L^{3,\infty}}\lesssim \|\nu^{1/2}\{\mathbf I-\mathbf P\}f_R^\varepsilon\|_{3}\lesssim \|\nu^{1/2}\{\mathbf I-\mathbf P\}f_R^\varepsilon\|_{2}^{2/3}\|wf_R^\varepsilon\|_{\infty}^{1/3}\lesssim \sqrt{\varepsilon}\|f_R^\varepsilon\|_{\mathcal X}\lesssim \sqrt{\varepsilon},
$$
we can obtain the Lorentz estimate $\sqrt{\varepsilon}\|f_R^\varepsilon\|_{L^{3,\infty}}\lesssim 1$ for the remainder $f_R^\varepsilon$. This bound captures the scale-critical decay rate $O(|x|^{-1})$.
\end{rem}
\begin{rem}
The end-point $L^{3,\infty}$ bound for $\mathbf Pf_R^\varepsilon$ is essential for closing the estimates in our problem. In fact, the sole $L^p$-estimate with $p>3$ is not sufficient for controlling either the nonlinear collision term or the error term generated by Navier-Stokes approximation; see \eqref{non1}--\eqref{err2} for the preliminary analysis.
\end{rem}

\begin{rem}
	It is proven by Kozono and Yamazaki \cite{HY-Math ann-1998} that the exterior Navier-Stokes flow \eqref{DLNG1.3} is well-posed in a larger space $\mathbb{Y}_{\rm L}\supset \mathbb{Y}_{\rm NS}$, where  
	\begin{align}
	\mathbb{Y}_{\rm L}:=\left(\dot H^1_{3/2,\infty}(\Omega^c)\times L^{3/2,\infty}(\Omega^c)\right)\cap \left(\dot H^1(\Omega^c)\times L^2(\Omega^c)\right),\label{KYsol}
	\end{align}
for Dirichlet data $u_b=0$ and a suitable class of external forces. In our problem, to construct the Navier-Stokes approximation, we need to improve the regularity (but keep the same critical integrability) such that $(u,p)\in \mathbb{Y}_{\rm NS}$. This can be achieved under the condition $\|u_b\|_{C^{2,\alpha}(\Omega^c)}\ll 1$.
\end{rem}

\begin{rem}
Even though we consider diffusive limit $\varepsilon\ll 1$  in this paper, we believe that our approach could also work in the regime $\varepsilon \sim 1$, provided that $\|u_b\|_{C^{2,\alpha}(\partial \Omega)}$ is sufficiently small.
\end{rem}

In sections \ref{sec3}-\ref{sec5}, we study the following linear problem:
\begin{equation}\label{linear problem}\left\{
\begin{aligned}
& v\cdot\nabla f+\varepsilon^{-1}Lf=g,\qquad\qquad \,\,(x,v)\in\Omega^c,\\
&f|_{\gamma_-}=P_\gamma f+\sqrt\varepsilon R,\\
&  \lim_{|x|\rightarrow\infty} f=0.
\end{aligned}\right.
\end{equation}
Here $P_\gamma$ is the boundary operator defined in \eqref{p_gamma}, $g$ and $R$ are respectively inhomogeneous source terms in the bulk and on the boundary. For the solvability of \eqref{linear problem}, we have the following result.
\begin{thm} \label{Th linear}
 If $0<\varepsilon\ll 1$, there exists a unique  solution $f\in \mathcal{X}$
to the linear problem  \eqref{linear problem} satisfying
\begin{align} \label{Th ineq} 
\|f\|_{\mathcal{X}}^2
 \lesssim \mathcal M(g,R),
\end{align}
where
\begin{align}\label{Th defn} 
  \mathcal M(g,R)
 =&\,
 \|\nu^{-\frac12}g\|_{L_v^2(L^2_{x})}^2
 +
 \varepsilon
 \|\nu^{-\frac12}g\|_{L_{v}^2(L_{x}^{3/2,\infty})}^2
 +
 \varepsilon^3\|\nu^{-1}wg\|_\infty^2
 +\varepsilon|wR|_{\infty,-}^2
 +
 |R|_{2,-}^2\nonumber\\
 &
 +
 \varepsilon^{-2} 
 \|\mathbf Pg\|_{L^{6/5,2}}^2
  +
 \varepsilon^{-1}
 \|\mathbf{1}_{\Omega^c}\mathbf Pg\|_{\dot B^{-3/2}_{2,\infty}}^2
 +
 \varepsilon^{-1} 
 \|Z_{\gamma_-}(R)\|_{L^2(\partial\Omega)}^2.
\end{align}    
\end{thm}

\subsection{Challenges and proof strategies}

\begin{itemize}

\item[(a)] \underline{\bf  $u_{\infty}=0$ versus $u_{\infty}\neq 0$:} If the rarefied gas flow has a non-zero macroscopic velocity $u_\infty\neq 0$ at infinity, then in low-frequency regime, the macroscopic part of the solution behaves like the Oseen flow:
\begin{align}
u_{\infty}\cdot \nabla u+\nabla_xp-\Delta u=0,~~\nabla\cdot u=0.\nonumber%\label{oseen}
\end{align}
The corresponding Oseen solver is 
\begin{align}
\widehat{\mathfrak{S}}_{\text{Oseen}}(k):=\frac{\widehat{\Pi}(k)}{|k|^2+ik\cdot u_\infty}, \nonumber
%\label{oseens}
\end{align}
where $\widehat{\Pi}(k)=I-\frac{k\otimes k}{|k|^2}$ is the Leray projection. If $u_{\infty}\neq 0$, then $\mathfrak{S}_{\text{Oseen}}$ is bounded operator $L^1(\Omega^c)\rightarrow L^p(\Omega^c)$ for $p>2$; see \cite{Galdi-Book-2011}. Using this key feature, Esposito, Guo and Marra \cite{EGM-2018-CMP} are able to establish an $L^3$-estimate on $\mathbf Pf$, which is essential for closing the nonlinear iteration.

When $u_\infty=0$, the Oseen solver reduces to the Stokes solver:
\begin{align}
\widehat{\mathfrak{S}}_{\text{Stokes}}(k):=\frac{\widehat{\Pi}(k)}{|k|^2},\nonumber
%\label{stokes}
\end{align}
which is not in $L^{3/2}_{\text{loc}}$. Therefore, the crucial $L^3$ estimate in \cite{EGM-2018-CMP} cannot survive when $u_\infty=0$. To overcome this, we observe that $\widehat{\mathfrak{S}}_{\text{Stokes}}(k)$ is bounded in $L^{3/2,\infty}$, which allows us to gain an end-point integrability of $\mathbf Pf$ in $L^{3,\infty}$.  \\

\item[(b)] \underline{\bf Why $L^{3,\infty}$-estimate is important?} The criticalities of this weak-$L^3$ estimate are threefold: (b1). This space captures the scale-critical decay $O(|x|^{-1})$ of the Navier-Stokes solution, as established in \cite{F,BM-ACTA-1995,KS-2011};  (b2). $L^{3,\infty}$ is critical for closing the quadratic nonlinearity (Note that nonlinear term in Boltzmann equation is in the form of $f^2$ instead of $|f\nabla f|$ as in Navier-Stokes equation). Even though the Stokes solver ${\mathfrak{S}}_{\text{Stokes}}$ satisfies an $L^p$-estimate with $p>3$, such a bound is not sufficient to control the nonlinear term in \eqref{G7.25}. In fact, using the Hausdoff-Young's inequality and $L^p$-estimate of Stokes solver, we can only produce the following estimate (The microscopic feature of $\Gamma(\cdot,\cdot)$ can gain an $|k|$ at low frequency):
\begin{align}
\qquad\|\mathbf Pf\|_{p}&\lesssim\sqrt{\varepsilon}\|\frac{\mathbf{1}_{|k|\leq 2}}{|k|}\widehat{\Gamma(\mathbf Pf,\mathbf Pf)}\|_{\frac{p}{p-1}}+...\nonumber\\
&\lesssim \sqrt{\varepsilon}\|\frac{\mathbf{1}_{|k|\leq 2}}{|k|}\|_{3^-}\|\Gamma(\mathbf Pf,\mathbf Pf)\|_{{\frac{3p^-}{p+3}}}+...\label{non1}
\end{align}
Clearly, the nonlinear term in \eqref{non1} can not be bounded in terms of  $\|\mathbf Pf\|_{L^p\cap L^\infty}$ when $p>3.$ Therefore, the end-point estimate $\|\mathbf Pf\|_{L^{3,\infty}}$ is necessary for controlling the nonlinear term in the following way
\begin{align}
\qquad\|\mathbf Pf\|_{L^{3,\infty}}&\lesssim \sqrt{\varepsilon} \|\frac{\mathbf{1}_{|k|\leq 2}}{|k|}\widehat{\Gamma(\mathbf Pf,\mathbf Pf)}\|_{L^{\frac32,\infty}}+...\nonumber\\
&\lesssim \sqrt{\varepsilon}\|\frac{\mathbf{1}_{|k|\leq 2}}{|k|}\|_{L^{3,\infty}}\|\Gamma(\mathbf Pf,\mathbf Pf)\|_{L^{\frac32,\infty}}+...\nonumber\\
&\lesssim \sqrt{\varepsilon}\|\mathbf Pf\|_{L^{3,\infty}}^2+\cdots,\label{non2}
\end{align}
which can be closed if  $\|\mathbf Pf\|_{L^{3,\infty}}\sim \varepsilon^{-1/2}$ at most.

\noindent(b3). $L^{3,\infty}$ is also critical for controlling the error term $\bar{A}_u$ generated by the Navier-Stokes approximation. Recall \eqref{NJK10} and \eqref{NJK10-1} for the expression of $\bar{A}_u$. If using the $L^p$-estimate ($3<p<6$) of the Stokes solver, we can only produce a bound
\begin{align}
\qquad\|\mathbf Pf\|_{p}&\lesssim\|\frac{\mathbf{1}_{|k|\leq 2}}{|k|^2}\widehat{\bar{A}_u}\|_{\frac{p}{p-1}}+...\nonumber\\
&\lesssim \|\frac{\mathbf{1}_{|k|\leq 2}}{|k|^2}\|_{{\frac{3}{2}}^-}\|\bar{A}_u\|_{{\frac{3p^-}{2p+3}}}+\cdots\nonumber\\
&\lesssim\|\bar{A}_u\|_{{\frac{6}{5}}^-}+\cdots.\label{err}
\end{align}
The error term $\bar{A}_u$, which is linear in $\nabla_x^2u$, however does not belong to $L^{\frac{6}{5}-}$. We therefore use the boundedness of the Stokes solver in $L^{3,\infty}$ and replace \eqref{err} by the following end-point estimate:
\begin{align}
\qquad\|\mathbf Pf\|_{L^{3,\infty}}\lesssim\|(\nabla^2u,\nabla_xp)\|_{L^{\frac{6}{5},2}}+\|(\nabla_xu,p)\|_{L^{\frac32,\infty}}+\cdots.\label{err2}
\end{align}
The bounds of $(u,p)$ on the right-hand side of \eqref{err2} are satisfied by both Borchers-Miyakawa solution \cite{BM-ACTA-1995} and Kozono-Yamazaki solution \cite{HY-Math ann-1998}.\\
\item[(c)] \underline{\bf Main idea of the weak $L^3$-estimate:}
To prove the weak-$L^3$ estimate, as in \cite{EGM-2018-CMP,M-Book-1993}, we introduce a spacial cut-off function $\zeta(x)$ supported away from the boundary  $\partial \Omega$. Then the far field part of the Boltzmann solution $f^\zeta=f(x,v)\zeta(x)$ satisfies the equation \eqref{G5.9} defined on the whole space $\mathbb{R}^3$, so that the Fourier analysis can be applied.  The macroscopic part $\mathbf{P}f^\zeta$ then satisfies the Stokes system \eqref{G5.32}--\eqref{G5.34} in which source terms depend on the commutator $\mathcal C=fv\cdot \nabla_x \zeta $.
We split $\mathbf{P}f^\zeta$ into high and low frequency parts. Among them the most singular component is $\mathbf S_2f$ satisfying \eqref{G6.34}--\eqref{G6.36}, in which the source term depends on the zero mode 
$\widehat{\mathcal C}(0,v):=\int_{\mathbb{R}^3}fv\cdot \nabla_x \zeta {\rm d}x$ of $\mathcal{C}$.
If directly using the $L^{3,\infty}$-type Stokes estimate to \eqref{G6.34}--\eqref{G6.36}, we can only obtain $\|\mathbf Pf^\zeta\|_{L^{3,\infty}}\lesssim \varepsilon^{-1}$, which is too singular to control the nonlinear terms (we require $\|\mathbf Pf^\zeta\|_{L^{3,\infty}}\lesssim \varepsilon^{-\frac12}$ at most; see \eqref{non2}.) To improve this bound, thanks to the zero far-field $u_\infty=0$, we identify the key {\it  cancellation} in the macroscopic projection of zero mode of $\mathcal C$:

$$
\begin{aligned}
\left|\mathbf{P}\left(\int_{\mathbb{R}^3}(v\cdot \nabla_x\zeta) \mathbf Pf {\rm d}x\right)\right|&\lesssim\left|\int_{\Omega^c} (\nabla_x\cdot b)(1-\zeta) {\rm d} x\right|+\left|\int_{\Omega^c} P\nabla_x\zeta {\rm d} x\right|+\text{source}...,\\
&\lesssim \|\{\mathbf I-\mathbf P\}f\|_{\nu}+\text{source}...,
\end{aligned}
$$
where $P=a+c$ is the pressure. This is because $P$ and $\nabla_x\cdot b$ can be determined only by the microscopic part $\{\mathbf I-\mathbf P\}f$ and the source; see \eqref{G5.2} and \eqref{G5.3}. Therefore, the singular macroscopic part $\mathbf{P}f$ does not contribute to $\mathbf {S}_2$.
%which can be controlled by $\{\mathbf I-\mathbf P\}f$ and the source term $g.$

Another delicate term is $\mathbf S_5$ which satisfies \eqref{G6.84}-\eqref{G6.86} generated by the source $\mathbf Pg$. If directly using the $L^{3,\infty}$-type Stokes estimate, we need to control $\|\mathbf Pg\|_{L^1(\Omega^c)}$ in the nonlinear problem \eqref{G7.25}. However, the error term $\bar{A}_{u}$ (see its definition in \eqref{au}) generated by the Navier-Stokes approximation does not belong to $L^1$ due to the critical decay $\nabla^2 u\sim O(|x|^{-3})\notin L^1(\mathbb{R}^3)$. Instead, we show that the Stoke solver $\mathcal{F}^{-1}\left[\widehat{\mathfrak{S}}_{\text{Stokes}}(k){\mathbf 1}_{|k|\leq 2}\right]$ is bounded from $\dot{B}_{2,\infty}^{-3/2}(\mathbb{R}^3)$ to $\dot{B}_{2,\infty}^{1/2}(\mathbb{R}^3)$. Then desired $L^{3,\infty}$-estimate follows from the embeddings $\dot{B}_{2,\infty}^{\frac12}(\mathbb{R}^3)\hookrightarrow L^{3,\infty}(\mathbb{R}^3)$ and $\nabla_x L^{3/2,\infty}(\mathbb{R}^3)\hookrightarrow \dot{B}^{-3/2}_{2,\infty}(\mathbb{R}^3)$.\\

\item[(d)]\underline{\bf $L^{6,2}$-estimates:} To bound the nonlinear terms, we need to control $\|\mathbf Pf\|_{L^{6,2}(\Omega^c)}$, which is a little bit stronger than $L^6$ bounds established in \cite[Section 3]{EGM-2018-CMP}. To obtain this stronger bound, we use the ``double-dual'' argument and estimate $\int_{\Omega^c} h \mathbf Pf dx$ for any test function $h\in L^{6/5,2}(\Omega^c)$ instead of controlling $\|\mathbf Pf\|_{L^6(\Omega^c)}$ directly. For example, when estimating $\|c\|_{L^{6,2}(\Omega^c)}$, we substitute the test function $\psi_c=(|v|^2-5)(v\cdot\nabla \varphi_c)\sqrt{\mu}$ into the weak formulation \eqref{G4.1}, where $\varphi_c$ satisfies the Poisson equation
\begin{align*}
 -\Delta\varphi_c=h_c
 \quad\text{in}\,\,\Omega^c,
 \qquad
 \varphi_c=0
 \quad\text{on}\,\,\partial\Omega,
 \quad \text{for}\quad
 h_c\in C_c^\infty(\Omega^c).
\end{align*}
Then the transport term produces $\iint_{\Omega^c\times\mathbb{R}^3}\mathbf{P}f(v\cdot \nabla \psi_c){\rm d}x{\rm d}v=-5\int_{\Omega^c}c h_c{\rm d}x$, which is the desired dual pair. The key point is that the Poisson equation admits a stronger Lorentz estimate on $\varphi_c$:
\begin{align*}
 \|\varphi_c\|_{L^{6,2}}+\|\nabla\varphi_c\|_2
 +
 \|\nabla^2\varphi_c\|_{L^{6/5,2}}
 +
 \|\nabla\varphi_c\|_{L^{4/3,2}(\partial\Omega)}
 \lesssim
 \|h_c\|_{L^{6/5,2}}.
\end{align*}
Then, by a dual argument, we derive the estimate for $\|c\|_{L^{6,2}}$ by estimating
\begin{align*}
 \|c\|_{L^{6,2}}=
 \sup_{\substack{
 0\neq h_c\in C^{\infty}_0(\Omega^c)}}
 \frac{
 \bigg|\displaystyle\int_{\Omega^c}
 c\,h_c\,{\rm d}x\bigg|
 }{
 \|h_c\|_{L^{6/5,2}}
 }.
\end{align*}
 
\item[(e)] \underline{\bf Higher-order regularity of the Navier-Stokes solution:}  To construct the Navier-Stokes approximation to the Boltzmann equation, we need to establish second-order regularity estimates for the Navier-Stokes flows; see Proposition \ref{LA.4}. Our approach combines the interior Schauder estimates with exterior $W^{2,q}$ estimates for the Stokes operator.  The condition $\|u_b\|_{ C^{2,\alpha}(\partial \Omega)}\ll 1$ is sufficient for our purpose.
\end{itemize}

\subsection{Outline of this paper} The rest of this paper is organized as follows. In Section \ref{sec2}, we present some function spaces and some useful lemmas including embeddings, product estimates, and interpolations. These analytic tools will be used  throughout this paper. In Section \ref{sec3}, we present some basic energy estimates and weighted $L^\infty$ estimates. The Lorentz estimates in $L^{6,2}$ and $L^{3,\infty}$ of $\mathbf{P}f$ are obtained in Sections \ref{sec4} and \ref{sec5} respectively. In Section \ref{sec6}, we establish second-order regularity estimates for the Navier-Stokes system \eqref{DLNG1.3}. In Section \ref{sec7}, we construct the nonlinear Boltzmann solution and justify its Navier-Stokes limit. In Appendix \ref{App1}  we present the $L^{6,2}$-estimates on $(a,b)$ components of $\mathbf{P}f$. Finally, in Appendix \ref{App2}, we establish the inner Schauder estimate on the Kozono-Yamazaki solution.\\

\noindent{\bf Notation.} Throughout this paper, $C$ denotes a positive constant, which may vary from line to line and is independent of $\varepsilon$. The notation $A \sim B$ stands for that there exists a constant $C>0$ such that $\frac{A}{C} \leq B \leq CA$, and  $A \lesssim B$ stands for that there exists a constant $C>0$ such that $A \leq CB$. We denote the $L^2$ inner product in $\Omega^c\times \mathbb{R}^3$ by
\begin{align*}
\langle f,g\rangle=\int_{\Omega^c}\int_{\mathbb R^3}f(x,v)g(x,v)\,{\rm d}v\,{\rm d}x.
\end{align*}
Moreover, we use the symbols $\Delta$ and $\nabla$ to denote $\Delta_x$ and $\nabla_x$, respectively. 

For an integrable function $h:\mathbb{R}^3_x \to \mathbb{R}$, 
its Fourier transform is defined by
\begin{align*}
\widehat h(k)=\mathcal{F}h(k) =\frac{1}{(2\pi)^{\frac{3}{2}}}\int_{\mathbb{R}^3}e^{-ix\cdot k} h(x){\rm d}x,\quad x\cdot k
=:\sum_{j=1}^3x_j k_j,
\end{align*}
for $k\in \mathbb{R}^3$, where  $i=\sqrt{-1}$ is the imaginary unit. The symbol ${\mathcal F}^{-1}$ denotes the inverse Fourier transform.

\section{ Preliminaries}\label{sec2}

\subsection{Function spaces}
We denote by $\|\cdot\|_{p}$ the standard $L^p(\Omega^c\times\mathbb{R}^3)$-norm:
\begin{align*}
 \|f\|_{p}
 :=
 \begin{cases}
 \bigg(
 \int_{\Omega^c}\int_{\mathbb R^3}
 |f(x,v)|^p\,{\rm d}v\,{\rm d}x
 \bigg)^{\frac1p},&q\in [1,\infty),
 \\ 
 \displaystyle
\operatorname*{ess\,sup}_{(x,v)\in\Omega^c\times\mathbb R^3} |f(x,v)|,
 &q=\infty.
 \end{cases}
\end{align*}
The Boltzmann collision frequency is given by 
\begin{align*} 
 \nu(v)
:=
\int_{\mathbb R^3}\int_{\mathbb S^2}
|(v-v')\cdot\omega|\,\mu(v')\,{\rm d}\omega{\rm d}v' \sim (1+|v|).   
\end{align*}
The weighted norm $\|\cdot\|_{\nu}$ is defined accordingly:
\begin{align*}
\|f\|_\nu
 :=
 \|\nu^{\frac12}f\|_2
 =
 \bigg(
 \int_{\Omega^c}\int_{\mathbb R^3}
 \nu(v)|f(x,v)|^2\,{\rm d}v\,{\rm d}x
 \bigg)^{\frac12}.
 \end{align*}
On the boundary, we set $|f|_{p,\pm}=\big(\int _{\gamma_{\pm}}|f(x,v)|^p\,{\rm d}\gamma \big)^\frac{1}{p}$, where
\begin{align*}
\int_{\gamma_{\pm}}f\,{\rm d}\gamma=
 \int_{\partial\Omega}
 \int_{\pm n(x)\cdot v>0}
  f(x,v) |n(x)\cdot v|
 \,{\rm d}v\,{\rm d}S_x.
\end{align*}

For a measurable function $f(x)$ on $\Omega^c$, we denote by $f^*$ its non-increasing rearrangement:
\begin{align*}
 f^*(\lambda)
 :=
 \inf\left\{
 s\geq0:
 \big|\{x\in\Omega^c:|f(x)|>s \}\big|\leq \lambda
 \right\}.
\end{align*}
Then for $1<p<\infty$ and $1\leq q\leq\infty$,  the quasi-norm of the Lorentz space $L^{p,q}(\Omega^c)$ is defined by
\begin{align*}
 \|f\|_{L^{p,q}(\Omega^c)}
 :=
 \begin{cases}
 \displaystyle
 \left(
 \int_0^\infty
 \big[t^{1/p}f^*(t)\big]^q\,\frac{{\rm d}t}{t}
 \right)^{1/q},
 &1\leq q<\infty,
 \\ 
 \displaystyle
 \sup_{t>0}t^{1/p}f^*(t),
 &q=\infty.
 \end{cases}
\end{align*}
We also define Sobolev-Lorentz space $W^{k,(p,q)}(\Omega^c)$ as follows,
$$
W^{k,(p,q)}(\Omega^c):=\{f\in L^{p,q}(\Omega^c)\mid \partial_x^jf\in L^{p,q}(\Omega^c),|j|\leq k\},
$$
equipped with the norm
$$\|f\|_{W^{k,(p,q)}}:=\sum_{|j|\leq k}\|\partial^j_xf\|_{L^{p,q}}.
$$

Let $\varphi\in C_c^\infty(\mathbb R^3)$ be a radial function
such that $\varphi(\xi)=1$ for $|\xi|\leq1$ and
$\varphi(\xi)=0$ for $|\xi|\geq2$. We set
$
 \phi(\xi)
  :=
 \varphi(\xi)-\varphi(2\xi)$ and 
define the homogenous dyadic block as
\begin{align*}
 \dot\Delta_jf
 :=
 \mathcal F^{-1}\left(\phi(2^{-j}\xi)\widehat f\right),
\end{align*}
for any $j\in\mathbb Z$. %Then, it holds that  $\sum\limits_{j\in\mathbb Z}\phi_j(\xi)=1$ for $\xi\neq0$. Moreover, the homogeneous Littlewood--Paley decomposition
%\begin{align*}
% f=\sum_{j\in\mathbb Z}\dot\Delta_jf
%\end{align*}
%holds in $\mathcal S'(\mathbb R^3)$.
%For $s\in\mathbb R$ and $1\leq p,q\leq\infty$, 
The standard homogeneous
Besov norm $\|\cdot\|_{\dot B^s_{2,\infty}(\mathbb R^3)}$ is defined by
$$
 \|f\|_{\dot B^s_{2,\infty}(\mathbb R^3)}:= \sup_{j\in\mathbb Z}
 2^{js}\|\dot\Delta_jf\|_{L^2(\mathbb R^3)}.
$$
\begin{comment}
\begin{align*}
 \|f\|_{\dot B^s_{p,q}(\mathbb R^3)}
 :=
 \begin{cases}
 \displaystyle
 \bigg(
 \sum_{j\in\mathbb Z}
 2^{jsq}\|\dot\Delta_jf\|_{L^p(\mathbb R^3)}^q
 \bigg)^{1/q},
 &1\leq q<\infty,\\
 \displaystyle
 \sup_{j\in\mathbb Z}
 2^{js}\|\dot\Delta_jf\|_{L^p(\mathbb R^3)},
 &q=\infty.
 \end{cases}
\end{align*}
\end{comment}

Let $\mathcal Y_x$ be $L^p(\Omega^c)$, $L^{p,q}(\Omega^c)$ or $\dot{B}^s_{2,\infty}(\mathbb{R}^3)$. For $f=f(x,v)$, we define the mix-norm
\begin{align*}
 \|f\|_{L_v^2(\mathcal Y_x)}
  :=
\left( \int_{\mathbb R^3}
 \|f(\cdot,v)\|_{\mathcal Y_x}^2\,{\rm d}v\right)^{\frac12}.
 \end{align*}
 \begin{comment}
 {For convenience,} we use the shorthand notation:
\begin{align}\label{mix}
 \|f\|_p
 :=
 \|f\|_{L^p(\Omega^c\times\mathbb R^3)}.
\end{align}
\end{comment}
\begin{comment}
Finally, for the projected source, let
$\mathbf1_{\Omega^c}\mathbf P_0g$ denote its zero extension
through $\Omega$, and set
\begin{align*}
 \|\mathbf P_0g\|_{\dot B^{-\frac32}_{2,\infty}}
  :=
 \|\mathbf1_{\Omega^c}\mathbf P_0g
   \|_{L_v^2(\dot B^{-\frac32}_{2,\infty}(\mathbb R^3))}.
\end{align*}
\end{comment}
\subsection{Analytic tools}
\begin{lem}\label{PropNZG3.1}
Let $n\geq 2$ and let $\mathbb{X}$ denote either the whole space $\mathbb{R}^n$, an exterior domain  $\Omega^c\subset \mathbb{R}^n$ or a bounded domain in $\mathbb{R}^n$.  Let $f\in L^{p_1,q_1}(\mathbb{X})$ and $g\in L^{p_2,q_2}(\mathbb{X})$ with $1\leq p_{1},q_{1}, p_2,q_2\leq \infty$. The following assertions hold:
\begin{itemize}
    \item[(i)] For any $1<p,q<\infty $, it holds that
\begin{align}
 \|fg\|_{L^{p,q}(\mathbb{X})}\lesssim \|f\|_{L^{p,q}(\mathbb{X})} \|g\|_{L^\infty(\mathbb{X})}.\label{PA1}
\end{align}
\item  [(ii)] (Lorentz-H\"older inequality) If $\frac{1}{p}=\frac{1}{p_1}+\frac{1}{p_2}$ and  
$\frac{1}{q}=\frac{1}{q_1}+\frac{1}{q_2}$ with $1<p_1,p_2<\infty$ and $1\leq q_1,q_2\leq \infty$, then 
\begin{align}
 \|fg\|_{L^{p,q}(\mathbb{X})}\lesssim \|f\|_{L^{p_1,q_1}(\mathbb{X})}\|g\|_{L^{p_2,q_2}(\mathbb{X})}.   \label{PA2}
\end{align}
\item [(iii)] For $1\leq p\leq \infty$ and $1\leq q_1\leq q_2\leq\infty$, we have
\begin{align*}
 L^{p,q_1}(\mathbb{X})\hookrightarrow L^{p,q_2}(\mathbb{X})   \qquad \text{and}\qquad  L^{p,p}(\mathbb{X})=L^{p}(\mathbb{X}).
 \end{align*}
 \item [(iv)] (Interpolation) For $1\leq p< \infty$, $1\leq p_1<p$ and $q_1\in [1,\infty]$, we have
\begin{align}
\|f\|_{L^{p,1}(\mathbb{X})}\leq C\|f\|_{L^{p_1,q_1}(\mathbb{X})}^{\frac{p_1}{p}}\|f\|_{L^\infty(\mathbb{X})}^{1-\frac{p_1}{p}}.\label{PA4}
\end{align}
    
\end{itemize}
\end{lem}

\begin{proof} Note that
\begin{align*}
 |fg|\lesssim  |f|\|g\|_{L^\infty}.   
\end{align*}
By using    \cite[Proposition 1.4.5]{Grafakos-250}, one has 
\begin{align*}
(f g)^*(t)\lesssim \|g\|_{L^\infty}f^*(t),   
\end{align*}
which gives 
\begin{align*}
 \|fg\|_{L^{p,q}} \lesssim   \|f\|_{L^{p,q}}\|g\|_{L^\infty}.
\end{align*}
This proves \eqref{PA1}.
From \cite[Proposition 1.4.5]{Grafakos-250}, we obtain
\begin{align*}
(fg)^*(2t)\lesssim f^*(t)g^*(t).    
\end{align*}
By using H\"{o}lder's inequality, we arrive at
\begin{align*}
\|fg\|_{L^{p,q}}\lesssim&\, \|t^{1/p}(fg)^*(2t)\|_{L^q(\frac{{\rm d}t}{t})}  \nonumber\\
\lesssim&\, \|[(t^{1/p_1}) f^*(t)][(t^{1/p_2}) g^*(t)]\|_{L^q(\frac{{\rm d}t}{t})}  \nonumber\\
\lesssim&\, \| (t^{1/p_1}) f^*(t)\|_{L^{q_1}(\frac{{\rm d}t}{t})} \| (t^{1/p_2}) f^*(t)\|_{L^{q_2}(\frac{{\rm d}t}{t})} \nonumber\\
=&\,\|f\|_{L^{p_1,q_1}}\|g\|_{L^{p_2,q_2}},
\end{align*}
where  we used $\frac{1}{p}=\frac{1}{p_1}+\frac{1}{p_2}$ and 
$\frac{1}{q}=\frac{1}{q_1}+\frac{1}{q_2}$. This proves \eqref{PA2}.
The embedding in ${(\rm iii)}$ follows from \cite[Prop 1.4.10]{Grafakos-250}. 

From \cite[Prop 1.4.9]{Grafakos-250},  one gets
\begin{align*}
 \|f\|_{L^{p,1}}\lesssim &\, \int_0^ {\|f\|_{L^\infty}} |\{x:|f(x)|>t\}|^{\frac{1}{p}}{\rm d}t \nonumber\\
 \lesssim&\, \|f\|_{L^{p_1,\infty}}^{\frac{p_1}{p}} \int_0^ {\|f\|_{L^\infty}} t^{-\frac{p_1}{p}} {\rm d}t \nonumber\\
 \lesssim&\, \|f\|_{L^{p_1,q_1}}^{\frac{p_1}{p}} \|f\|_{L^\infty}^{1-\frac{p_1}{p}},
\end{align*}
which is desired estimate \eqref{PA4}. The proof of Lemma \ref{PropNZG3.1} is complete.
\end{proof}
The following embeddings are frequently used in this paper.
\begin{lem}\label{PropNZG3.2}
The following embedding relations hold:
\begin{itemize}
\item [(i)] Let $\mathbb{X}$ denote either the whole space $\mathbb{R}^3$ or an exterior domain $\Omega^c$ with $C^2$ boundary. Then for any $f\in \dot{H}^1(\mathbb X)$ decaying at infinity, we have
\begin{align}
\|f\|_{L^{6,2}(\mathbb X)}\leq C\|\nabla_x f\|_{L^2(\mathbb{X})}.\label{doth1}
\end{align}
\item  [(ii)] 
\begin{align}\dot B_{2,\infty}^{1/2}(\mathbb R^3)&\hookrightarrow L^{3,\infty}(\mathbb R^3),\label{ebd2}\\
L^1(\mathbb{R}^3)&\hookrightarrow \dot B_{2,\infty}^{-3/2}(\mathbb R^3),\label{ebd3}\\
L^{3/2,\infty}(\mathbb{R}^3)&\hookrightarrow B_{2,\infty}^{-1/2}(\mathbb R^3).\label{ebd4}
\end{align}
\end{itemize}
\end{lem}
\begin{proof}
The embedding \eqref{doth1} when $\mathbb{X}=\mathbb{R}^3$ can be found in \cite[Remark 1.73, Page 49]{BCD2011}.  For the case $\mathbb{X}=\Omega^c$, we can prove the same inequality by the standard extension argument. In fact, we take $R\gg1$ such that $\Omega\subset B_R$. Then we define $g=f-(f)_{B_R \setminus\Omega}$, where $$(f)_{B_R \setminus\Omega}=\frac{1}{|B_R\setminus\Omega|}\int_{B_R\setminus\Omega}f(x){\rm d}x.
$$
Then it holds that $\nabla g=\nabla f$, and 
$$\|g\|_{L^2(B_R\setminus\Omega)}\leq C\|\nabla f\|_{L^2(\Omega^c)}
$$
due to the Poincar\'e inequality. By the boundedness of trace operator $H^1(B_R\setminus \Omega)\hookrightarrow H^{\frac12}(\partial\Omega)$, we have $\|g\|_{H^{\frac12}(\partial \Omega )}\leq C\|\nabla f\|_{L^2(\Omega^c)}$. By the standard elliptic theory, there exists a weak solution $w\in H^1(\Omega)$ to the Laplace equation
$$\Delta w=0~~{\rm in }~\Omega,~~w=g|_{\partial\Omega}~~{\rm on }~\partial\Omega,
$$
satisfying $\|\nabla w\|_{L^2(\Omega)}\leq C\|g\|_{H^{\frac12}(\partial\Omega)}\leq C\|\nabla f\|_{L^2(\Omega^c)}$.
Then we define $$\tilde{f}(x)=\left\{\begin{aligned}
&f(x),~&{\rm if }&~x\in \Omega^c,\\
&w+(f)_{B_R\setminus\Omega},~~&{\rm if }&~x\in \Omega.
\end{aligned}
\right.$$
It is straightforward to check that $\tilde{f}$ is continuous across $\partial\Omega$,  $ \tilde{f}\in\dot H^{1}(\mathbb R^3)$ and decays at infinity. Then by \eqref{doth1} in $\mathbb{R}^3$, we deduce that
$$\|f\|_{L^{6,2}(\Omega^c)}\leq C\|\tilde{f}\|_{L^{6,2}(\mathbb{R}^3)}\leq C\|\nabla f\|_{L^2(\Omega^c)},
$$
which is the desired estimate \eqref{doth1} in $\Omega^c$. 

Next we show \eqref{ebd2}. From \cite[Page 152]{Bergh-Book-1976}, we have the interpolation
\begin{align*}
\dot B_{2,\infty}^{1/2}=(\dot B_{2,1}^0,\dot B_{2,1}^{3/2})_{\frac{1}{3},\infty},    
\end{align*}
which, together with embeddings $\dot B_{2,1}^0\hookrightarrow L^2$ and $\dot B_{2,1}^{3/2}\hookrightarrow L^\infty$ (cf. \cite[Proposition 2.39, Page 79]{BCD2011}) yields
\begin{align*}
   \dot B_{2,\infty}^{1/2}\hookrightarrow (L^2,L^\infty)_{\frac{1}{3},\infty}=L^{3,\infty}.
\end{align*}
Thus, the embedding \eqref{ebd2} follows. 
From \cite[Proposition 2.20, Page 64]{BCD2011}, we have the embedding
$\dot{B}^{0}_{1,\infty}\hookrightarrow \dot{B}^{-\frac32}_{2,\infty}.
$
Combining this with $\|\dot{\Delta}_jf\|_1\lesssim\|f\|_1$ yields \eqref{ebd3}.
Notice that 
\begin{align}
 L^{3/2,\infty}=(L^1,L^2)_{\frac{2}{3},\infty}. \label{inter}
\end{align}
By using the embeddings $L^1\hookrightarrow \dot B_{2,\infty}^{-3/2}$ and $L^2\hookrightarrow \dot B_{2,\infty}^{0}$ \cite[Theorem 2.40, Page 79]{BCD2011} and the interpolation \eqref{inter}, we
obtain \eqref{ebd4}. The proof of Lemma \ref{PropNZG3.2} is complete.
\end{proof}

\begin{lem}[Trace estimate,\cite{Leoni-Book-2009}]\label{LA.3}
Let $\Omega_1\supset \Omega$ be a   {Lipschitz} domain in $\mathbb R^3$. For any $1<p<3,$ we have
\begin{align}
 \bigg(\int_{\partial\Omega}|u|^{\frac{2p}{3-p}}\,{\rm d}S_x\bigg)^{\frac{3-p}{2p}}
 \leq C_{p} \bigg(\int_{\Omega_1\setminus \Omega}
              (|u|^p+|\nabla_x u|^p)\,{\rm d}x\bigg)^{\frac{1}{p}}, \label{trace}
\end{align}
where the constant $C_{p}$ depends only on $p$.
\end{lem}

\begin{lem}[Interpolation of Sobolev-Lorentz spaces {\!\!\cite[Theorem 6]{AF-CJM-1978}}]\label{L2.4}
 Let $\Omega^c$ be the exterior of a $C^2$ domain in $\mathbb R^n$. If $1<p_1<p<p_2<\infty$, $1\leq q_1\leq \infty$, $1\leq q_2\leq \infty$ and $1/p=(1-\theta)/p_1+\theta/p_{2}$ then for $k=0,1,2$, it holds that
\begin{align*}
 (W^{k,(p_1,q_1)}(\Omega^c),W^{k,(p_2,q_2)}(\Omega^c))_{\theta,q}  =W^{k,(p,q)}(\Omega^c). 
\end{align*}
In particular, the following interpolations hold:
\begin{align*}
 (W^{k,(p_1,q_1)}(\Omega^c),W^{k,(p_2,q_2)}(\Omega^c))_{\theta,p}  &=W^{k,p}(\Omega^c),\\
 (W^{k,p_1}(\Omega^c),W^{k,p_2 }(\Omega^c))_{\theta,q}  &=W^{k,(p,q)}(\Omega^c). 
\end{align*}
\end{lem}

\section{Basic estimates}\label{sec3}
The following Green identity will be used to obtain the basic $L^2$ estimate on $(\mathbf I-\mathbf P)f$ to the linearized problem \eqref{linear problem}.
\begin{lem} [{\!\cite[Lemma 2.2]{EGKM-2013-CMP} and \cite[Lemma 2.1]{EGM-2018-CMP}}]\label{L2.1}
Assume that $f(x,v)$, $h(x,v)\in L^p(\Omega^c\times \mathbb R^3)$ with $p\geq 2$ and $v\cdot\nabla_x f,\ v\cdot\nabla_x h
\in L^{\frac{p}{p-1}}(\Omega^c\times\mathbb R^3)$ 
 and  $f|_{\gamma},\ h|_{\gamma}\in L^2(\partial\Omega\times \mathbb R^3)$. Then
\begin{align}\label{G2.1}
&\iint_{\Omega^c\times\mathbb R^3}
[(v\cdot\nabla_x h)f+(v\cdot\nabla_x f)h ]
\,{\rm d}x{\rm d}v
 = \int_{\gamma_+}fh\,{\rm d}\gamma-
\int_{\gamma_-}fh\,{\rm d}\gamma.
\end{align}
\end{lem}
\begin{comment}
\begin{lem}[{\!\!\cite[Lemma 2.2]{EGM-2018-CMP}}]\label{L2.2} Assume that
$\Omega_1$ is an open bounded subset of $\mathbb R^3$
 with $\partial(\Omega_1 \setminus\bar\Omega)$ in $C^2$, such that
 $\{x\in\Omega^c:{\rm dist}(x,\Omega)\le1\}\subset\Omega_1$. For $0<\delta<1$, we define
\begin{align}\label{G2.2}
\gamma_\pm^\delta
 :=\{(x,v)\in\gamma_\pm:|n(x)\cdot v|>\delta, \quad\delta\le|v|\le\frac1\delta \}.   
\end{align}
 Then it holds that
 \begin{align}\label{G2.3}
   |f\mathbf1_{\gamma_\pm^\delta}|_{1,\pm}
 \le C\big(
 \|f\|_{L^1((\Omega_1\setminus\Omega)\times\mathbb R^3)}
 +\|v\cdot\nabla_x f\|_{L^1((\Omega_1\setminus\Omega)\times\mathbb R^3)}\big),  
 \end{align}
 and
\begin{align}\label{G2.4}
|f\mathbf1_{\gamma_\pm^\delta}|_{2,\pm}
 \le C\big(\|f\|_{L^2((\Omega_1\setminus\Omega)\times\mathbb R^3)}  +\|\nu^{-1/2}v\cdot\nabla_x f\|_{L^2((\Omega_1\setminus\Omega)\times\mathbb R^3)}\big ).    
\end{align}
Here,  the constant $C$   depends only on $\delta$, $\Omega_1$ and $\Omega$.
\end{lem}
 
With the help of Lemma \ref{L2.2}, we can obtain the following trace estimate of $f$.
\end{comment}
We have the following trace estimate of $f$.
\begin{lem}\label{cor2.3}
The solution to the linear problem \eqref{linear problem} satisfies the following bounds.
\begin{align}\label{G2.5}
 |f|_{2,+}   \lesssim&\, \|f\|_{\mathcal X}+\|\nu^{-\frac{1}{2}}g\|_{2},\\\label{G2.6}
 \sqrt{\varepsilon} |w f|_{\infty,+}\lesssim&\, \|f\|_{\mathcal X}.
\end{align}
 \end{lem}
\begin{proof}
Recall from \eqref{p_gamma} the definition of boundary operator $P_\gamma $. Let $\Omega_1\supset \Omega$ be a bounded $C^2$ domain.  As proved in \cite[Page 194, Equation (3.8)]{EGKM-2013-CMP}, we have the following bound:
\begin{align}\label{G2.7}
  |P_{\gamma}f |_{2,\pm}  \lesssim \|f\|_{L^2((\Omega_1\setminus\Omega)\times\mathbb R^3)}  +\|\nu^{-1/2}v\cdot\nabla_x f\|_{L^2((\Omega_1\setminus\Omega)\times\mathbb R^3)}+|(1-P_{\gamma})f|_{2,+}.
\end{align}
Decomposing $f=\mathbf Pf+\{\mathbf I-\mathbf P\}f$ and using H\"{o}lder's inequality, we have
\begin{align}\label{G2.8}
 \|f\|_{L^2((\Omega_1\setminus\Omega)\times\mathbb R^3)} \lesssim \|\mathbf{P}f \|_{6}+   \|\{\mathbf{I}-\mathbf{P}\}f\|_{2}.
\end{align}
From \eqref{linear problem}$_1$, we obtain
\begin{align}\label{G2.9}
 \|\nu^{-1/2}v\cdot\nabla_x f\|_{L^2((\Omega_1\setminus\Omega)\times\mathbb R^3)}\lesssim&\,  \|\nu^{-\frac{1}{2}}g\|_{2}  +\varepsilon^{-1}\|\nu^{-\frac{1}{2}}L\{\mathbf{I}-\mathbf{P}\}f\|_{2}\nonumber\\
 \lesssim&\, \|\nu^{-\frac{1}{2}}g\|_{2}  +\varepsilon^{-1}\| \{\mathbf{I}-\mathbf{P}\}f\|_{\nu}.
\end{align}
Substituting \eqref{G2.8} and \eqref{G2.9} into \eqref{G2.7} yields
\begin{align}\label{NZG2.10}
 |P_\gamma f|_{2,+}\lesssim 
 \|\mathbf Pf\|_{6}+\varepsilon^{-1}\|\{\mathbf I-\mathbf P\}f\|_\nu
 +\|\nu^{-\frac{1}{2}}g\|_{L_v^2(L^2_{x})}+|(1-P_\gamma)f|_{2,+},    
\end{align}
which proves \eqref{G2.5}.  The bound \eqref{G2.6} directly follows from
\begin{align*}
 \sqrt{\varepsilon} |w f|_{\infty,+}\lesssim   \sqrt\varepsilon\|w f\|_\infty\lesssim \|f\|_{\mathcal X}.
 \end{align*}
The proof of Lemma  \ref{cor2.3} is complete.
\end{proof}

\begin{lem} \label{L2.5}
For any $\eta>0$, we have 
\begin{align}\label{G2.12}
 \bigg|\int_{\partial\Omega}\int_{n(x)\cdot v<0}
     \sqrt\varepsilon  R\,P_\gamma f\,|n(x)\cdot v|\,{\rm d}v\,{\rm d}S_x\bigg| \lesssim\eta\varepsilon|P_\gamma f|_{2,+}^2
       + \frac 1 \eta \|Z_{\gamma_-}(R)\|_{L^2(\partial \Omega) }^2.
\end{align}    
\end{lem}

\begin{proof}

By definition of $P_{\gamma}f$ in \eqref{p_gamma}, we have
\begin{align}
\left|\int_{\partial\Omega}\int_{n(x)\cdot v<0}\sqrt{\varepsilon}RP_\gamma f|n(x)\cdot v|{\rm d}v{\rm d}S_x\right|&=\sqrt{\varepsilon}\left|\int_{\partial \Omega}Z_{\gamma_+}(f)(x){\rm d}S_x\int_{n(x)\cdot v<0}R\sqrt{2\pi\mu}|n(x)\cdot v|{\rm d}v\right|\nonumber\\
&=\sqrt{2\pi\varepsilon}\left|\int_{\partial\Omega}Z_{\gamma_+}(f)Z_{\gamma_-}(R){\rm d}S_x\right|\nonumber\\
&\lesssim \eta\varepsilon\|Z_{\gamma_+}f\|_{L^2(\partial\Omega)}^2+\frac{C}{\eta}\|Z_{\gamma_-}(R)\|_{L^2(\partial\Omega)}^2.\label{plus1}
\end{align}
On the other hand, we obtain, from the definition of $P_{\gamma}f$ in \eqref{p_gamma}, that
$$|P_{\gamma}f|_{2,+}^2=\int_{\partial\Omega}|Z_{\gamma_+}f(x)|^2{\rm d}S_x\int_{n(x)\cdot v>0}2\pi \mu(v)\,n(x)\cdot v{\rm}dv=\sqrt{2\pi}\|Z_{\gamma_+}f\|_{L^2(\partial \Omega)}^2.
$$
Substituting this bound into \eqref{plus1} yields \eqref{G2.12}. The proof of Lemma \ref{L2.5} is complete.
\end{proof}

\begin{comment}
From \eqref{p_gamma}, we obtain
\begin{align*}
 |P_\gamma f|_{2,+}^2
 =2\pi\int_{\partial\Omega}
      |z_{\gamma_+}(f)(x)|^2
      \bigg(\int_{n(x)\cdot v>0}
          \mu(v)\,\{n(x)\cdot v\}\,{\rm d}v
      \bigg){\rm d}S_x 
 = \sqrt{2\pi}\,
      \|z_{\gamma_+}(f)\|_{L^2(\partial \Omega)}^2.
\end{align*}
Then, by using the Cauchy--Schwarz inequality on $\gamma_-$, we obtain
\begin{align*} 
 \sqrt{\varepsilon}
      \bigg|\int_{\partial\Omega}\int_{n(x)\cdot v<0}
          r\,P_\gamma f\,|n(x)\cdot v|\,
          {\rm d}v\,{\rm d}S_x
      \bigg| 
\lesssim&\,
 \sqrt{\varepsilon} \int_{\partial \Omega} \left|z_{\gamma_+} (f) z_{\gamma_-}(r)\right|\,{\rm d}S_{x}\nonumber\\
 \lesssim&\,
 \sqrt \varepsilon 
      |P_\gamma f|_{2,+} \|z_{\gamma_-}(r)\|_{L^2(\partial \Omega) } \nonumber\\
 \lesssim&\,
  \eta  \varepsilon|P_\gamma f|_{2,+}^2
 +\frac{1}{\eta} \|z_{\gamma_-}(r)\|_{L^2 (\partial \Omega)}^2,
\end{align*}
which proves \eqref{G2.12}.
\end{comment}

\begin{comment}

\textcolor{red}{
We don't use Cauchy-Schwarz on the measure ${\rm d}\gamma$ since we want to control it by the flux of $r$ on $\gamma_-$, instead of $|r|_{2,-}$. This is because in the nonlinear estimate (in Page 43), the formula above (7.43) involves the singular term $\varepsilon^{-\frac12}(P_\gamma^u-P_\gamma)R_{\ell}$, which can be canceled since it has zero flux.}\\

\end{comment}

\begin{prop}[$L^2$ estimate on $(\mathbf{I}-\mathbf{P})f$]\label{prop2.6}
Let $0<\varepsilon  \ll 1$. The solution to linear problem \eqref{linear problem} satisfies the following bound:
\begin{align}\label{G2.16}
   &\varepsilon^{-2}\|\{\mathbf{ I}-\mathbf P\}f\|_\nu^2
       +\varepsilon^{-1}|(1-P_\gamma)f|_{2,+}^2\nonumber\\ 
 &\quad\lesssim   \eta \|\mathbf Pf\|_{ L^{6,2} }^2 +C_\eta\|\nu^{-\frac{1}{2}}g\|_{L_v^2(L^2_{x})}^2       +C_\eta\varepsilon^{-2}  \|\mathbf Pg\|_{  L^{6/5,2} }^2+|R|_{2,-}^2
       +\varepsilon^{-1} \|Z_{\gamma_-}(R)\|_{L^2(\partial \Omega)}^2, 
\end{align}
where $\eta>0$ can be arbitrarily small.
\end{prop}

\begin{proof}
Substituting $h=f$ in the Green's identity \eqref{G2.1} and using orthogonality yield
\begin{align}\label{G2.17}
 &\frac{1}{2\varepsilon}
      \big(|f|_{2,+}^2-|f|_{2,-}^2\big)
 +\varepsilon^{-2}
       \langle
          Lf,f
       \rangle   =
 \varepsilon^{-1}
      \langle g,\{\mathbf I-\mathbf P\}f\rangle
 +\varepsilon^{-1}
      \langle\mathbf Pg,\mathbf Pf\rangle.
\end{align}
The coercivity of $L$ gives
\begin{align}\label{coercivity}
 \big\langle
      Lf,f
 \big\rangle
 \geq
 \lambda\|\{\mathbf I-\mathbf P\}f\|_\nu^2,
\end{align}
for some constant $\lambda>0$. By using Hölder's and Young's inequalities, we obtain that
\begin{align}\label{G2.18}
  \varepsilon^{-1}
       |\langle g,\{\mathbf I-\mathbf P\}f\rangle | 
  \leq&\,
 \|\nu^{-\frac12}g\|_{L_v^2(L^2_{x})}
      \big(\varepsilon^{-1}
          \|\{\mathbf I-\mathbf P\}f\|_\nu\big) \nonumber\\
  \leq&\,
 \frac{\lambda}{4\varepsilon^2}
      \|\{\mathbf I-\mathbf P\}f\|_\nu^2
 +C\|\nu^{-\frac12}g\|_{L_v^2(L^2_{x})}^2.
\end{align}
By the product estimate \eqref{PA2}, we deduce that
\begin{align}\label{G2.19}
  \varepsilon^{-1}
       |\langle\mathbf Pg,\mathbf Pf\rangle | 
 \leq &\,
 C\varepsilon^{-1}
      \|\mathbf Pg\|_{L^{6/5,2}}
      \|\mathbf Pf\|_{L^{6,2}} \nonumber\\
 \leq&\,\eta\|\mathbf Pf\|_{L^{6,2}}^2
 +C_\eta\varepsilon^{-2} 
      \|\mathbf Pg\|_{L^{6/5,2}}^2.
\end{align}

We next estimate the boundary terms in \eqref{G2.17}. On one hand, since $P_\gamma$ and $I-P_\gamma$ are orthogonal, one has
\begin{align*}
 |f|_{2,+}^2
 =
 |(1-P_\gamma)f|_{2,+}^2
 +|P_\gamma f|_{2,+}^2.
\end{align*}
On the other hand, the boundary condition \eqref{linear problem}$_2$ gives
\begin{align*}
 |f|_{2,-}^2
  =
 |P_\gamma f|_{2,+}^2
 +\varepsilon|R|_{2,-}^2 +
 2\sqrt{\varepsilon}
      \int_{\partial\Omega}\int_{n(x)\cdot v<0}
          R\,P_\gamma f\,|n(x)\cdot v|\,
          {\rm d}v\,{\rm d}S_x.
\end{align*}
By using \eqref{G2.12}, we further obtain
\begin{align}\label{G2.20}
 |f|_{2,+}^2-|f|_{2,-}^2
 =&\,
 |(1-P_\gamma)f|_{2,+}^2
 -\varepsilon|R|_{2,-}^2  -
 2\sqrt{\varepsilon}
      \int_{\partial\Omega}\int_{n(x)\cdot v<0}
          R\,P_\gamma f\,|n(x)\cdot v|\,
          {\rm d}v\,{\rm d}S_x\nonumber\\
          \geq&\,  |(1-P_\gamma)f|_{2,+}^2
 -\varepsilon|R|_{2,-}^2-\eta \varepsilon |P_\gamma f|_{2,+}^2-C_\eta \|Z_{\gamma_-}(R)\|_{L^2(\partial \Omega)}^2.
 \end{align}

 \begin{comment}
Substituting \eqref{G2.20} into \eqref{G2.1}   gives
\begin{align}\label{G2.21}
 &\frac{1}{2\varepsilon}|(1-P_\gamma)f|_{2,+}^2
 +\varepsilon^{-2}
      \big\langle
          L_0\{\mathbf I-\mathbf P_0\}f,
          \{\mathbf I-\mathbf P_0\}f
      \big\rangle \nonumber\\
 &\quad=
 \varepsilon^{-1}
      \langle g,\{\mathbf I-\mathbf P\}f\rangle
 +\varepsilon^{-1}
      \langle\mathbf Pg,\mathbf Pf\rangle+
 \frac12|r|_{2,-}^2 \nonumber\\
 &\qquad+
 \varepsilon^{-\frac12}
      \int_{\partial\Omega}\int_{n(x)\cdot v<0}
          r\,P_\gamma f\,|n(x)\cdot v|\,
          {\rm d}v\,{\rm d}S_x.
\end{align}
\end{comment}
Now we substitute bounds \eqref{coercivity}, \eqref{G2.18}, \eqref{G2.19}, and \eqref{G2.20} into \eqref{G2.17} to obtain
\begin{align}\label{G2.24}
 &\frac{3\lambda}{4}\varepsilon^{-2}
      \|\{\mathbf I-\mathbf P\}f\|_\nu^2
 +\frac{1}{2\varepsilon}|(1-P_\gamma)f|_{2,+}^2 \nonumber\\
 &\quad\lesssim   \|\nu^{-\frac12}g\|_{L_v^2(L^2_{x})}^2
      +|R|_{2,-}^2
      +\eta\|\mathbf Pf\|_{L^{6,2}}^2
      +\eta|P_\gamma f|_{2,+}^2 
      +\varepsilon^{-2}
          \|\mathbf Pg\|_{L^{6/5,2}}^2
      +\varepsilon^{-1}
          \|Z_\gamma(R)\|_{L^2(\partial\Omega)}^2.
\end{align}
Combining \eqref{G2.24} with the bound \eqref{NZG2.10} on $|P_\gamma f|_{2,+}$ yields
\begin{align*}
 &\Big(\frac{3\lambda}{4}-C\eta\Big)
      \varepsilon^{-2}
      \|\{\mathbf I-\mathbf P\}f\|_\nu^2 +
 \Big(\frac{1}{2\varepsilon}-C\eta\Big)
      |(1-P_\gamma)f|_{2,+}^2\\
 &\quad\lesssim 
      \|\nu^{-\frac12}g\|_{L_v^2(L^2_{x})}^2
      +|R|_{2,-}^2
      +\eta\|\mathbf Pf\|_{L^{6,2}}^2 
      +\varepsilon^{-2} 
          \|\mathbf Pg\|_{L^{6/5,2}}^2
      +\varepsilon^{-1} 
          \|Z_\gamma(R)\|_2^2.
\end{align*}
The estimate \eqref{G2.16}  directly follows by choosing $\eta\in (0,1)$ sufficiently small. We therefore complete the proof of Proposition \ref{prop2.6}.
\end{proof}

\begin{prop}[$L^\infty$ estimate]\label{prop2.7}
Let $w=e^{\beta^\prime|v|^2}(1+|v|)^\beta$ be a weight function. Then for
$0<\beta^\prime\ll\frac14$ and $\beta>0$, we have
\begin{align}\label{G2.27}
\sqrt\varepsilon\|wf\|_\infty
 \lesssim  \varepsilon^{-1}\|\{\mathbf I-\mathbf P\}f\|_\nu
       +\|\mathbf Pf\|_{ L^6 }
       +\sqrt\varepsilon|wR|_{\infty,-} +\varepsilon^{\frac{3}{2}}\|\nu^{-1}w g\|_\infty.     
\end{align}
\end{prop}

\begin{proof}
As in \cite[Proposition 2.7]{EGM-2018-CMP}, the approach of $L^\infty$ estimate in \cite[Proposition 2.6]{EGKM-2018-AnnPDE} can be applied to the current exterior problem \eqref{linear problem}. We omit the detail for brevity.
\begin{comment}
 with the weight $w$.
Using $|f|_{\gamma_-}
 \leq P_\gamma|f|+\sqrt\varepsilon |r|$,
we have
\begin{align*}
 \sqrt\varepsilon\|wf\|_\infty
 \lesssim&\, 
 \varepsilon^{-1}
     \|\{\mathbf I-\mathbf P_0\}f\|_2
 +\|\mathbf P_0f\|_{6}
 +\varepsilon|wr|_{\infty,-}
 +\varepsilon^{\frac{3}{2}}
     \|\langle v\rangle^{-1}wg\|_\infty\nonumber\\
     \lesssim&\, \varepsilon^{-1}\|\{\mathbf I-\mathbf P_0\}f\|_\nu+\|\mathbf P_0f\|_{ L^6 }
       +\sqrt\varepsilon\,|wr|_{\infty,-} +\varepsilon^{\frac{3}{2}}\|\langle v\rangle^{-1}w g\|_\infty,
\end{align*}
which gives rise to \eqref{G2.27}.
\end{comment}
\end{proof}

\section{\texorpdfstring{$L^{6,2}$}{L62} estimate on \texorpdfstring{$\mathbf{P}f$}{Pf}}\label{sec4}
Consider the following weak formulation of the linear problem \eqref{linear problem}: for any test function $\psi$, it holds that
\begin{align}\label{G4.1}
 &\int_{\partial\Omega}\int_{n(x)\cdot v>0}
       f\psi\,|n(x)\cdot v|\,{\rm d}v\,{\rm d}S_x
       -\iint_{\Omega^c\times\mathbb R^3}
       f\,(v\cdot\nabla_x\psi)\,{\rm d}x\,{\rm d}v
       +\varepsilon^{-1}
       \iint_{\Omega^c\times\mathbb R^3}
       \psi Lf\,{\rm d}x\,{\rm d}v
       \nonumber\\
 &\quad=
       \iint_{\Omega^c\times\mathbb R^3}
       g\psi\,{\rm d}x\,{\rm d}v
       +\int_{\partial\Omega}\int_{n(x)\cdot v<0}
       (P_\gamma f+\sqrt\varepsilon \, R)\psi\,
       |n(x)\cdot v|\,{\rm d}v\,{\rm d}S_x,
\end{align}
where $P_\gamma$ is the boundary operator define in \eqref{p_gamma}. Recall that
\begin{align*}
 \mathbf Pf
 =\big[
     a(x)+b(x)\cdot v
     +c(x)\frac{|v|^2-3}{2}
 \big]\sqrt{\mu}.
\end{align*}
To obtain $L^{6,2}$ bound (stronger than $L^6$) for $\mathbf Pf$, we estimate $(a,b,c)$ by a duality argument:
\begin{align}
\|g\|_{L^{6,2}(\Omega^c)}=  \sup_{
 0\neq h\in C^\infty_0(\Omega^c)}
 \frac{
 \left| \int_{\Omega^c}
g\,h\,{\rm d}x\right|
 }{
 \|h\|_{L^{6/5,2}(\Omega^c)}\nonumber
 }.
\end{align}

We first establish elliptic estimates on Poisson equation
$-\Delta\varphi=h\in L^{6/5,2}(\Omega^c)$
with either homogeneous Dirichlet or Neumann boundary conditions.

\begin{lem}\label{L4.1}
Let $\Omega^c$ be an exterior domain with $C^2$ boundary
$\partial\Omega$. For any $h\in L^{6/5,2}(\Omega^c)$,
there exists a unique solution $\varphi$ to the Poisson equation
$-\Delta\varphi=h$ in $\Omega^c$, with either homogeneous
Dirichlet or Neumann boundary conditions. The solution satisfies the following bounds:
\begin{align}\label{G4.2}
 &\|\nabla\varphi\|_2
 +\|\varphi\|_{L^{6,2}(\Omega^c)}
 +\|\nabla^2\varphi\|_{L^{6/5,2}(\Omega^c)}+\|\nabla \varphi\|_{L^{4/3,2}(\partial\Omega)}
 \lesssim
 \|h\|_{L^{6/5,2}(\Omega^c)}.
\end{align}
\end{lem}

\begin{proof}
We define the solution spaces $V_0$ and $V_1$ as follows:
\begin{align*}
V_1 = \big\{\psi\mid \psi\in L^{6,2}(\Omega^c), \nabla  \psi\in L^2(\Omega^c) \big\}, \qquad
V_0 = \big\{  \psi\in V_1\mid   \psi|_{\partial\Omega}=0 \big\}\subsetneq V_1.
\end{align*}
Both $V_1$ and $V_0$ are equipped with the norm: $$\|\psi\|_{V}=\left(\|\nabla  \psi\|_2^2+\|\psi\|_{L^{6,2}(\Omega^c)}^2\right)^{\frac12}.$$ Then we define a bilinear form 
$$B[f,g]=\int_{\Omega^c}\nabla f\cdot\nabla g\,{\rm d}x.
$$

From \eqref{doth1}, we have
\begin{align}%\label{G4.3}
B[\psi,\psi]=  \|\nabla \psi\|_2^2\gtrsim\|\psi\|_{L^{6,2}(\Omega^c)}^2.\nonumber
\end{align}
Moreover, for any $h\in L^{6/5,2}(\Omega^c)$, it follows from \eqref{PA2} that
\begin{align*}
 \bigg|
     \int_{\Omega^c}h \psi\,{\rm d}x
 \bigg| \lesssim
 \|h\|_{L^{6/5,2}(\Omega^c)}
 \|\psi\|_{L^{6,2}(\Omega^c)}
  \lesssim
 \|h\|_{L^{6/5,2}(\Omega^c)}
 \|\psi\|_V.
\end{align*}

By the Lax--Milgram theorem, there exists a unique weak solution $\varphi\in V_0$ with the Dirichlet boundary condition and
$\varphi\in V_1$ with the Neumann boundary condition. Moreover, the solution satisfies
\begin{align}\label{G4.5}
 \|\nabla\varphi\|_2
 +\|\varphi\|_{L^{6,2}(\Omega^c)}
 \lesssim
 \|h\|_{L^{6/5,2}(\Omega^c)}.
\end{align}

The estimate $\|\nabla^2\varphi\|_{L^{6/5,2}}$  follows
by real interpolation of the corresponding linear
solution operators. In fact, we choose $p_-$ and $p_+$ satisfying
\begin{align*}
 1<p_-<\frac65<p_+<\frac32,
 \qquad
 \frac{1-\theta}{p_-}+\frac{\theta}{p_+}
 =\frac56,
 \qquad 0<\theta<1.
\end{align*}
Then it holds that
$
 \big(L^{p_-},L^{p_+}\big)_{\theta,2}
 =
 L^{6/5,2}.
$
Thus, both the $L^p$ Calder\'{o}n-Zygmund estimates at the far-field and the near-boundary $W^{2,p}$ estimates hold in the space $L^{6/5,2}(\Omega^c)$.

To be precise,  we introduce a smooth cutoff function $\chi$ such that
$\chi=0$ near $\partial{\Omega}$ and $\chi=1$ for $|x|\gg1$.
Then
\begin{align*}
 -\Delta(\chi\varphi)
 =
 \chi h
 -2\nabla\chi\cdot\nabla\varphi
 -(\Delta\chi)\varphi.
\end{align*}
Since $\chi$ is zero near $\partial\Omega$, $\chi\varphi$ can be extended to a solution of the Poisson equation in the whole space $\mathbb{R}^3.$ Then  
by the Calder\'{o}n-Zygmund estimates 
and compactness of support of $\nabla\chi$, we have
\begin{align*}
 \|\nabla^2(\chi\varphi)\|_{L^{6/5,2}(\Omega^c)}
 &\lesssim
 \|\chi h
      -2\nabla\chi\cdot\nabla\varphi
      -(\Delta\chi)\varphi
 \|_{L^{6/5,2}(\Omega^c)}
 \\
 &\lesssim
 \|h\|_{L^{6/5,2}(\Omega^c)}.
\end{align*}
On the other hand, note that \begin{align*}
 -\Delta\big((1-\chi)\varphi\big)
 =
 (1-\chi)h
 +2\nabla\chi\cdot\nabla\varphi
 +(\Delta\chi)\varphi,
\end{align*}
and $1-\chi$ equals $1$ near
$\partial\Omega$ and vanishes for $|x|\gg1$. Then we can
choose a fixed ball $K$ such that
$ {\rm supp}(1-\chi)\subset K$.
On $  K\setminus\overline\Omega$,
the function $(1-\chi)\varphi$ satisfies the original
homogeneous boundary condition (Dirichlet or Neumann) on $\partial\Omega$
and the homogeneous Dirichlet condition on
$\partial K$. Then by the elliptic estimates in bounded domains,  we have
\begin{align}
  \|\nabla^2((1-\chi)\varphi)\|_{L^{6/5,2}(\Omega^c)}
\lesssim&\,
 \|(1-\chi)h
      +2\nabla\chi\cdot\nabla\varphi
      +(\Delta\chi)\varphi
 \|_{L^{6/5,2}(\Omega^c)}
 +\|(1-\chi)\varphi\|_{L^{6/5,2}(\Omega^c)}
\nonumber \\
 \lesssim&\,
 \|h\|_{L^{6/5,2}(\Omega^c)}
 +\|\nabla\varphi\|_2
 +\|\varphi\|_{L^{6,2}(\Omega^c)}
 \nonumber\\ \lesssim&\,
 \|h\|_{L^{6/5,2}(\Omega^c)}.\nonumber
\end{align}
Since $\varphi=\chi\varphi+(1-\chi)\varphi$, we obtain
\begin{align}
 \|\nabla^2\varphi\|_{L^{6/5,2}(\Omega^c)}
 \lesssim&\,
 \|\nabla^2(\chi\varphi)\|_{L^{6/5,2}(\Omega^c)}
 +
 \|\nabla^2((1-\chi)\varphi)\|_{L^{6/5,2}(\Omega^c)}
  \lesssim
 \|h\|_{L^{6/5,2}(\Omega^c)}.\label{NJK6}
\end{align}

Finally, we estimate the trace $\|\nabla\varphi\|_{L^{4/3,2}(\partial\Omega)}$. We still denote by $K \supset \Omega$ a large ball containing $\Omega$.  Applying interpolation inequalities in Lemma \ref{L2.4}, we have
\begin{align*}
  (
 W^{1,\frac{12}{11}}(K\setminus\Omega),
 W^{1,\frac43}(K\setminus\Omega)
 )_{\frac12,2}
 =&\,
 W^{1,(\frac65,2)}(K\setminus \Omega),\\
 (
 L^{\frac87}(\partial\Omega),
 L^{\frac85}(\partial\Omega)
  )_{\frac12,2}
 =&\,
 L^{\frac43,2}(\partial\Omega).
\end{align*}
Then, by taking $p=\frac{12}{11}$ and $\frac{4}{3}$ in the trace inequalities \eqref{trace} and using the real interpolation, we further obtain that
\begin{align}\label{ADD1}
 \|\nabla\varphi\|_{L^{4/3,2}(\partial\Omega)}
 \lesssim 
 \|\nabla^2\varphi\|_{L^{6/5,2}(\Omega^c)}
 +
 \|\nabla\varphi\|_2 
 \lesssim
 \|h\|_{L^{6/5,2}(\Omega^c)}.
\end{align}
%On the other hand, if $\chi$ vanishes for sufficiently large $|x|$, then, by virtue of the $W^{2,p}$ estimate for the corresponding boundary value problem defined on a fixed bounded domain, combined with the trace estimate established in \cite[Lemma 3.4]{EGM-2018-CMP}, we arrive at
%\begin{align*}
 %\|\nabla^2(\chi\varphi)\|_{L^{6/5,2}(\Omega^c)}
 %\lesssim  
 %\|\chi h
  %    -2\nabla\chi\cdot\nabla\varphi
  %    -(\Delta\chi)\varphi
 %\|_{L^{6/5,2}(\Omega^c)}
%\lesssim
 %\|h\|_{L^{6/5,2}(\Omega^c)}.
%\end{align*}
Combining \eqref{G4.5}, \eqref{NJK6} and \eqref{ADD1} together yields \eqref{G4.2}. The proof of Lemma \ref{L4.1} is complete.
\end{proof}

\begin{prop}[$L^{6,2}$ estimate on $\mathbf Pf$]\label{Prop4.2}
Let $0<\varepsilon\ll1$.  {For any $\eta\in (0,1)$, there exists a constant $C_\eta>0$,} such that
the solution to the linear problem \eqref{linear problem}
satisfies
\begin{align}\label{G4.6}
 \|\mathbf Pf\|_{L^{6,2}}
 \lesssim&\, {\eta \sqrt\varepsilon\|wf\|_\infty }+ {C_{\eta}}
 \varepsilon^{-1}\|\{\mathbf I-\mathbf P\}f\|_\nu
 + {C_{\eta}}\varepsilon^{-\frac{1}{2}}|(1-P_\gamma)f|_{2,+}
 \nonumber\\
 &+\sqrt\varepsilon|wR|_{\infty,-}+\|\nu^{-\frac{1}{2}}g\|_{L_v^2(L^2_{x})}.
\end{align}
\end{prop}

\begin{proof}
First, we estimate $\|c\|_{L^{6,2}}$ via the following dual argument:
\begin{align}
\|c\|_{L^{6,2}(\Omega^c)}=  \sup_{
 0\neq h_c\in C_0^\infty(\Omega^c)}
 \frac{
 \left| \int_{\Omega^c}
c\,h_c\,{\rm d}x\right|
 }{
 \|h_c\|_{L^{6/5,2}(\Omega^c)}
 }.\nonumber
\end{align}
Let $h_c \in C_c^\infty(\Omega^c)$. We define the test function $\psi_c$ in the weak formulation \eqref{G4.1} as
\begin{align*}
 \psi_c
 =
 (|v|^2-5)(v\cdot\nabla\varphi_c)\sqrt\mu,
\end{align*}
where $\varphi_{c}$ solves the Poisson equation:
\begin{align*}
 -\Delta\varphi_c=h_c
 \quad\text{in}\,\,\Omega^c,
 \qquad
 \varphi_c=0
 \quad\text{on}\,\,\partial\Omega.
\end{align*}
It follows from Lemma \ref{L4.1} that
\begin{align}\label{G4.7}
\|\nabla\varphi_c\|_2
 +
 \|\nabla^2\varphi_c\|_{L^{6/5,2}(\Omega^c)}
 \lesssim
 \|h_c\|_{L^{6/5,2}(\Omega^c)}.    
\end{align}

Now we substitute $\psi=\psi_c$ into \eqref{G4.1}. For the second term on the left-hand side, we decompose it as
\begin{align*}
 \iint_{\Omega^c\times\mathbb R^3}
       f\,v\cdot\nabla_x\psi_c\,{\rm d}x\,{\rm d}v =\iint_{\Omega^c\times\mathbb R^3}
 \mathbf Pf\,(v\cdot\nabla_x\psi_c)
 \,{\rm d}x\,{\rm d}v +\iint_{\Omega^c\times\mathbb R^3}
 \{\mathbf{I}-\mathbf P\}f\,(v\cdot\nabla_x\psi_c)
 \,{\rm d}x\,{\rm d}v. 
\end{align*}
On one hand, we have the following identity:
\begin{align}\label{G4.8}
 &\iint_{\Omega^c\times\mathbb R^3}
 \mathbf Pf\,(v\cdot\nabla_x\psi_c)
 \,{\rm d}x\,{\rm d}v =
 5\int_{\Omega^c}c\,\Delta\varphi_c\,{\rm d}x
 =
 -5\int_{\Omega^c}c\,h_c\,{\rm d}x,
\end{align}
where we used the following facts:
\begin{align*}
 \int_{\mathbb R^3}
 v_iv_j(|v|^2-5)\mu\,{\rm d}v
  =0,\qquad
 \int_{\mathbb R^3}
 \frac{|v|^2-3}{2}
 v_iv_j(|v|^2-5)\mu\,{\rm d}v
 =5\delta_{ij}.
\end{align*}
On the other hand, from \eqref{PA4} and \eqref{G4.7}, one has, for any $\eta\in (0,1)$, that
\begin{align}\label{G4.9}
 \bigg|
 \iint_{\Omega^c\times\mathbb R^3}
 \{\mathbf I-\mathbf P\}f\,
 v\cdot\nabla\psi_c
 \,{\rm d}x\,{\rm d}v
 \bigg| 
  \lesssim&\,
 \|\nu^{\frac{1}{2}}\{\mathbf I-\mathbf P\}f
   \|_{ L^{6,2}}
 \|\nabla^2\varphi_c\|_{L^{6/5,2}(\Omega^c)}\nonumber\\
 \lesssim &\, \|\{\mathbf I-\mathbf P\}f\|_\nu^{\frac{1}{3}}
 \|wf\|_\infty^{\frac{2}{3}}\|\nabla^2\varphi_c\|_{L^{6/5,2}(\Omega^c)}\nonumber\\
 \lesssim&\,
\left( 
  {\eta\sqrt\varepsilon\|wf\|_\infty}+ {C_{\eta}}\varepsilon^{-1}
 \|\{\mathbf I-\mathbf P\}f\|_\nu
 \right)\|h_c\|_{L^{6/5,2}(\Omega^c)},
\end{align}
where we have used interpolation \eqref{PA4} in the second line. Similarly, using   \eqref{G4.7} we deduce that
\begin{align}\label{G4.10}
  \varepsilon^{-1}
 \bigg|
 \iint_{\Omega^c\times\mathbb R^3}
 (Lf)\psi_c\,{\rm d}x\,{\rm d}v
 \bigg| 
 \lesssim&\,
 \varepsilon^{-1}
 \|\{\mathbf I-\mathbf P\}f\|_\nu
 \|\nabla\varphi_c\|_2\nonumber\\
 \lesssim&\,
 \varepsilon^{-1}
 \|\{\mathbf I-\mathbf P\}f\|_\nu
 \|h_c\|_{L^{6/5,2}(\Omega^c)},
\end{align}
and
\begin{align}\label{G4.11}
 \bigg|
 \iint_{\Omega^c\times\mathbb R^3}
 g\psi_c\,{\rm d}x\,{\rm d}v
 \bigg|
 \lesssim\,
 \|\nu^{-\frac{1}{2}}g\|_{L_v^2(L^2_{x})}
 \|\nabla\varphi_c\|_2 
 \lesssim\,
 \|\nu^{-\frac{1}{2}}g\|_{L_v^2(L^2_{x})}
 \|h_c\|_{L^{6/5,2}(\Omega^c)}.
\end{align}
Substituting  \eqref{G4.8}--\eqref{G4.11} back into \eqref{G4.1} gives 
\begin{align}\label{G4.12}
     5\bigg|
 \int_{\Omega^c}c\,h_c\,{\rm d}x
 \bigg|
 \leq& \,
 C \|h_c\|_{L^{6/5,2}(\Omega^c)}\left(
   {\eta\sqrt\varepsilon\|wf\|_\infty}+ {C_{\eta}}\varepsilon^{-1}
 \|\{\mathbf I-\mathbf P\}f\|_\nu+
 \|\nu^{-\frac{1}{2}}g\|_{L_v^2(L^2_{x})}
 \right)
\nonumber\\
 &+\bigg|
 \int_{\gamma_+}f\psi_c\,{\rm d}\gamma
 -
 \int_{\gamma_-}
 (P_\gamma f+\sqrt\varepsilon\,R)
 \psi_c\,{\rm d}\gamma
 \bigg|.
\end{align}

Next, we estimate boundary term on the right-hand side of \eqref{G4.12}.  To this end, we write
\begin{align} \label{G4.13}
& \int_{\gamma_+}f\psi_c\,{\rm d}\gamma
 -
 \int_{\gamma_-}
 (P_\gamma f+\sqrt\varepsilon\,R)
 \psi_c\,{\rm d}\gamma  \nonumber\\
  =&\,
 \int_{\partial\Omega}\int_{\mathbb R^3}
 P_\gamma f\,\psi_c\,
 \{n(x)\cdot v\}\,{\rm d}v\,{\rm d}S_x +
 \int_{\gamma_+}
 (1-P_\gamma )f\,\psi_c\,{\rm d}\gamma
 -
 \sqrt\varepsilon
 \int_{\gamma_-}R\psi_c\,{\rm d}\gamma \nonumber\\
 \equiv:&\,\sum_{j=1}^3I_{j}.
\end{align}
The first term $I_1$ vanishes due to the fact that
$
 \int_{\mathbb R^3}
 (n\cdot v)v_i(|v|^2-5)
 \mu (v)\,{\rm d}v
 =0.
$
\begin{comment}
By direct calculation, we have
\begin{align*}
 \int_{\mathbb R^3}
 (n\cdot v)v_i(|v|^2-5)
 \mu (v)\,{\rm d}v
 =0,
\end{align*}
which together with the identity $P_\gamma f\,\sqrt\mu(v)
 =
 \sqrt{2\pi}\,
 z_{\gamma_+}(f)\,
 \mu(v)$ yields
\begin{align}\label{G4.14}
I_1=\sqrt{2\pi}
 \int_{\partial\Omega}
 z_{\gamma_+}(f)\sum_{i=1}^3
 \partial_i\varphi_c\,\int_{\mathbb R^3}
 (n\cdot v)v_i(|v|^2-5)
 \mu (v)\,{\rm d}v {\rm d}v\, {\rm d}S_x.    
\end{align}
\end{comment}
For the term $I_2$, we use \eqref{PA4} and \eqref{G4.2} to obtain
\begin{align}
 I_2
 \lesssim&\,
 \bigg\|
 \bigg(
 \int_{n(x)\cdot v>0}
 |(1-P_\gamma)f|^2
 n(x)\cdot v\,{\rm d}v
 \bigg)^{\frac{1}{2}}
 \bigg\|_{L^{4,2}(\partial\Omega)}
 \|\nabla\varphi_c\|_{L^{4/3,2}(\partial\Omega)}
 \nonumber\\
  \lesssim&\,
 |(1-P_\gamma)f|_{2,+}^{\frac{1}{2}}
 \|wf\|_\infty^{\frac{1}{2}}
 \|h_c\|_{L^{6/5,2}(\Omega^c)}
 \nonumber\\
 \lesssim&\,
 \big( {\eta \sqrt\varepsilon\|wf\|_\infty }+ {C_{\eta}}\varepsilon^{-\frac{1}{2}}|(1-P_\gamma)f|_{2,+}
 \big)
 \|h_c\|_{L^{6/5,2}(\Omega^c)}.\label{G4.17}
\end{align}
Finally, for the remaining term $I_3$, it follows from   \eqref{G4.2} that
\begin{align}\label{G4.18}
  I_3\lesssim 
 \sqrt\varepsilon\,|wR|_{\infty,-}
 \|\nabla\varphi_c\|_{L^1(\partial\Omega)} \lesssim
 \sqrt\varepsilon\,|wR|_{\infty,-}
 \|h_c\|_{L^{6/5,2}(\Omega^c)}.
\end{align}

Substituting  \eqref{G4.17} and \eqref{G4.18} into \eqref{G4.13}, and then combining the resulting estimate with \eqref{G4.12}, we obtain
\begin{align}\label{G4.19}
 5\bigg|
 \int_{\Omega^c}c\,h_c\,{\rm d}x\bigg|\lesssim  &\,\Big(  {\eta \sqrt\varepsilon\|wf\|_\infty} +  {C_{\eta}}\varepsilon^{-1}\|\{\mathbf I-\mathbf P\}f\|_\nu
 + {C_{\eta}}\varepsilon^{-\frac{1}{2}}|(1-P_\gamma)f|_{2,+}
 \nonumber\\
& +\sqrt\varepsilon|wR|_{\infty,-}
 +\|\nu^{-\frac{1}{2}}g\|_{L_v^2(L^2_{x})} \Big)\times \|h_c\|_{L^{6/5,2}(\Omega^c)}.
\end{align}
Using the duality argument and \eqref{G4.19}, we further deduce that
\begin{align}\
 \|c\|_{L^{6,2}(\Omega^c)}
 =
 \sup_{\substack{
 h_c\ne0}}
 \frac{
 \left| \int_{\Omega^c}
 c\,h_c\,{\rm d}x\right|
 }{
 \|h_c\|_{L^{6/5,2}(\Omega^c)}
 } 
 \lesssim&\, {\eta \sqrt\varepsilon\|wf\|_\infty}+
  {C_{\eta}}\varepsilon^{-1}
 \|\{\mathbf I-\mathbf P\}f\|_\nu
+ {C_{\eta}}\varepsilon^{-\frac{1}{2}}|(1-P_\gamma)f|_{2,+} \nonumber\\
 &+
 \|\nu^{-\frac{1}{2}}g\|_{L_v^2(L^2_{x})} +
 \sqrt\varepsilon\,|wR|_{\infty,-}.\nonumber
\end{align}
The estimates on $a$ and $b$ are similar, so we postpone them to Appendix \ref{App1}. The proof of Proposition \ref{Prop4.2} is complete.
\end{proof}

\section{Macroscopic $L^{3,\infty}$ estimates}\label{sec5}
In this section, we derive the crucial $L^{3,\infty}$ estimate on $\mathbf Pf$. Projecting the linear Boltzmann equation $\eqref{linear problem}_1$ onto the null space of $L$, we deduce that
\begin{align}\label{G5.1}
 \mathbf P(v\cdot\nabla_xf)=\mathbf Pg.
\end{align}
Recall that
$
 \mathbf Pf
 =
 \Big(
 a+b\cdot v+c\frac{|v|^2-3}{2}
 \Big)\sqrt\mu.
$
Then from \eqref{G5.1}, we derive the following equations for $(a,b,c)$:
\begin{align}\label{G5.2}
 \nabla_x\cdot b
 =&\,
 \int_{\mathbb R^3}g\sqrt\mu\,{\rm d}v,\\ \label{G5.3}
 \nabla_xP+\nabla_x\cdot\tau
 =&\,
 \int_{\mathbb R^3}gv\sqrt\mu\,{\rm d}v,
  \\ \label{G5.4}
 \nabla_x\cdot b+\nabla_x\cdot q
 =&\,
 \int_{\mathbb R^3}
 g\frac{|v|^2-3}{2}\sqrt\mu\,{\rm d}v,
\end{align}
where $ P=a+c$ and 
\begin{align}\label{G5.5}
\tau&=( \tau_{ij})
 =\,
 \left(\int_{\mathbb R^3}
 v_i v_j\sqrt\mu\,
 \{\mathbf I-\mathbf P\}f\,{\rm d}v\right),~~i,j=1,2,3,\\ \label{G5.6}
 q&=(q_j)
 =\,
\left( \int_{\mathbb R^3}
 v_j\frac{|v|^2-3}{2}\sqrt\mu\,
 \{\mathbf I-\mathbf P\}f\,{\rm d}v\right),~~j=1,2,3. 
\end{align}
For tensors $\tau_{ij}$ and $q_j$, we have
\begin{align}\label{G5.8}
\|\tau\|_{L^2(\Omega^c)} + \|q\|_{L^2(\Omega^c)} \lesssim \|\{\mathbf{I}-\mathbf{P}\}f\|_\nu.
\end{align}

The main result in this section is the following $L^{3,\infty}$ estimate on $\mathbf{P}f$.
\begin{prop} \label{P6.8}
Let $0<\varepsilon \ll1$. The solution to the linear problem \eqref{linear problem} satisfies the following estimate:
\begin{align}\label{G6.99}
 \sqrt\varepsilon
 \|\mathbf Pf\|_{L^{3,\infty}}
 \lesssim&\,
 \|\mathbf Pf\|_6
 +
 \varepsilon^{-1}
 \|\{\mathbf I-\mathbf P\}f\|_\nu
 +
 \|\nu^{-\frac{1}{2}}g\|_{L_v^2(L^2_{x})}+
 \sqrt\varepsilon
 \|\nu^{-\frac{1}{2}}g\|_{L^2_v(L^{3/2,\infty}_{x})}
 \nonumber\\
 & +
 \varepsilon^{-1}
 \|\mathbf Pg\|_{L^{6/5,2}}+
 \varepsilon^{-\frac{1}{2}}
 \|\mathbf{1}_{\Omega^c}\mathbf Pg\|_{\dot B^{-3/2}_{2,\infty}}
 +
 \sqrt\varepsilon
 \|Z_{\gamma_-}(R)\|_{L^2(\partial\Omega)}.
\end{align}
\end{prop}
	
\subsection{Macroscopic equations with a spacial cut-off} A well-known difficulty in analyzing  the macroscopic equations \eqref{G5.2}--\eqref{G5.4} is the lack of boundary conditions of $(a,b,c)$. To overcome this difficulty, we use ideas from \cite{M-Book-1993,EGM-2018-CMP} and introduce a spatial cut-off function $\zeta$ satisfying:
\begin{align}\label{cut}
 \zeta(x)=
 \begin{cases}
 1, & \text{if}\,\,x\in\mathbb R^3\setminus\Omega
      \text{ and}\,\,{\rm dist}(x,\partial \Omega)>1,\\
 0, & \text{if}\,\,x\in\Omega.
 \end{cases}
\end{align}
Let $
f^\zeta(x,v)=\zeta(x)f(x,v)$. The equation of $f^\zeta$ then reads
\begin{align}\label{G5.9}
 v\cdot\nabla_xf^\zeta
 +\varepsilon^{-1}Lf^\zeta
 =
 \zeta g+\mathcal C
 \quad\text{in}\,\,\mathbb R^3 ,
\end{align}
where $\mathcal C$ is the commutator defined by
\begin{align}\label{G5.10}
 \mathcal C=f\,v\cdot\nabla_x\zeta.
\end{align}
Projecting \eqref{G5.9} onto the null space of $L$,
we have
\begin{align*}
 \mathbf P(v\cdot\nabla_xf^\zeta)
 =
 \mathbf P\mathcal C+\zeta\mathbf Pg.
\end{align*}
Let $
 \mathbf Pf^\zeta
 =
 \Big(
 a^\zeta+b^\zeta\cdot v
 +c^\zeta\frac{|v|^2-3}{2}
 \Big)\sqrt\mu,
 $ 
where $a^\zeta=\zeta a$, $b^\zeta=\zeta b$ and
$c^\zeta=\zeta c$. Equations for $(a^\zeta,b^\zeta,c^\zeta)$ then read
\begin{align} \label{G5.11}
 \nabla_x\cdot b^\zeta
 =&\,
 \int_{\mathbb R^3}
 (\zeta g+\mathcal C)\sqrt\mu\,{\rm d}v,
\\ \label{G5.12}
 \nabla_xP^\zeta+\nabla_x\cdot\tau^\zeta
 =&\,
 \int_{\mathbb R^3}
 (\zeta g+\mathcal C)v\sqrt\mu\,{\rm d}v,
 \\ \label{G5.13}
 \nabla_x\cdot b^\zeta+\nabla_x\cdot q^\zeta
 =&\,
 \int_{\mathbb R^3}
 (\zeta g+\mathcal C)
 \frac{|v|^2-3}{2}\sqrt\mu\,{\rm d}v,
\end{align}
where
 $ P^\zeta=a^\zeta+c^\zeta, $ and
\begin{align}\label{G5.14}
 \tau^\zeta_{ij}
 =&\,
 \int_{\mathbb R^3}
 v_i v_j\sqrt\mu\,
 \{\mathbf I-\mathbf P\}f^\zeta\,{\rm d}v,
 \\ \label{G5.15}
 q^\zeta_j
 =&\,
 \int_{\mathbb R^3}
 v_j\frac{|v|^2-3}{2}\sqrt\mu\,
 \{\mathbf I-\mathbf P\}f^\zeta\,{\rm d}v.
\end{align}

Extending $f^{\zeta}(x,v)$ by zero inside $\Omega$, we can regard it as a function defined on the whole space $\mathbb{R}^3\times \mathbb{R}^3$. Then taking Fourier transform in $x$ of \eqref{G5.9}, we obtain
\begin{align}\label{G5.16}
 ik\cdot v\,\widehat f^\zeta
 +\varepsilon^{-1}L\widehat f^\zeta
 =
 \widehat{\zeta g}+\widehat{\mathcal C},
\end{align}
where
\begin{align*}
  \widehat f^\zeta
 =
 \Big(
 \widehat a^\zeta+\widehat b^\zeta\cdot v
 +\widehat c^\zeta\frac{|v|^2-3}{2}
 \Big)\sqrt\mu
 +
 \{\mathbf I-\mathbf P\}\widehat f^\zeta.
\end{align*}
The balance laws \eqref{G5.11}--\eqref{G5.13} are accordingly rewritten into
\begin{align} \label{G5.17}
 ik\cdot\widehat b^\zeta
 =&\,
 \int_{\mathbb R^3}
 (\widehat{\zeta g}+\widehat{\mathcal C})
 \sqrt\mu\,{\rm d}v,\\ \label{G5.18}
 ik_i\widehat P^\zeta
 +ik_{j}\widehat\tau^\zeta_{ij}
 =&\,
 \int_{\mathbb R^3}
 (\widehat{\zeta g}+\widehat{\mathcal C})
 v_i\sqrt\mu\,{\rm d}v, \\ \label{G5.19}
 ik\cdot\widehat b^\zeta
 +ik\cdot q^\zeta
 =&\,
 \int_{\mathbb R^3}
 (\widehat{\zeta g}+\widehat{\mathcal C})
 \frac{|v|^2-3}{2}\sqrt\mu\,{\rm d}v.
\end{align}

Now we derive the viscosity terms in \eqref{G5.18} and \eqref{G5.19}.  From \eqref{G5.16}, we get
\begin{align}
\{\mathbf{I}-\mathbf{P}\}\widehat{f}^\zeta=-\varepsilon L^{-1}\left[\{\mathbf I-\mathbf P\}(i k\cdot v\widehat{f}^\zeta)\right]+\varepsilon L^{-1}\left[\{\mathbf I-\mathbf P\}(\widehat{\zeta g}+\widehat{\mathcal C})\right].\label{G5.19-1}
\end{align}
Substituting the expression of $\widehat{\tau}^\zeta_{ij}$ and $\widehat{q}_j^\zeta$ in \eqref{G5.14} and \eqref{G5.15} into \eqref{G5.19-1}, we deduce the Stokes system of $(\widehat{a}^\zeta,\widehat{b}^\zeta,\widehat{c}^\zeta)$:
\begin{align}\label{G5.32}
& ik\cdot\widehat b^\zeta =
 \widehat s_0,\\ \label{G5.33}
 &ik\widehat P^\zeta
 +\varepsilon\mathfrak v|k|^2\widehat b^\zeta
 +\frac{\varepsilon\mathfrak v}{3}
 k(k\cdot\widehat b^\zeta)
 =\widehat{\underline s},
\\\label{G5.34}
 &ik\cdot\widehat b^\zeta
 +\varepsilon\kappa|k|^2\widehat c^\zeta=
 \widehat s_4.
\end{align}
Here viscosity and heat conductivity $\mathfrak v$ and $\kappa$ are given by
\begin{align*}
 \mathfrak v
  =
 \frac1{10}
 \sum_{i,j=1}^3
 \int_{\mathbb R^3}
 \mathscr B_{ij}L\mathscr B_{ij}\,{\rm d}v
 >0,\qquad
 \kappa
  =
 \frac13
 \sum_{j=1}^3
 \int_{\mathbb R^3}
 \mathscr A_{j}L\mathscr A_{j}\,{\rm d}v
 >0, 
 \end{align*}
where $ \mathscr B_{ij}$ and $ \mathscr A_{j}$ are Burnett functions defined by
\begin{align} 
 \mathscr B_{ij}=
 L^{-1}
 \Big[
 \Big(
 v_i v_j-\frac{|v|^2}{3}\delta_{ij}
 \Big)\sqrt\mu
 \Big],\qquad
 \mathscr A_{j}
  =
 L^{-1}
 \Big[
 v_j\frac{|v|^2-5}{2}\sqrt\mu
 \Big].\label{bur}
\end{align}
The source terms $(s_0,\underline s,s_4)$ with $\underline{s}=(s_1,s_2,s_3)$ are given by
\begin{align*} 
 \widehat s_0
 =&\,
 \int_{\mathbb R^3}
 (\widehat{\zeta g}+\widehat{\mathcal C})
 \sqrt\mu\,{\rm d}v,\\ 
 \widehat s_i
 =&\,
 -\varepsilon k_jk_l
 \int_{\mathbb R^3}
 v_l\mathscr B_{ij}
 \{\mathbf I-\mathbf P\}\widehat f^\zeta\,{\rm d}v
 -
 i\varepsilon k_j
 \int_{\mathbb R^3}
 (\widehat{\zeta g}+\widehat{\mathcal C})
 \mathscr B_{ij}\,{\rm d}v
 +
 \int_{\mathbb R^3}
 (\widehat{\zeta g}+\widehat{\mathcal C})
 v_i\sqrt\mu\,{\rm d}v,\\  
 \widehat s_4
 =&\,
 -\varepsilon k_jk_l
 \int_{\mathbb R^3}
 v_l\mathscr A_{j}
 \{\mathbf I-\mathbf P\}\widehat f^\zeta\,{\rm d}v
  -
 i\varepsilon k_j
 \int_{\mathbb R^3}
 (\widehat{\zeta g}+\widehat{\mathcal C})
 \mathscr A_{j}\,{\rm d}v  +
 \int_{\mathbb R^3}
 (\widehat{\zeta g}+\widehat{\mathcal C})
 \frac{|v|^2-3}{2}\sqrt\mu\,{\rm d}v.
\end{align*}

We now solve equations \eqref{G5.32}--\eqref{G5.34} for $k\neq0$. Define 
the Leray projection:
\begin{align*}
 \widehat\Pi(k)
 =
 \mathbf I-\frac{k\otimes k}{|k|^2}.
\end{align*}
Acting $\widehat\Pi(k)$ to \eqref{G5.33} and using
$\widehat\Pi(k)k=0$, we deduce that
\begin{align}\label{G5.35}
 \widehat\Pi\,\widehat b^\zeta
 =
 \frac{\widehat\Pi\,\widehat{\underline s}}
      {\varepsilon\mathfrak v|k|^2}.
\end{align}
From \eqref{G5.32}, we have
\begin{align}\label{G5.36}
 (\mathbf I-\widehat\Pi)\widehat b^\zeta
 =
 \frac{k(k\cdot\widehat b^\zeta)}{|k|^2}
 =
 -\frac{ik\,\widehat s_0}{|k|^2}.
\end{align}
Combining \eqref{G5.35} and \eqref{G5.36}, we obtain the following expression for $\widehat{b}^\zeta:$
\begin{align}\label{G5.40}
 \widehat b^\zeta
 =
 \frac{\widehat\Pi\,\widehat{\underline s}}
      {\varepsilon\mathfrak v|k|^2}
 -
 \frac{ik\,\widehat s_0}{|k|^2}.
\end{align}

Subtracting  \eqref{G5.32} from  \eqref{G5.34} yields
\begin{align}\label{G5.38}
 \widehat c^\zeta
 =
 \frac{\widehat s_4-\widehat s_0}
      {\varepsilon\kappa|k|^2}.
\end{align}

Next, we solve the pressure term $\widehat{P}^\zeta$. Taking dot product of \eqref{G5.33} with $ik$  and using
\eqref{G5.36}, we arrive at
\begin{align*}
 ik\cdot\widehat{\underline s}
 &=
 -|k|^2\widehat P^\zeta
 +\varepsilon\mathfrak v|k|^2
 (ik\cdot\widehat b^\zeta)
 +\frac{\varepsilon\mathfrak v}{3}|k|^2
 (ik\cdot\widehat b^\zeta)\\
&= 
 -|k|^2\widehat P^\zeta
 +\frac43\varepsilon\mathfrak v|k|^2\widehat s_0,
\end{align*}
which implies
\begin{align}\label{G5.37}
 \widehat P^\zeta
 =
 \frac43\varepsilon\mathfrak v\,\widehat s_0
 -
 \frac{ik\cdot\widehat{\underline s}}{|k|^2}.
\end{align}

Recalling that
$\widehat a^\zeta=\widehat P^\zeta-\widehat c^\zeta$,
we deduce from \eqref{G5.38} and \eqref{G5.37} that
\begin{align}\label{G5.39}
 \widehat a^\zeta
 =
 \frac43\varepsilon\mathfrak v\,\widehat s_0
 -
 \frac{ik\cdot\widehat{\underline s}}{|k|^2}
 -
 \frac{\widehat s_4-\widehat s_0}
      {\varepsilon\kappa|k|^2}.
\end{align}

\subsection{Low-high frequency decomposition}
We define a smooth cutoff function $\mathfrak j$ satisfying
\begin{align}\label{G6.1}
 \mathfrak j(k)=
 \begin{cases}
  1, & |k|\leq 1,\\
  0, & |k|\geq 2,
 \end{cases} 
\end{align}
and $\mathfrak j^c=1-\mathfrak j$. Then we decompose the source terms 
in \eqref{G5.32}--\eqref{G5.34} into the following five components:
\begin{align*} 
\widehat{\mathbf s}=\sum_{i=1}^5\widehat{\mathbf s}^{(i)},
 \qquad
  \widehat{\mathbf s}^{(i)}
 =
 \big(\widehat{s}_0^{(i)},\underline{ \widehat{s}}^{(i)},\widehat{s}_4^{(i)}\big).
\end{align*}

The first component $\mathbf{s}^{(1)}$ is the high-frequency part defined by
\begin{align}\label{G6.2}
 \widehat{\mathbf s}^{(1)}(k)
 =
 \mathfrak j^c(k)\widehat{\mathbf s}(k).
\end{align}
Next, we consider the source term involving the commutator $\widehat{\mathcal C}=\widehat{f v\cdot\nabla_x\zeta}$. Note that
\begin{align}\label{G6.3}
 \widehat{\mathcal C}(k,v)
 =\widehat{\mathcal C}_s(v)+
 k\cdot\widehat{\mathcal C}_r(k,v),
\end{align}
where $ \widehat{\mathcal C}_s(v)
 =
 \widehat{\mathcal C}(0,v)$ is the zero-mode of $\mathcal C$ and
\begin{align}
 \widehat{\mathcal C}_r(k,v)
  =
 \int_0^1
 (\nabla_k\widehat{\mathcal C})(\lambda k,v)\label{Gcr}
 \,{\rm d}\lambda
\end{align}
\begin{comment}
 Note that $\mathcal C=f\,v\cdot\nabla_x\zeta$ has bounded spatial support, we obtain
\begin{align*}
 \widehat{\mathcal C}(k,v)
 -
 \widehat{\mathcal C}(0,v)
  =
 \int_0^1
 \frac{{\rm d}}{{\rm d}\lambda}
 \widehat{\mathcal C}(\lambda k,v)
 \,{\rm d}\lambda
 =
 k\cdot
 \int_0^1
 (\nabla_k\widehat{\mathcal C})(\lambda k,v)
 \,{\rm d}\lambda
 =
 k\cdot\widehat{\mathcal C}_r(k,v).
\end{align*}
\end{comment}
is the non-zero mode. Then, we define the $\mathbf s^{(2)}$ as the contribution from macroscopic part of zero mode $\widehat{\mathcal{C}}_s$:
\begin{align}\label{G6.4}
 \begin{pmatrix}
  \widehat s_0^{(2)}\\
  \widehat{\underline s}^{(2)}\\
  \widehat s_4^{(2)}
 \end{pmatrix}
 =
 \mathfrak j
 \int_{\mathbb R^3}
 \widehat{\mathcal C}_s(v)
 \begin{pmatrix}
  1\\
  v\\
  \dfrac{|v|^2-3}{2}
 \end{pmatrix}
 \sqrt\mu\,{\rm d}v.
\end{align}
The third term $\widehat{\mathbf s}^{(3)}$ consists of  contributions from $\{\mathbf I-\mathbf P\}f$ and higher-order terms involving $\widehat{\mathcal{C}}$:
\begin{align}\label{G6.5}
 \widehat s_0^{(3)}
 =&\,
 \mathfrak j\,k\cdot
 \int_{\mathbb R^3}
 \widehat{\mathcal C}_r(k,v)\sqrt\mu\,{\rm d}v,\\ \label{G6.6}
 \widehat s_i^{(3)}
 =&\,
 \mathfrak j\big(
 -\varepsilon k_jk_l
 \int_{\mathbb R^3}
 v_l\mathscr B_{ij}
 \{\mathbf I-\mathbf P\}\widehat f^\zeta
 \,{\rm d}v
 -i\varepsilon k_j
 \int_{\mathbb R^3}
 \widehat{\mathcal C}\,\mathscr B_{ij}
 \,{\rm d}v
 +k\cdot
 \int_{\mathbb R^3}
 \widehat{\mathcal C}_r(k,v)
 v_i\sqrt\mu\,{\rm d}v
 \big),\\ \label{G6.7}
 \widehat s_4^{(3)}
 =&\,
 \mathfrak j\big(
 -\varepsilon k_jk_l
 \int_{\mathbb R^3}
 v_l\mathscr A_{j}
 \{\mathbf I-\mathbf P\}\widehat f^\zeta
 \,{\rm d}v
 -i\varepsilon k_j
 \int_{\mathbb R^3}
 \widehat{\mathcal C}\,\mathscr A_{j}
 \,{\rm d}v
 +k\cdot
 \int_{\mathbb R^3}
 \widehat{\mathcal C}_r(k,v)
 \frac{|v|^2-3}{2}\sqrt\mu\,{\rm d}v
 \big).
\end{align}

The fourth and last terms $\widehat{\mathbf s}^{(4)}$ and $\widehat{\mathbf s}^{(5)}$ are contributions from microscopic and macroscopic parts of source term $\widehat{g}$ respectively:
\begin{align}\label{G6.8}
 \widehat s_0^{(4)}
 =&\,
 0,\\ \label{G6.9}
 \widehat s_i^{(4)}
  =&\,
 -i\varepsilon\mathfrak j k_j
 \int_{\mathbb R^3}
 \widehat{\zeta g}\,\mathscr B_{ij}
 \,{\rm d}v,\\\label{G6.10}
 \widehat s_4^{(4)}
 =&\,
 -i\varepsilon\mathfrak j k_j
 \int_{\mathbb R^3}
 \widehat{\zeta g}\,\mathscr A_{j}
 \,{\rm d}v,
\end{align}
and 
\begin{align}\label{G6.11}
 \begin{pmatrix}
  \widehat s_0^{(5)}\\
  \widehat{\underline s}^{(5)}\\
  \widehat s_4^{(5)}
 \end{pmatrix}
 =
 \mathfrak j
 \int_{\mathbb R^3}
 \widehat{\zeta\mathbf Pg}
 \begin{pmatrix}
  1\\
  v\\
  \dfrac{|v|^2-3}{2}
 \end{pmatrix}
 \sqrt\mu\,{\rm d}v.
\end{align}

For each $1 \leq i \leq 5$, the solution $(a^{(i)}, b^{(i)}, c^{(i)})$ are accordingly defined  by \eqref{G5.39}, \eqref{G5.40} and \eqref{G5.38} respectively, with $\widehat{\mathbf{s}}$ replaced by $\widehat{\mathbf{s}}^{(i)}$. We then set
\begin{align}\label{G6.12}
{\bf S}_if
 =
 \Big(
 a^{(i)}
 +
 b^{(i)}\cdot v
 +
 c^{(i)}\frac{|v|^2-3}{2}
 \Big)\sqrt\mu.
\end{align}
Since $\mathbf Pf^\zeta=\zeta\mathbf Pf$, it holds that
\begin{align}\label{G6.13}
 \mathbf Pf
 =
 (1-\zeta)\mathbf Pf
 +
 \sum_{i=1}^5{\bf S}_if.
\end{align}

\subsection{Estimates on high-frequency part}

In this subsection, we estimate the high-frequency part $\mathbf S_1f$, which satisfies the following system 
\begin{align}\label{G6.14}
 ik\cdot\widehat b^{(1)}
 =&\,
 \widehat s_0^{(1)},
 \\ \label{G6.15}
 ik\widehat P^{(1)}
 +\varepsilon\mathfrak v|k|^2\widehat b^{(1)}
 +\frac{\varepsilon\mathfrak v}{3}
 k(k\cdot\widehat b^{(1)})
 =&\,
 \widehat{\underline s}^{(1)},
\\ \label{G6.16}
 ik\cdot\widehat b^{(1)}
 +\varepsilon\kappa|k|^2\widehat c^{(1)}
 =&\,
 \widehat s_4^{(1)},
\end{align}
where $P^{(1)}=a^{(1)}+c^{(1)}$ and
$\widehat{\mathbf s}^{(1)}
=\mathfrak j^c\widehat{\mathbf s}$. Keep in mind that 
$\text{Supp}\, \mathbf{ \widehat{S}}_1f\subseteq\{|k|\geq 1\}.$

\begin{lem}\label{L6.1}
The solution to the linear problem \eqref{G6.14}--\eqref{G6.16}
satisfies
\begin{align}\label{G6.17}
 \|\mathbf S_1f\|_2
 \lesssim 
 \varepsilon^{-1}
 \big (
 \|\mathbf Pf\|_{6}
 +
 \|\{\mathbf I-\mathbf P\}f\|_\nu
 \big )
 +
 \|\nu^{-\frac{1}{2}}g\|_{L_v^2(L^2_{x})}
 +
 \varepsilon^{-1}
 \|\mathbf Pg\|_{L^{6/5,2}}.
\end{align}
    
\end{lem}

\begin{proof}
\begin{comment}
We first estimate $P^{(1)}$. It follows from \eqref{G5.20} and \eqref{G5.22} that
\begin{align}\label{G6.18}
 ik_i\widehat P^{(1)}
 +i\mathfrak j^c k_j\widehat{\tau^\zeta_{ij}}
 =
 \mathfrak j^c
 \int_{\mathbb R^3}
 \big (
 \widehat{\mathcal C}
 +
 \widehat{\zeta\mathbf Pg}
 \big )
 v_i\sqrt\mu\,{\rm d}v.
\end{align}
Multiplying \eqref{G6.18} by $ik_i$ and summing over $i$, one gets
\begin{align}\label{G6.19}
 \widehat P^{(1)}
 =
 -\frac{i\mathfrak j^c k_i}{|k|^2}
 \int_{\mathbb R^3}
 \big(
 \widehat{\mathcal C}
 +
 \widehat{\zeta\mathbf Pg}
 \big)
 v_i\sqrt\mu\,{\rm d}v-
 \frac{\mathfrak j^c k_ik_j}{|k|^2}
 \widehat{\tau^\zeta_{ij}}.
\end{align}
Let $\psi(v)$  be any velocity function satisfying $|\psi(v)|\leq C(1+|v|)^m\sqrt{\mu(v)}$ with some $m>0.$ Recall that $\mathcal C=f\,v\cdot\nabla_x\zeta$. Using H\"{o}lder's inequality on the  support of $\nabla\zeta$, we deduce that
\begin{align}\label{G6.20}
 \bigg\|
 \int_{\mathbb R^3}
 \widehat{\mathcal C}\psi\,{\rm d}v
 \bigg\|_{2}
  \lesssim
 \|\nu^{\frac{1}2{}}f\|_
 {L^2( {\rm supp}\nabla\zeta\times\mathbb R^3)}
 \lesssim
 \|\mathbf Pf\|_{L^6}
 +
 \|\{\mathbf I-\mathbf P\}f\|_\nu.
\end{align} 
Moreover, we have
\begin{align}
 \bigg\|
 \int_{\mathbb R^3}
 \{\mathbf I-\mathbf P\}\widehat{f}^\zeta\psi(v)
 \,{\rm d}v
 \bigg\|_2
 &\lesssim\,
 \|\{\mathbf I-\mathbf P\}f\|_\nu, \label{G6.28}\\
 \bigg\|
 \int_{\mathbb R^3}
\widehat{\zeta g}\psi(v)
 \,{\rm d}v
 \bigg\|_2
 &\lesssim\,
 \|\nu^{-\frac12}g\|_{L_{v}^2(L^2_{x})}. \label{G6.28-1}
\end{align}
\end{comment}
Let $\psi(v)$  be a velocity function satisfying $|\psi(v)|\leq C(1+|v|)^m\sqrt{\mu(v)}$ with some $m>0.$ Recall that $\mathcal C=f\,v\cdot\nabla_x\zeta$. Using H\"{o}lder's inequality on the  support of $\nabla\zeta$, we deduce that
\begin{align}\label{G6.20}
 \bigg\|
 \int_{\mathbb R^3}
 \widehat{\mathcal C}\psi\,{\rm d}v
 \bigg\|_{2}
  \lesssim
 \|\nu^{\frac{1}2{}}f\|_
 {L^2( {\rm supp}\nabla\zeta\times\mathbb R^3)}
 \lesssim
 \|\mathbf Pf\|_{6}
 +
 \|\{\mathbf I-\mathbf P\}f\|_\nu.
\end{align} 
Similarly, we have
\begin{align}
 \bigg\|
 \int_{\mathbb R^3}
 \{\mathbf I-\mathbf P\}\widehat{f}^\zeta\psi(v)
 \,{\rm d}v
 \bigg\|_2
 &\lesssim\,
 \|\{\mathbf I-\mathbf P\}f\|_\nu, \label{G6.28}\\
 \bigg\|
 \int_{\mathbb R^3}
\widehat{\zeta g}\psi(v)
 \,{\rm d}v
 \bigg\|_2
 &\lesssim\,
 \|\nu^{-\frac12}g\|_{L_{v}^2(L^2_{x})}. \label{G6.28-1}
\end{align}

Now we estimate $\|{c}^{(1)}\|_{2}$. From \eqref{G5.38}, we deduce that
\begin{align}\label{G6.28-3}
\|{c}^{(1)}\|_{2}&\lesssim \varepsilon^{-1}\left(\left\|\frac{\mathfrak j^c}{|k|^{2}}\widehat{s}_4^{(1)}\right\|_2+\left\|\frac{\mathfrak j^c}{|k|^{2}}\widehat{s}_0^{(1)}\right\|_2\right)\nonumber\\
&\lesssim \varepsilon^{-1}\left(\left\|\frac{\mathfrak j^c}{|k|}\widehat{\zeta{\mathbf P}g}\right\|_2+\|\mathbf Pf\|_{6}
 +
 \|\{\mathbf I-\mathbf P\}f\|_\nu+\varepsilon \|\nu^{-\frac12}g\|_{L_v^2(L^2_{x})}\right),
\end{align}
where we have used \eqref{G6.20}--\eqref{G6.28-1} in the last inequality. For the first term, we note that for any $\tilde{h}\in L^{6/5,2}(\mathbb R^3)$ and any $\phi\in C^{\infty}_c(\mathbb{R}^3)$, it holds that
\begin{align*}
 \bigg|
 \int_{\mathbb R^3}\widetilde h\, {\phi}\,{\rm d}x
 \bigg|
 \lesssim
 \|\widetilde h\|_{L^{6/5,2}(\mathbb R^3)}
 \|\phi\|_{L^{6,2}(\mathbb R^3)}
  \lesssim
 \|\widetilde h\|_{L^{6/5,2}(\mathbb R^3)}
 \|\nabla\phi\|_{L^2(\mathbb R^3)}.
\end{align*}
Then by duality, we deduce that
\begin{align}\label{G6.21}
 \| \widetilde h\|_{\dot H^{-1}(\mathbb R^3)}
 &=
 \sup_{\substack{
     \phi\in C_c^\infty(\mathbb R^3)\\
     \phi\ne0}}
 \frac{
     \left|
      \int_{\mathbb R^3}
     \widetilde h\,{\phi}\,{\rm d}x
     \right|
 }{
     \|\nabla\phi\|_{L^2(\mathbb R^3)}
 }
\lesssim
 \|\widetilde h\|_{L^{6/5,2}(\mathbb R^3)}.
\end{align}
Applying \eqref{G6.21} to
$\widetilde h=\zeta\mathbf Pg$ and using $\mathfrak{j}^c=0$ on $|k|\leq 1$, we deduce that
\begin{align}\label{G6.22}
 \bigg\|
 \frac{\mathfrak j^c}{|k|}
 \widehat{\zeta\mathbf Pg}
\bigg\|_{2}
 \lesssim 
 \bigg\|
 \frac{1}{|k|}
 \widehat{\zeta\mathbf Pg}
 \bigg\|_{2}
 \lesssim \|\zeta \mathbf Pg\|_{\dot H^{-1}(\mathbb R^3)}\lesssim
 \|\mathbf Pg\|_{L^{6/5,2}}.
\end{align}
Substituting \eqref{G6.22} into \eqref{G6.28-3}, we deduce that
\begin{align}\nonumber
\|{c}^{(1)}\|_{2}
&\lesssim \varepsilon^{-1}\left(\|\mathbf Pf\|_{6}+
 \|\{\mathbf I-\mathbf P\}f\|_\nu+\|\mathbf Pg\|_{L^{6/5,2}}+\varepsilon \|\nu^{-\frac12}g\|_{L_v^2(L^2_{x})}\right).
\end{align}
The estimates on $\|a^{(1)}\|_{2}$ and $\|b^{(1)}\|$ are similar. The proof of Lemma \ref{L6.1} is complete.
\end{proof}

\subsection{Contribution from zero mode of commutator } From now on, we estimate the low-frequency part  $\sum_{i=2}^5{\mathbf S}_if$.  We first estimate most singular contribution $\mathbf S_2f$, which arises from the zero mode $\widehat{\mathcal C}_s$ of the commutator $\widehat{\mathcal C}$. Recall that $\widehat{\mathbf S}_2f= \Big(
 a^{(2)}
 +
 b^{(2)}\cdot v
 +
 c^{(2)}\frac{|v|^2-3}{2}
 \Big)\sqrt\mu,$ where $(\widehat{a}^{(2)},\widehat{b}^{(2)},\widehat{c}^{(2)})$ satisfies:
\begin{align} \label{G6.34}
 ik\cdot\widehat b^{(2)}
 =&\,
 \widehat s_0^{(2)},
\\\label{G6.35}
 ik\widehat P^{(2)}
 +\varepsilon\mathfrak v|k|^2\widehat b^{(2)}
 +\frac{\varepsilon\mathfrak v}{3}
     k(k\cdot\widehat b^{(2)})
 =&\,
 \widehat{\underline s}^{(2)},\\ \label{G6.36}
 ik\cdot\widehat b^{(2)}
 +\varepsilon\kappa|k|^2\widehat c^{(2)}
 =&\,
 \widehat s_4^{(2)}.
\end{align}
Here the source term $\widehat{s}^{(2)}=(\widehat{s}_0^{(2)},\underline{\widehat{s}}^{(2)},\widehat{s}_4^{(2)})$ are defined by
 \begin{align*} 
 \widehat{\mathbf s}^{(2)}
 =
 \mathfrak j
 \int_{\mathbb R^3}
 \widehat{\mathcal C}_s
 \begin{pmatrix}
  1\\
  v\\
  \dfrac{|v|^2-3}{2}
 \end{pmatrix}
 \sqrt\mu\,{\rm d}v.
\end{align*}
with
$\widehat{\mathcal C}_s(v)=\widehat{\mathcal C}(0,v)=(2\pi)^{-\frac32}\int_{\Omega^c}f\,v\cdot\nabla\zeta{\rm d}x$. We first estimate velocity moments associated to $\widehat{\mathbf s}^{(2)}$. The key cancellation property is that $\widehat{\mathcal C}_s$ can be bounded without using the singular macroscopic part $\mathbf Pf$.
\begin{lem}\label{L6.2}
The following bounds hold for $\widehat{\mathcal C}_s$. 
\begin{align}\label{G6.37}
 \bigg|
 \int_{\mathbb R^3}
 \widehat{\mathcal C}_s\sqrt\mu\,{\rm d}v
 \bigg|
 \lesssim&\,
 \sqrt\varepsilon
 \|Z_{\gamma_-}(R)\|_{L^2(\partial\Omega)}
 +
 \|\mathbf Pg\|_{L^{6/5,2}},
 \\\label{G6.38}
 \bigg|
 \int_{\mathbb R^3}
 \widehat{\mathcal C}_s v\sqrt\mu\,{\rm d}v
 \bigg|
 \lesssim&\,
 \|\{\mathbf I-\mathbf P\}f\|_\nu
 +
 \|\mathbf Pg\|_{L^{6/5,2}},
 \\ \label{G6.39}
 \bigg|
 \int_{\mathbb R^3}
 \widehat{\mathcal C}_s
 \frac{|v|^2-5}{2}\sqrt\mu\,{\rm d}v
 \bigg|
 \lesssim&\,
 \|\{\mathbf I-\mathbf P\}f\|_\nu.
\end{align}
\end{lem}

\begin{proof}
We first prove \eqref{G6.37}. Substituting the test function $\varphi(x)\sqrt{\mu}$ with $\varphi \in C_c^1(\overline{\Omega^c})$ into the weak formulation \eqref{G4.1},  we have
\begin{align}\label{G6.40}
 \int_{\Omega^c}
 b\cdot\nabla\varphi\,{\rm d}x
 +
 \int_{\Omega^c}\varphi
 \int_{\mathbb R^3}
 \mathbf Pg\sqrt\mu\,{\rm d}v\,{\rm d}x
 =&\,
 \int_{\partial\Omega}\varphi
 \int_{\mathbb R^3}
 f\sqrt\mu\,\{n(x)\cdot v\}\,{\rm d}v\,{\rm d}S_x
 \nonumber\\
  =&\,
 -\sqrt\varepsilon
 \int_{\partial\Omega}
 \varphi\,Z_{\gamma_-}(R)\,{\rm d}S_x,
\end{align}
where we have used
\begin{align*}
 \int_{\mathbb R^3}
 f\sqrt\mu\,\{n(x)\cdot v\}\,{\rm d}v
 =&\,
 \int_{n(x)\cdot v>0}
 f\sqrt\mu\,\{n(x)\cdot v\}\,{\rm d}v
 -
 \int_{n(x)\cdot v<0}
 (P_\gamma f+\sqrt\varepsilon\,R)
 \sqrt\mu\,|n(x)\cdot v|\,{\rm d}v \nonumber\\
 =&\,
 -\sqrt\varepsilon\,Z_{\gamma_-}(R)
\end{align*}
in the last equality. Taking $\varphi=1-\zeta$ in \eqref{G6.40}, where $\zeta$ is the cut-off function in \eqref{cut}, one has
\begin{align}\label{G6.41}
 \int_{\mathbb R^3}
 \widehat{\mathcal C}_s\sqrt\mu\,{\rm d}v
 =&\,
 (2\pi)^{-\frac{3}{2}}
 \int_{\Omega^c}b\cdot\nabla\zeta\,{\rm d}x
 \nonumber\\
 =&\,
 (2\pi)^{-\frac{3}{2}}
 \bigg [
 \sqrt\varepsilon
 \int_{\partial\Omega}Z_{\gamma_-}(R)\,{\rm d}S_x
  +
 \int_{\Omega^c}(1-\zeta)
 \int_{\mathbb R^3}
 \mathbf Pg\sqrt\mu\,{\rm d}v\,{\rm d}x
 \bigg].
\end{align}
Applying Cauchy--Schwarz inequality and the product estimate \eqref{PA2}, one gets
\begin{align*}
\bigg|
 \int_{\Omega^c}(1-\zeta)
 \int_{\mathbb R^3}
 \mathbf Pg\sqrt\mu\,{\rm d}v\,{\rm d}x
 \bigg|
  \lesssim&\,
 \|1-\zeta\|_{L^{6,2}}
 \int_{\mathbb R^3}
 \sqrt\mu(v)
 \|\mathbf Pg(\cdot,v)
   \|_{L^{6/5,2}}
 \,{\rm d}v
 \\ 
 \lesssim&\,
 \|\mathbf Pg\|_{L^{6/5,2}}.
\end{align*}
Combining this with \eqref{G6.41} yields \eqref{G6.37}.
 
We next prove \eqref{G6.38}. Let $\Omega_1$ be a large ball such that
$ {\rm supp}(1-\zeta)\subset\Omega_1$. 
Recall the definition of $\tau_{ij}$ in \eqref{G5.5} and $P=a+c$. We define $\overline P=
 \frac{1}{|\Omega_1\setminus\Omega|}
 \int_{\Omega_1\setminus\Omega}P\,{\rm d}x.$
 Then it holds that
\begin{equation}
\begin{aligned}
 \int_{\mathbb R^3}
 \widehat{\mathcal C}_s v_i\sqrt\mu\,{\rm d}v
 =&\,
 (2\pi)^{-\frac{3}{2}}
 \sum_{j=1}^3
 \int_{\Omega_1\setminus\Omega}
 \partial_j\zeta
 \int_{\mathbb R^3}
 f\,v_i v_j\sqrt\mu\,{\rm d}v\,{\rm d}x
 \\
=&\,
 (2\pi)^{-\frac{3}{2}}
 \int_{\Omega_1\setminus\Omega}
 \Big(
     P\,\partial_i\zeta
     +
     \sum_{j=1}^3\tau_{ij}\partial_j\zeta
 \Big)
 \,{\rm d}x
 \\
 =&\,
 (2\pi)^{-\frac{3}{2}}
 \int_{\Omega_1\setminus\Omega}
 \Big(
     (P-\overline P)\partial_i\zeta
     +
     \sum_{j=1}^3\tau_{ij}\partial_j\zeta
 \Big)
 \,{\rm d}x,\label{Ad5.73}
\end{aligned}
\end{equation}
where  we have used the fact $$\int_{\Omega_1\setminus \Omega}\partial_i\zeta {\rm d}x=-\int_{\Omega_1\setminus\Omega}\partial_i(1-\zeta) {\rm d}x=-\int_{\mathbb{R}^3}\partial_i(1-\zeta){\rm d}x=0,$$
in the last equality. Note that the right-hand side of \eqref{Ad5.73} only depends on  $P$ and $\tau_{ij}$, which can be bounded without using the singular macroscopic part $\mathbf Pf$.

To control $P-\bar{P}$, we obtain, from the equation \eqref{G5.3}, that
\begin{align}\label{G6.42}
	\nabla (P-\bar P)+ {\rm div}\tau
	=
	\int_{\mathbb R^3}
	\mathbf Pg\,v\sqrt\mu\,{\rm d}v.
\end{align}
By  \cite{L-Book-1969},  we can choose
$\Psi\in H_0^1(\Omega_1\setminus\overline\Omega;\,
\mathbb R^3)$, which satisfies
\begin{align*}
  {\rm div}\Psi
  =
 P-\overline P, \qquad
 \|\nabla\Psi\|_{L^2(\Omega_1\setminus\Omega)}
  \lesssim
 \|P-\overline P\|_{L^2(\Omega_1\setminus\Omega)}.
\end{align*}
Multiplying \eqref{G6.42} by $\Psi$ and integrating by parts, we get the following estimates
\begin{align*}
 \|P-\overline P\|_{L^2(\Omega_1\setminus\Omega)}^2
=&\,
 -\int_{\Omega_1\setminus\Omega}
 \tau:\nabla\Psi\,{\rm d}x
 -
 \int_{\Omega_1\setminus\Omega}
 \Psi\cdot
 \int_{\mathbb R^3}
 \mathbf Pg\,v\sqrt\mu\,{\rm d}v\,{\rm d}x\\
 \lesssim&\,
 \|\tau\|_2
 \|\nabla\Psi\|_{L^2(\Omega_1\setminus\Omega)}
 +
 \|\mathbf Pg\|_{L^{6/5,2}}
 \|\Psi\|_{L^{6,2}(\Omega_1\setminus\Omega)}\\
 \lesssim&\,
 \big (
     \|\{\mathbf I-\mathbf P\}f\|_\nu
     +
     \|\mathbf Pg\|_{L^{6/5,2}}
 \big )
 \|P-\overline P\|_{L^2(\Omega_1\setminus\Omega)},
\end{align*}
where we have used the bound \eqref{G5.8} on $\tau_{ij}$.  Thus, the following estimate holds:
\begin{align}\label{G6.43}
 \|P-\overline P\|_{L^2(\Omega_1\setminus\Omega)}
 \lesssim
 \|\{\mathbf I-\mathbf P\}f\|_\nu
 +
 \|\mathbf Pg\|_{L^{6/5,2}}.
\end{align}
Substituting  \eqref{G6.43} into \eqref{Ad5.73} , we obtain
\begin{align*}
  \bigg|
 \int_{\mathbb R^3}
 \widehat{\mathcal C}_s v\sqrt\mu\,{\rm d}v
 \bigg|
 \lesssim&\,
 \|\nabla\zeta\|_{L^2(\Omega^c)}
 \big(
     \|P-\overline P\|_{L^2(\Omega_1\setminus\Omega)}
     +
     \|\tau\|_{L^2(\Omega_1\setminus\Omega)}
 \big)\nonumber\\
 \lesssim&\,
 \|\{\mathbf I-\mathbf P\}f\|_\nu
 +
 \|\mathbf Pg\|_{L^{6/5,2}},
\end{align*}
which is the desired estimate \eqref{G6.38}.

Finally, we prove \eqref{G6.39}. Since
\begin{align*}
 \int_{\mathbb R^3}
 \widehat{\mathcal C}_s
 \frac{|v|^2-5}{2}\sqrt\mu\,{\rm d}v
=&\,
 (2\pi)^{-\frac{3}{2}}
 \int_{\Omega^c}
 \nabla\zeta\cdot
 \int_{\mathbb R^3}
 v\frac{|v|^2-5}{2}\sqrt\mu\,f
 \,{\rm d}v\,{\rm d}x\\
 =&\,
 (2\pi)^{-\frac{3}{2}}
 \int_{\Omega^c}
 \nabla\zeta\cdot
 \int_{\mathbb R^3}
 v\frac{|v|^2-5}{2}\sqrt\mu\,
 \{\mathbf I-\mathbf P\}f
 \,{\rm d}v\,{\rm d}x.
\end{align*}
Then by Cauchy-Schwarz inequality, we obtain
\begin{align*}
  \bigg|
 \int_{\mathbb R^3}
 \widehat{\mathcal C}_s
 \frac{|v|^2-5}{2}\sqrt\mu\,{\rm d}v
 \bigg|
 \lesssim
 \|\nabla\zeta\|_{L^2(\Omega^c)}
 \|\{\mathbf I-\mathbf P\}f\|_\nu
\lesssim
 \|\{\mathbf I-\mathbf P\}f\|_\nu,
\end{align*}
which is \eqref{G6.39}. The proof of Lemma \ref{L6.2} is complete.
\end{proof}

\begin{lem}\label{L6.3}
The solution $\mathbf{S}_2f$ belongs to $L^{3,\infty}(\Omega^c)\cap L^6(\Omega^c)$ and satisfies the following bound:
\begin{align}\label{G6.44}
 \|\mathbf S_2f\|_{6}
 +
 \|\mathbf S_2f\|_{L^{3,\infty}}
 \lesssim{}&
 \varepsilon^{-1}
 \|\{\mathbf I-\mathbf P\}f\|_\nu
 +
 \varepsilon^{-1}
 \|\mathbf Pg\|_{L^{6/5,2}}
 +
 \sqrt\varepsilon
 \|Z_{\gamma_-}(R)\|_{L^2(\partial\Omega)}.
\end{align}
\end{lem}

\begin{proof}
Substituting \eqref{G6.4} into \eqref{G5.37}, \eqref{G5.39} and \eqref{G5.40}, we have the following expression for $(\widehat{P}^{(2)},\widehat{b}^{(2)},\widehat{c}^{(2)})$:
\begin{align}\label{G6.45}
 \widehat b^{(2)}
 =&\,
 \frac{\mathfrak j\widehat\Pi}
      {\varepsilon\mathfrak v|k|^2}
 \int_{\mathbb R^3}
 \widehat{\mathcal C}_s v\sqrt\mu\,{\rm d}v
 -
 \frac{i\mathfrak j k}{|k|^2}
 \int_{\mathbb R^3}
 \widehat{\mathcal C}_s\sqrt\mu\,{\rm d}v,
 \\ \label{G6.46}
 \widehat P^{(2)}
 =&\,
 \frac43\varepsilon\mathfrak v\mathfrak j
 \int_{\mathbb R^3}
 \widehat{\mathcal C}_s\sqrt\mu\,{\rm d}v
 -
 \frac{i\mathfrak j k}{|k|^2}\cdot
 \int_{\mathbb R^3}
 \widehat{\mathcal C}_s v\sqrt\mu\,{\rm d}v,
 \\\label{G6.47}
 \widehat c^{(2)}
 =&\,
 \frac{\mathfrak j}
      {\varepsilon\kappa|k|^2}
 \int_{\mathbb R^3}
 \widehat{\mathcal C}_s
 \frac{|v|^2-5}{2}\sqrt\mu\,{\rm d}v,
\end{align}
where $\widehat a^{(2)}=\widehat P^{(2)}-\widehat c^{(2)}$.
Since $\mathfrak j$ is supported in $\{|k|\leq2\}$
and $\widehat\Pi(k)$ is bounded, one has
\begin{align*}
 \bigg|\frac{\mathfrak j\widehat\Pi}{|k|^2}\bigg|
 +
 \bigg|\frac{\mathfrak j}{|k|^2}\bigg|
 +
 \bigg|\frac{\mathfrak j k}{|k|^2}\bigg|
 +
 |\mathfrak j|
 \lesssim
 |k|^{-2}\mathbf 1_{\{|k|\leq2\}}\in L^{6/5}(\mathbb R^3 )
 \cap
 L^{3/2,\infty}(\mathbb R^3 ).
\end{align*}
\begin{comment}
where we have used
\begin{align*}
\int_{|k|\leq2}|k|^{-12/5}{\rm d}k=4\pi\int_0^2 r^{-2/5}\,{\rm d}r\lesssim 1,
\end{align*}
and
\begin{align*}
\lambda^{\frac32}\left|
 \left\{
 k\in\mathbb R^3:
 |k|^{-2}\mathbf 1_{\{|k|\leq2\}}>\lambda
  \right\}\right|
 \lesssim 1.
\end{align*}
\end{comment}

Next, we go back to physical space, and show that any $H \in L^{\frac65}(\mathbb{R}^3) \cap L^{\frac32,\infty}(\mathbb{R}^3)$ satisfies
\begin{align*}
 \|\mathcal F^{-1}H\|_{  L^{3,\infty}\cap L^6(\mathbb R^3 )}
 \lesssim
 \|H\|_{L^{6/5}\cap {L^{3/2,\infty}}(\mathbb R^3 )},
\end{align*} 
where $\mathcal{F}^{-1}$ is the inverse Fourier transform. By the Hausdorff--Young inequality, one has
\begin{align}\label{G6.48}
 \|\mathcal F^{-1}H\|_{L^6(\mathbb R^3 )}
 \lesssim
 \|H\|_{L^{6/5}(\mathbb R^3 )}.
\end{align}
For the weak-$L^3$ estimate, we use the boundedness of $\mathcal{F}^{-1}$ in the following spaces:
\begin{align*}
 \mathcal F^{-1}:L^1(\mathbb R^3)
 \longrightarrow L^\infty(\mathbb R^3),
 \qquad
 \mathcal F^{-1}:L^2(\mathbb R^3)
  \longrightarrow L^2(\mathbb R^3).
\end{align*}
By properties of Lorentz spaces, we have
\begin{align*}
 \big(
 L^1(\mathbb R^3 ),L^2(\mathbb R^3 )
 \big)_{\frac23,\infty}=
 L^{3/2,\infty}(\mathbb R^3 ),\qquad
 \big(
 L^\infty(\mathbb R^3 ),L^2(\mathbb R^3 )
 \big)_{\frac23,\infty}=
 L^{3,\infty}(\mathbb R^3 ).
\end{align*} 
Then by the interpolation theory, we deduce that
\begin{align}\label{G6.49}
 \|\mathcal F^{-1}H\|_{L^{3,\infty}(\mathbb R^3 )}
 \lesssim
 \|H\|_{L^{3/2,\infty}(\mathbb R^3 )}.
\end{align}

Applying  inequalities  \eqref{G6.48} and \eqref{G6.49} to \eqref{G6.45}--\eqref{G6.47}   we further obtain
\begin{comment}
\begin{align*} 
 \|b^{(2)}\|_{L^6}
 +
 \|b^{(2)}\|_{L^{3,\infty}}
 \lesssim&\,
 \varepsilon^{-1}
 \bigg|
 \int_{\mathbb R^3}
 \widehat{\mathcal C}_s v\sqrt\mu\,{\rm d}v
  \bigg|
 +
 \bigg|
 \int_{\mathbb R^3}
 \widehat{\mathcal C}_s\sqrt\mu\,{\rm d}v
 \bigg|,
 \\  
 \|P^{(2)}\|_{L^6}
 +
 \|P^{(2)}\|_{L^{3,\infty}}
 \lesssim&\,
  \bigg|
 \int_{\mathbb R^3}
 \widehat{\mathcal C}_s v\sqrt\mu\,{\rm d}v
  \bigg|
 +
 \varepsilon
 \bigg|
 \int_{\mathbb R^3}
 \widehat{\mathcal C}_s\sqrt\mu\,{\rm d}v
  \bigg|,
 \\  
 \|c^{(2)}\|_{L^6}
 +
 \|c^{(2)}\|_{L^{3,\infty}}
 \lesssim&\,
 \varepsilon^{-1}
  \bigg|
 \int_{\mathbb R^3}
 \widehat{\mathcal C}_s
 \frac{|v|^2-5}{2}\sqrt\mu\,{\rm d}v
  \bigg|,
\end{align*}
which implies
\end{comment}
\begin{align*} 
 \|\mathbf S_2f\|_{6}
 +
 \|\mathbf S_2f\|_{L^{3,\infty}}
 \lesssim
 \varepsilon^{-1}
 \bigg|
 \int_{\mathbb R^3}
 \widehat{\mathcal C}_s v\sqrt\mu\,{\rm d}v
 \bigg|
 +
 \varepsilon^{-1}
\bigg|
 \int_{\mathbb R^3}
 \widehat{\mathcal C}_s
 \frac{|v|^2-5}{2}\sqrt\mu\,{\rm d}v
\bigg|
 +
 \bigg|
 \int_{\mathbb R^3}
 \widehat{\mathcal C}_s\sqrt\mu\,{\rm d}v
\bigg|.
\end{align*}
Substituting the moments estimates  \eqref{G6.37}--\eqref{G6.39} in Lemma \ref{L6.2} into the above inequality, we obtain the desired inequality \eqref{G6.44}. The proof of Lemma \ref{L6.3} is complete.
\end{proof}

\subsection{Higher-order contribution}
We now estimate $\mathbf S_3f$ satisfying
\begin{align} \label{G6.50}
 ik\cdot\widehat b^{(3)}
 =&\,
 \widehat s_0^{(3)},\\ \label{G6.51}
 ik\widehat P^{(3)}
 +\varepsilon\mathfrak v|k|^2\widehat b^{(3)}
 +\frac{\varepsilon\mathfrak v}{3}
 k(k\cdot\widehat b^{(3)})
  =&\,
 \widehat{\underline s}^{(3)},
 \\\label{G6.52}
 ik\cdot\widehat b^{(3)}
 +\varepsilon\kappa|k|^2\widehat c^{(3)}
 =&\,
 \widehat s_4^{(3)}.
\end{align}
Here $\widehat P^{(3)}=\widehat a^{(3)}+\widehat c^{(3)}$ and
$\widehat{\mathbf s}^{(3)}
=(\widehat s_0^{(3)},
  \widehat{\underline s}^{(3)},
  \widehat s_4^{(3)})$ with
\begin{align*}
 \widehat s_0^{(3)}
 =&\,
 \mathfrak j
 \int_{\mathbb R^3}
 (k\cdot\widehat{\mathcal C}_r)
 \sqrt\mu\,{\rm d}v,
 \nonumber\\
 \widehat { s}_i^{(3)}
 =&\,
 \mathfrak j
 \bigg(
 \int_{\mathbb R^3}
 (k\cdot\widehat{\mathcal C}_r)
 v_i\sqrt\mu\,{\rm d}v
 -
 i\varepsilon k_j
 \int_{\mathbb R^3}
 \widehat{\mathcal C}\,
 \mathscr B_{ij}\,{\rm d}v
 -
 \varepsilon k_jk_l
 \int_{\mathbb R^3}
 v_l\mathscr B_{ij}
 \{\mathbf I-\mathbf P\}\widehat f^\zeta
 \,{\rm d}v
 \bigg),
 \nonumber\\
 \widehat s_4^{(3)}
 =&\,
 \mathfrak j
 \bigg (
 \int_{\mathbb R^3}
 (k\cdot\widehat{\mathcal C}_r)
 \frac{|v|^2-3}{2}\sqrt\mu\,{\rm d}v
 -
 i\varepsilon k_j
 \int_{\mathbb R^3}
 \widehat{\mathcal C}\,
 \mathscr A_{j}\,{\rm d}v
 -
 \varepsilon k_jk_l
 \int_{\mathbb R^3}
 v_l\mathscr A_{j}
 \{\mathbf I-\mathbf P\}\widehat f^\zeta
 \,{\rm d}v
 \bigg),
\end{align*}
where $\widehat{\mathcal{C}}$ and $\widehat{\mathcal{C}}_r$ are given in \eqref{G6.3} and \eqref{Gcr}. We first estimate velocity moments of $\widehat{\mathcal{C}}$ and $\widehat{\mathcal{C}}_r$.

\begin{lem}\label{L6.4}
For any $ \psi(v)\in
 \left\{
 \sqrt\mu,\;
 v_i\sqrt\mu,\, i=1,2,3,\;
 \frac{|v|^2-3}{2}\sqrt\mu
 \right\} $, we have
\begin{align}\label{G6.53}
 \bigg\|
 \int_{\mathbb R^3}
 \widehat{\mathcal C}_r(k,v)\psi(v)\,{\rm d}v
 \bigg\|_{ \infty }
 \lesssim
 \|\mathbf Pf\|_{6}
 +
 \|\{\mathbf I-\mathbf P\}f\|_\nu.
\end{align}
For $1\leq i,j\leq3$, we have
\begin{align}\label{G6.54}
\bigg\|
 \int_{\mathbb R^3}
 \widehat{\mathcal C}\,
 \mathscr B_{ij}\,{\rm d}v
 \bigg\|_{\infty}
 +
 \bigg\|
 \int_{\mathbb R^3}
 \widehat{\mathcal C}\,
 \mathscr A_{j}\,{\rm d}v
 \bigg\|_{\infty}
 \lesssim
 \|\mathbf Pf\|_{6}
 +
 \|\{\mathbf I-\mathbf P\}f\|_\nu.
\end{align}
\end{lem}
\begin{proof}
From \eqref{Gcr}, one has
\begin{align*}
 \int_{\mathbb R^3}
 \widehat{\mathcal C}_r(k,v)\psi(v)\,{\rm d}v
=
 -i(2\pi)^{-\frac{3}{2}}
 \int_0^1
 \int_{\Omega^c}
 x e^{-i\lambda k\cdot x}
 \int_{\mathbb R^3}
 \mathcal C(x,v)\psi(v)\,{\rm d}v
 \,{\rm d}x\,{\rm d}\lambda.
\end{align*}
Notice that $\mathcal{C} = f\, v \cdot \nabla_x \zeta$ and $\nabla_x\zeta$ has a compact support. We then obtain
\begin{align}\label{G6.55}
 \bigg|
 \int_{\mathbb R^3}
 \widehat{\mathcal C}_r(k,v)\psi(v)\,{\rm d}v
 \bigg| \lesssim&\,
 \int_{{\rm supp}\nabla\zeta}
 |x|\,|\nabla\zeta(x)|
 \int_{\mathbb R^3}
 |v|\,|f(x,v)|\,|\psi(v)|
 \,{\rm d}v\,{\rm d}x \nonumber\\
 \lesssim&\,
 \int_{{\rm supp}\nabla\zeta}
 \bigg[
 \bigg(
 \int_{\mathbb R^3}
 |\mathbf Pf(x,v)|^2\,{\rm d}v
 \bigg)^{\frac{1}{2}}
 +
\bigg(
 \int_{\mathbb R^3}
 \nu(v)|\{\mathbf I-\mathbf P\}f(x,v)|^2
 \,{\rm d}v
\bigg)^{\frac{1}{2}}
 \bigg]\,{\rm d}x\nonumber\\
  \lesssim&\,
 \|\mathbf Pf\|_{ 6}
 +
 \|\{\mathbf I-\mathbf P\}f\|_\nu.
\end{align}
Taking the supremum of   \eqref{G6.55} with respect to $k$   yields   \eqref{G6.53}.
Similar to \eqref{G6.55}, we have
\begin{align*}
 \bigg|
 \int_{\mathbb R^3}
 \widehat{\mathcal C}\,
 \mathscr B_{ij}\,{\rm d}v
 \bigg|
 +
 \bigg|
 \int_{\mathbb R^3}
 \widehat{\mathcal C}\,
 \mathscr A_{j}\,{\rm d}v
 \bigg|
 \lesssim&\,
 \int_{{\rm supp}\nabla\zeta}\,{\rm d}x
 \int_{\mathbb R^3}
 |v|\,|f(x,v)|
 \big(
 |\mathscr B_{ij}(v)|
 +
 |\mathscr A_{j}(v)|
 \big)
 \,{\rm d}v \nonumber\\
  \lesssim&\,
 \|\mathbf Pf\|_{ 6}
 +
 \|\{\mathbf I-\mathbf P\}f\|_\nu,
\end{align*}
which yields \eqref{G6.54}. The proof of Lemma \ref{L6.4} is complete.
\end{proof}

Now we can estimate ${\bf S}_{3}f$.

\begin{lem}\label{L6.5}
The higher-order contribution $\mathbf{S}_3f$ satisfies
\begin{align}\label{G6.56}
 \|\mathbf S_3f\|_2
 \lesssim
 \varepsilon^{-1}\|\mathbf Pf\|_{ 6}
 +
 \varepsilon^{-1}
 \|\{\mathbf I-\mathbf P\}f\|_\nu.
\end{align}
\end{lem}

\begin{proof} Recall the solution formula \eqref{G5.40}--\eqref{G5.37} for $(\widehat{P}^{(3)},\widehat{b}^{(3)},\widehat{c}^{(3)})$. We now bound the corresponding source terms.

Since $\mathfrak j$ is supported in $\{|k|\leq2\}$,
we obtain
\begin{align*}
 \bigg\|\frac{\mathfrak j}{|k|}\bigg\|_{2}^2
 \lesssim
 \int_{|k|\leq2}|k|^{-2}\,{\rm d}k
 \lesssim 1,
 \qquad \text{and}\qquad
 \bigg\|
 \frac{\mathfrak j k_jk_l}{|k|^2}
\bigg\|_{\infty}
 \lesssim1.
\end{align*}
Hence, from Lemma \ref{L6.4}, for any $ \psi(v)\in
 \left\{
 \sqrt\mu,\;
 v_i\sqrt\mu,\,i=1,2,3,\;
 \frac{|v|^2-3}{2}\sqrt\mu
 \right\} $, one has
\begin{align}\label{G6.57}
 \bigg\|
 \frac{\mathfrak j}{|k|^2}
 \int_{\mathbb R^3}
 (k\cdot\widehat{\mathcal C}_r)\psi(v)\,{\rm d}v
 \bigg\|_{2}
 \lesssim 
 \bigg\|\frac{\mathfrak j}{|k|}\bigg\|_{2}
 \bigg\|
 \int_{\mathbb R^3}
 \widehat{\mathcal C}_r\psi(v)\,{\rm d}v
 \bigg\|_{ \infty }
  \lesssim
 \|\mathbf Pf\|_6
 +
 \|\{\mathbf I-\mathbf P\}f\|_\nu,
\end{align}
and
\begin{align}\label{G6.58}
 \bigg\|
 \frac{\mathfrak j k_j}{|k|^2}
 \int_{\mathbb R^3}
 \widehat{\mathcal C}\,
 \mathscr B_{ij}\,{\rm d}v
\bigg\|_{2}
 +
 \bigg\|
 \frac{\mathfrak j k_j}{|k|^2}
 \int_{\mathbb R^3}
 \widehat{\mathcal C}\,
 \mathscr A_{j}\,{\rm d}v
 \bigg\|_{2}
 \lesssim
 \|\mathbf Pf\|_6
 +
 \|\{\mathbf I-\mathbf P\}f\|_\nu.
\end{align}
Moreover, by applying Plancherel's theorem, we have
\begin{align}\label{G6.59}
\bigg\|
 \frac{\mathfrak j k_jk_l}{|k|^2}
 \int_{\mathbb R^3}
 v_l\mathscr B_{ij}
 \{\mathbf I-\mathbf P\}\widehat f^\zeta
 \,{\rm d}v
\bigg\|_{2}
+
 \bigg\|
 \frac{\mathfrak j k_jk_l}{|k|^2}
 \int_{\mathbb R^3}
 v_l\mathscr A_{j}
 \{\mathbf I-\mathbf P\}\widehat f^\zeta
 \,{\rm d}v
 \bigg\|_{2}
 \lesssim
 \|\{\mathbf I-\mathbf P\}f\|_\nu.
\end{align}

Since $ {\rm supp}\mathfrak j
\subset\{|k|\leq2\}$, we use
\eqref{G6.57} with $\psi=\sqrt\mu$ to the expression of $\widehat{s}_0^{(3)}$ and get
\begin{align}\label{G6.60}
 \|\widehat s_0^{(3)}\|_2
 +
 \bigg\|
 \frac{\widehat s_0^{(3)}}{|k|}
 \bigg\|_2
 \lesssim
 \bigg\|
 \frac{\mathfrak j}{|k|^2}
 \int_{\mathbb R^3}
 (k\cdot\widehat{\mathcal C}_r)
 \sqrt\mu\,{\rm d}v
 \bigg\|_2
 \lesssim
 \|\mathbf Pf\|_6
 +
 \|\{\mathbf I-\mathbf P\}f\|_\nu.
\end{align}
Applying \eqref{G6.57} with $\psi = v_i \sqrt{\mu}$, \eqref{G6.57}-\eqref{G6.59} to $\widehat{\underline{s}}^{(3)}$, we obtain 
\begin{align}\label{G6.61}
 \bigg\|
 \frac{\widehat{\underline s}^{(3)}}{|k|^2}
 \bigg\|_2
 \lesssim&\,
 \sum_{i=1}^3
 \bigg\|
 \frac{\mathfrak j}{|k|^2}
 \int_{\mathbb R^3}
 (k\cdot\widehat{\mathcal C}_r)
 v_i\sqrt\mu\,{\rm d}v
 \bigg\|_2
 +
 \varepsilon\sum_{i,j=1}^3
 \bigg\|
 \frac{\mathfrak j k_j}{|k|^2}
 \int_{\mathbb R^3}
 \widehat{\mathcal C}\,
 \mathscr B_{ij}\,{\rm d}v
 \bigg\|_2
 \nonumber\\
 & +
 \varepsilon\sum_{i,j,l=1}^3
 \bigg\|
 \frac{\mathfrak j k_jk_l}{|k|^2}
 \int_{\mathbb R^3}
 v_l\mathscr B_{ij}
 \{\mathbf I-\mathbf P\}\widehat f^\zeta
 \,{\rm d}v
 \bigg\|_2
 \nonumber\\
 \lesssim&\,
 \|\mathbf Pf\|_6
 +
 \|\{\mathbf I-\mathbf P\}f\|_\nu.
\end{align}
Similarly,  we can obtain that
\begin{align}\label{G6.62}
 \bigg\|
 \frac{\widehat s_4^{(3)}-\widehat s_0^{(3)}}{|k|^2}
 \bigg\|_2
\lesssim&\,
 \bigg\|
 \frac{\mathfrak j}{|k|^2}
 \int_{\mathbb R^3}
 (k\cdot\widehat{\mathcal C}_r)
 \frac{|v|^2-5}{2}\sqrt\mu\,{\rm d}v
 \bigg\|_2+
 \varepsilon\sum_{j=1}^3
 \bigg\|
 \frac{\mathfrak j k_j}{|k|^2}
 \int_{\mathbb R^3}
 \widehat{\mathcal C}\,
 \mathscr A_{j}\,{\rm d}v
 \bigg\|_2
 \nonumber\\
 &+
 \varepsilon\sum_{j,l=1}^3
 \bigg\|
 \frac{\mathfrak j k_jk_l}{|k|^2}
 \int_{\mathbb R^3}
 v_l\mathscr A_{j}
 \{\mathbf I-\mathbf P\}\widehat f^\zeta
 \,{\rm d}v
 \bigg\|_2
 \nonumber\\
\lesssim&\,
 \|\mathbf Pf\|_6
 +
 \|\{\mathbf I-\mathbf P\}f\|_\nu.
\end{align}

Now we derive the estimates for $\widehat a^{(3)}$, $\widehat b^{(3)}$ and $\widehat{c}^{(3)}$.

\medskip
\noindent
\underline{\it Estimate of
$\widehat b^{(3)}$.} Recall from \eqref{G5.40} that
\begin{align*}
\widehat b^{(3)}
 =
 \frac{\widehat\Pi\,\widehat{\underline s}^{(3)}}
      {\varepsilon\mathfrak v|k|^2}-\frac{ik\widehat{s}_0^{(3)}}{|k|^2}.
\end{align*}
Note that $\widehat\Pi(k)$ is uniformly bounded. Then by virtue of inequalities \eqref{G6.60} and \eqref{G6.61}, we have
\begin{align}\label{G6.63}
 \|\widehat b^{(3)}\|_2
  \lesssim
 \varepsilon^{-1}
 \bigg\|
 \frac{\widehat{\underline s}^{(3)}}{|k|^2}
 \bigg\|_2+ \bigg\|
 \frac{\widehat{ s}^{(0)}}{|k|}
 \bigg\|_2
 \lesssim
 \varepsilon^{-1}\|\mathbf Pf\|_6
 +
 \varepsilon^{-1}
 \|\{\mathbf I-\mathbf P\}f\|_\nu.
\end{align}

\medskip
\noindent
\underline{\it Estimate of $\widehat P^{(3)}$.} Recall from \eqref{G5.37} that
\begin{align*}
 \widehat P^{(3)}
 =
 \frac43\varepsilon\mathfrak v\,
 \widehat s_0^{(3)}
 -
 \frac{ik\cdot\widehat{\underline s}^{(3)}}{|k|^2}.
\end{align*}
Thus, from \eqref{G6.60} and \eqref{G6.61}, we obtain that
\begin{align}\label{G6.64}
 \|\widehat P^{(3)}\|_2
  \lesssim
 \varepsilon\|\widehat s_0^{(3)}\|_2
 +
 \bigg\|
 \frac{\widehat{\underline s}^{(3)}}{|k|^2}
 \bigg\|_2
 \lesssim
 \|\mathbf Pf\|_6
 +
 \|\{\mathbf I-\mathbf P\}f\|_\nu.
\end{align}

\medskip
\noindent
\underline{\it Estimate of $\widehat c^{(3)}$.}  Recall \eqref{G5.38} for the definition of $\widehat{c}^{(3)}$:
\begin{align*}
 \widehat c^{(3)}
 =
 \frac{\widehat s_4^{(3)}-\widehat s_0^{(3)}}
      {\varepsilon\kappa|k|^2}.
\end{align*}
Applying \eqref{G6.62} to it yields
\begin{align}\label{G6.65}
 \|\widehat c^{(3)}\|_2
  \lesssim
 \varepsilon^{-1}
 \bigg\|
 \frac{\widehat s_4^{(3)}-\widehat s_0^{(3)}}{|k|^2}
 \bigg\|_2
  \lesssim
 \varepsilon^{-1}\|\mathbf Pf\|_6
 +
 \varepsilon^{-1}
 \|\{\mathbf I-\mathbf P\}f\|_\nu.
\end{align}

\medskip
\noindent
\underline{\it Estimate of $\widehat a^{(3)}$.}
It follows from
$\widehat a^{(3)}
=\widehat P^{(3)}-\widehat c^{(3)}$,   \eqref{G6.64} and \eqref{G6.65} that
\begin{align}\label{G6.66}
 \|\widehat a^{(3)}\|_2
  \lesssim
 \|\widehat P^{(3)}\|_2
 +
 \|\widehat c^{(3)}\|_2
  \lesssim
 \varepsilon^{-1}\|\mathbf Pf\|_6
 +
 \varepsilon^{-1}
 \|\{\mathbf I-\mathbf P\}f\|_\nu.
\end{align}
\begin{comment}
\textit{Step 5: Estimate of
$(\mathbf I-\widehat\Pi)\widehat b^{(3)}$.}

From \eqref{G6.50}, one has
\begin{align*}
 (\mathbf I-\widehat\Pi)\widehat b^{(3)}
 =
 \frac{k(k\cdot\widehat b^{(3)})}{|k|^2}
 =
 -\frac{ik\,\widehat s_0^{(3)}}{|k|^2}.
\end{align*}
Therefore, by utilizing \eqref{G6.60} gives
\begin{align}\label{G6.67}
 \|(\mathbf I-\widehat\Pi)\widehat b^{(3)}\|_2
 \lesssim
 \bigg\|
 \frac{\widehat s_0^{(3)}}{|k|}
 \bigg\|_2
\lesssim
 \|\mathbf P_0f\|_6
 +
 \|\{\mathbf I-\mathbf P_0\}f\|_\nu.
\end{align}
Combining \eqref{G6.67} with \eqref{G6.63}, we conclude that
\begin{align*}
 \|\widehat b^{(3)}\|_2
  \lesssim
 \|\widehat\Pi\,\widehat b^{(3)}\|_2
 +
 \|(\mathbf I-\widehat\Pi)\widehat b^{(3)}\|_2
  \lesssim
 \varepsilon^{-1}\|\mathbf P_0f\|_6
 +
 \varepsilon^{-1}
 \|\{\mathbf I-\mathbf P_0\}f\|_\nu.
\end{align*}
\end{comment}
Combining \eqref{G6.63}, \eqref{G6.65} and \eqref{G6.66} together and using  Plancherel  theorem, we have
\begin{align*}
 \|\mathbf S_3f\|_2
  \lesssim
 \|\widehat a^{(3)}\|_2
 +
 \|\widehat b^{(3)}\|_2
 +
 \|\widehat c^{(3)}\|_2
  \lesssim
 \varepsilon^{-1}\|\mathbf Pf\|_6
 +
 \varepsilon^{-1}
 \|\{\mathbf I-\mathbf P\}f\|_\nu.
\end{align*}
The proof of Lemma \ref{L6.5} is complete.
\end{proof}

\subsection{Contribution from \texorpdfstring{$\{\mathbf I-\mathbf P\}g$}{}} We now estimate $\mathbf S_4f$ satisfying \begin{align} \label{G6.68}
 ik\cdot\widehat b^{(4)}
 =&\,
 \widehat s_0^{(4)},\\ \label{G6.69}
 ik\widehat P^{(4)}
 +\varepsilon\mathfrak v|k|^2\widehat b^{(4)}
 +\frac{\varepsilon\mathfrak v}{3}
 k(k\cdot\widehat b^{(4)})
 =&\,
 \widehat{\underline s}^{(4)},
 \\ \label{G6.70}
 ik\cdot\widehat b^{(4)}
 +\varepsilon\kappa|k|^2\widehat c^{(4)}
 =&
 \widehat s_4^{(4)},
\end{align}
where $P^{(4)}=a^{(4)}+c^{(4)}$ and
$\widehat{\mathbf s}^{(4)}
=(\widehat s_0^{(4)},
  \widehat{\underline s}^{(4)},
  \widehat s_4^{(4)})$
is given by
\begin{align*} 
 \widehat s_0^{(4)}
 =&\,
 0,
 \nonumber\\
 \widehat {  s}_i^{(4)}
 =&\,
 -i\varepsilon\mathfrak j k_j
 \int_{\mathbb R^3}
 \widehat{\zeta g}\,
 \mathscr B_{ij}\,{\rm d}v,
 \nonumber\\
 \widehat s_4^{(4)}
 =&\,
 -i\varepsilon\mathfrak j k_j
 \int_{\mathbb R^3}
 \widehat{\zeta g}\,
 \mathscr A_{j}\,{\rm d}v.
\end{align*}

\begin{lem}\label{L6.6}
The solution $\mathbf{S}_4f$ satisfies
\begin{align} \label{G6.71}
 \|\mathbf S_4f\|_6
 &\lesssim
 \|\nu^{-\frac{1}{2}}\{\mathbf I-\mathbf P\}g\|_{L_{v}^2(L^2_{x})},
 \\ \label{G6.72}
 \|\mathbf S_4f\|_{L^{3,\infty}}
 &\lesssim
 \|\nu^{-\frac{1}{2}}\{\mathbf I-\mathbf P\}g\|_{ L^2_v(L ^{3/2,\infty}_{x}) }.
\end{align}
\end{lem}

\begin{proof}
 For any   $\psi\in\{\mathscr B_{ij},\mathscr A_{j}\}$, we have
 \begin{align}\label{G6.73}
 \bigg\|
 \int_{\mathbb R^3}
 \zeta g\,\psi\,{\rm d}v
 \bigg\|_2
  \lesssim
 \|\nu^{\frac{1}{2}}\psi\|_{L_v^2}
 \|\nu^{-\frac{1}{2}}\zeta \{\mathbf I-\mathbf P\}g\|_2
 \lesssim
 \|\nu^{-\frac{1}{2}}\{\mathbf I-\mathbf P\}g\|_{L_{v}^2(L^2_{x})},
\end{align}
and
\begin{align}\label{G6.74}
 \bigg\|
 \int_{\mathbb R^3}
 \zeta g\,\psi\,{\rm d}v
 \bigg\|_{L^{3/2,\infty}}
 \lesssim&\,
 \int_{\mathbb R^3}
 |\nu^{\frac{1}{2}}(v)\psi(v)|
 \|\nu^{-\frac{1}{2}}(v)\{\mathbf I-\mathbf P\}g(\cdot,v)\|_{L ^{3/2,\infty}}
 \,{\rm d}v\nonumber\\
  \lesssim&\,
 \|\nu^{-\frac{1}{2}}\{\mathbf I-\mathbf P\}g\|_{ L^2_v( L_{x}^{3/2,\infty}) }.
\end{align}
Since $\mathfrak{j}$ is smooth in $k$ and has a compact support, then for $k \neq 0$ and $|\alpha| \leq 2$,  we obtain 
\begin{align}\label{G6.75}
 \bigg|
 \partial_k^\alpha
 \bigg(
 \frac{\mathfrak j\widehat\Pi k_\ell k_j}
      {|k|^2}
 \bigg)
 \bigg|
 +
 \bigg|
 \partial_k^\alpha
 \bigg(
 \frac{\mathfrak j k_\ell k_j}{|k|^2}
 \bigg)
 \bigg|
 +
 \bigg|
 \partial_k^\alpha
 \bigg(
 \frac{\mathfrak j k_\ell k_i k_j}{|k|^2}
 \bigg)
 \bigg|
 \lesssim 
 |k|^{-|\alpha|}.
\end{align}
By the Mihlin-Hormander's \cite[Theorem 6.2.7]{Grafakos-250} multiplier theorem, it follows from \eqref{G6.75}  that the associated Fourier multiplier operators with symbols
$\frac{\mathfrak j\widehat\Pi k_\ell k_j}  {|k|^2}$, $\frac{\mathfrak j k_\ell k_j}{|k|^2}$ and $\frac{\mathfrak j k_\ell k_i k_j}{|k|^2}$
are bounded on
$L^p(\mathbb R^3)$ for any $1<p<\infty$.
Note that
\begin{align*}
 \big(
 L^{4/3}(\mathbb R^3),L^2(\mathbb R^3)
 \big)_{1/3,\infty}
 =
 L^{3/2,\infty}(\mathbb R^3),
\end{align*}
we obtain boundedness of all these operators on
$L^{3/2,\infty}(\mathbb R^3)$ by Riesz-Thorin interpolation {\cite[Theorem 5.3.2]{Bergh-Book-1976}}.

\begin{comment}
By virtue of the Mihlin multiplier theorem and  interpolation, the multipliers in \eqref{G6.75} are bounded in both $L^2(\mathbb R^3)$ and $L^{3/2,\infty}(\mathbb R^3)$.
\end{comment}
Now we estimate $\widehat{a}^{(4)}$, $\widehat{b}^{(4)}$, and $\widehat{c}^{(4)}$ into the following four steps:

\medskip
\noindent
\textit{Step 1: Estimate of $ b^{(4)}$.} From \eqref{G5.40} and $\widehat s_0^{(4)}=0$, we have 
\begin{align*}
 \widehat b^{(4)}=
 -\mathfrak j\frac{i\widehat\Pi_{\cdot,m}k_j}
       {\mathfrak v|k|^2}
 \int_{\mathbb R^3}
 \widehat{\zeta g}\,
 \mathscr B_{mj}\,{\rm d}v.
\end{align*}
In particular, we have
\begin{align*}
 \widehat{\partial_\ell b^{(4)}}
 =
 \mathfrak j\frac{\widehat\Pi_{\cdot,m}k_\ell k_j}
      {\mathfrak v|k|^2}
 \int_{\mathbb R^3}
 \widehat{\zeta g}\,
 \mathscr B_{mj}\,{\rm d}v.
\end{align*}
Then from \eqref{G6.73}, \eqref{G6.74} and boundedness of $\frac{\mathfrak{j}\widehat{\Pi}k_ik_j}{|k|^2}$ in $L^2(\mathbb{R}^3)$ and $L^{3/2,\infty}(\mathbb{R}^3)$, we obtain
\begin{align}\label{G6.76}
\|  b^{(4)}\|_6 &\,
 \lesssim
 \|\nabla b^{(4)}\|_2
 \lesssim
 \|\nu^{-\frac{1}{2}}\{\mathbf I-\mathbf P\}g\|_{L_{v}^2(L^2_{x})},
 \\\label{G6.77}
\|b^{(4)}\|_{L^{3,\infty}}&\, 
 \lesssim \|\nabla b^{(4)}\|_{L^{3/2,\infty}}
 \lesssim
 \|\nu^{-\frac{1}{2}}\{\mathbf I-\mathbf P\}g\|_{L^2_v(L^{ 3/2,\infty}_{x})}.
\end{align}

\medskip
 \noindent
\textit{Step 2: Estimate of $P^{(4)}$.} From \eqref{G5.37}, we have
\begin{align*}
 \widehat P^{(4)}
 =
 -\frac{ik\cdot\widehat{\underline s}^{(4)}}{|k|^2}
  =
 -\frac{\varepsilon\mathfrak j k_i k_j}{|k|^2}
 \int_{\mathbb R^3}
 \widehat{\zeta g}\,
 \mathscr B_{ij}\,{\rm d}v,
\end{align*}
which implies
\begin{align*}
 \widehat{\partial_\ell P^{(4)}}
 =
 -\frac{i\varepsilon\mathfrak j k_\ell k_i k_j}
       {|k|^2}
 \int_{\mathbb R^3}
 \widehat{\zeta g}\,
 \mathscr B_{ij}\,{\rm d}v.
\end{align*}
Similar to \eqref{G6.76}--\eqref{G6.77}, we have
\begin{align}\label{G6.78}
 \|P^{(4)}\|_6
 \lesssim&\,
 \|\nabla P^{(4)}\|_2
 \lesssim
 \varepsilon\|\nu^{-\frac{1}{2}}\{\mathbf I-\mathbf P\}g\|_{L_{v}^2(L^2_{x})},
 \\\label{G6.79}
 \|P^{(4)}\|_{L^{3,\infty}}
 \lesssim&\,
 \|\nabla P^{(4)}\|_{L^{3/2,\infty}}
 \lesssim
 \varepsilon
 \|\nu^{-\frac{1}{2}}\{\mathbf I-\mathbf P\}g\|_{ L^2_v(L ^{3/2,\infty}_{x}) }.
\end{align}
\medskip
\noindent
\textit{Step 3: Estimate of $c^{(4)}$.}
From \eqref{G5.38}, we deduce that
\begin{align*}
 \widehat c^{(4)}
  =
 \frac{\widehat s_4^{(4)}}
      {\varepsilon\kappa|k|^2}
=
 -\frac{i\mathfrak j k_j}{\kappa|k|^2}
 \int_{\mathbb R^3}
 \widehat{\zeta g}\,
 \mathscr A_{j}\,{\rm d}v,
\end{align*}
which leads to
\begin{align*}
 \widehat{\partial_\ell c^{(4)}}
 =
 \frac{\mathfrak j k_\ell k_j}{\kappa|k|^2}
 \int_{\mathbb R^3}
 \widehat{\zeta g}\,
 \mathscr A_{j}\,{\rm d}v.
\end{align*}
Similar to  \eqref{G6.76}–\eqref{G6.77}, we derive
\begin{align}\label{G6.80}
 \|c^{(4)}\|_6
 \lesssim&\,
 \|\nabla c^{(4)}\|_2
 \lesssim
 \|\nu^{-\frac{1}{2}}\{\mathbf I-\mathbf P\}g\|_{L_{v}^2(L^2_{x})},
 \\ \label{G6.81}
 \|c^{(4)}\|_{L^{3,\infty}}
 \lesssim&\,
 \|\nabla c^{(4)}\|_{L^{3/2,\infty}}
 \lesssim
 \|\nu^{-\frac{1}{2}}\{\mathbf I-\mathbf P\}g\|_{ L^2_v(L ^{3/2,\infty}_{x}) }.
\end{align}

\medskip
\noindent
\textit{Step 4: Estimate of $a^{(4)}$.}
Making use of $a^{(4)}=P^{(4)}-c^{(4)}$ and the estimates \eqref{G6.78}--\eqref{G6.81}, we further obtain
\begin{align}\label{G6.82}
 \|a^{(4)}\|_6
 \lesssim&\,
 \|P^{(4)}\|_6+\|c^{(4)}\|_6
 \lesssim
 \|\nu^{-\frac{1}{2}}\{\mathbf I-\mathbf P\}g\|_{L_{v}^2(L^2_{x})},
 \\ \label{G6.83}
 \|a^{(4)}\|_{L^{3,\infty}}
 &\lesssim
 \|P^{(4)}\|_{L^{3,\infty}}
 +
 \|c^{(4)}\|_{L^{3,\infty}}
 \lesssim
 \|\nu^{-\frac{1}{2}}\{\mathbf I-\mathbf P\}g\|_{ L^2_v(L ^{3/2,\infty}_{x}) }.
\end{align}
Combining \eqref{G6.76}--\eqref{G6.83} together, we obtain \eqref{G6.71}--\eqref{G6.72}. The proof of Lemma \ref{L6.6} is complete.
\end{proof}

\subsection{Contribution from \texorpdfstring{$\mathbf{P}g$}{}} Now we estimate $\mathbf{S}_5$ generated by macroscopic part of $g$. This term is more delicate, since we need control it by a weaker norm $\|\mathbf 1_{\Omega^c}\mathbf{P}g\|_{\dot{B}^{-3/2}_{2,\infty}}$ instead of $L^1$ to match the error bounds arising from the Navier-Stokes approximation. Recall that $\mathbf S_5$ satisfies
\begin{align}\label{G6.84}
 ik\cdot\widehat b^{(5)}=&\,
 \widehat s_0^{(5)},
 \\ \label{G6.85}
 ik\widehat P^{(5)}
 +\varepsilon\mathfrak v|k|^2\widehat b^{(5)}
 +\frac{\varepsilon\mathfrak v}{3}
 k(k\cdot\widehat b^{(5)})
 =&\,
 \widehat{\underline s}^{(5)},
 \\ \label{G6.86}
 ik\cdot\widehat b^{(5)}
 +\varepsilon\kappa|k|^2\widehat c^{(5)}
 =&\,
 \widehat s_4^{(5)},
\end{align}
where $\widehat P^{(5)}=\widehat a^{(5)}+\widehat c^{(5)}$ and
\begin{align*}
 \widehat{\mathbf s}^{(5)}
 =
 \begin{pmatrix}
  \widehat s_0^{(5)}
  \\
  \widehat{\underline s}^{(5)}
  \\
  \widehat s_4^{(5)}
 \end{pmatrix}
 =
 \mathfrak j(k)
 \int_{\mathbb R^3}
 \widehat{\zeta\mathbf Pg}
 \begin{pmatrix}
  1
  \\
  v
  \\
  \dfrac{|v|^2-3}{2}
 \end{pmatrix}
 \sqrt\mu\,{\rm d}v.
\end{align*}

\begin{lem}\label{L6.7}
The solution $\mathbf S_5f$ satisfies the following bound:
\begin{align}\label{G6.87}
 \|\mathbf S_5f\|_6
 \lesssim&\,
 \varepsilon^{-1}
 \|\mathbf Pg\|_{L^{6/5,2}},
\end{align}
\begin{align}\label{G6.88}
 \|\mathbf S_5f\|_{L^{3,\infty}}
 \lesssim&\,
 \varepsilon^{-1}
 \|\mathbf{1}_{\Omega^c}\mathbf Pg\|_{\dot B^{-3/2}_{2,\infty}}.
\end{align}
\end{lem}

\begin{proof}
Substituting $\widehat{\mathbf s}^{(5)}$ into \eqref{G5.37}, \eqref{G5.38} and \eqref{G5.40}, we obtain
\begin{align} \label{G6.89}
 \widehat b^{(5)}
 =&\,
 \frac{\widehat\Pi\,\widehat{\underline s}^{(5)}}
      {\varepsilon\mathfrak v|k|^2}
 -
 \frac{ik\,\widehat s_0^{(5)}}{|k|^2},
 \\  \label{G6.90}
 \widehat c^{(5)}
 =&\,
 \frac{\widehat s_4^{(5)}-\widehat s_0^{(5)}}
      {\varepsilon\kappa|k|^2},
 \\  \label{G6.91}
 \widehat P^{(5)}
 =&\,
 \frac43\varepsilon\mathfrak v\,\widehat s_0^{(5)}
 -
 \frac{ik\cdot\widehat{\underline s}^{(5)}}{|k|^2},
\end{align}
and $ \widehat a^{(5)}
 =
 \widehat P^{(5)}-\widehat c^{(5)}$.

We first prove \eqref{G6.87}.  The boundedness of
$\mathfrak j(k)$ on $L^{6/5,2}$ implies
\begin{align}\label{G6.92}
\|{   s}_i^{(5)}\|_{L^{6/5,2}}
  \lesssim
 \|\zeta\mathbf Pg\|_{L^{6/5,2}}
 \lesssim
 \|\mathbf Pg\|_{L^{6/5,2}},~~i=0,1,\cdots 4.
\end{align}
From Lemmas \ref{PropNZG3.1}--\ref{PropNZG3.2}, we have
\begin{align}\label{G6.93}
 \|(-\Delta)^{-1}{  s}_i^{(5)}\|_{L^{6,2}}
 +
 \|\nabla(-\Delta)^{-1}{  s}_i^{(5)}\|_2
 \lesssim
 \|s_i^{(5)}\|_{L^{6/5,2}}, ~~i=0,1,\cdots 4.
\end{align}
Since $ {\rm supp}\widehat s_i^{(5)}\subset\{|k|\leq2\} $, then by Bernstein's inequality, we  obtain  
\begin{align}\label{G6.94}
  \|\nabla(-\Delta)^{-1}s_i^{(5)}\|_6
 +\|s_i^{(5)}\|_6\lesssim
 \|\nabla(-\Delta)^{-1}s_i^{(5)}\|_2+\|(-\Delta)^{-1}s_i^{(5)}\|_{L^{6,2}}
 \lesssim
 \|s_i^{(5)}\|_{L^{6/5,2}}.
\end{align}
Substituting \eqref{G6.92}--\eqref{G6.94} into
\eqref{G6.89}--\eqref{G6.91},  we further obtain
\begin{align*}
  \|b^{(5)}\|_6+\|c^{(5)}\|_6+\|P^{(5)}\|_6 \lesssim&\,
 \sum_{i=0}^4
 \big(
 \varepsilon^{-1}
 \|(-\Delta)^{-1}s_i^{(5)}\|_{L^{6,2}}
 +
 \|\nabla(-\Delta)^{-1}s_i^{(5)}\|_6
 +
 \varepsilon\|s_i^{(5)}\|_6
 \big)\\
 \lesssim&\,
 \varepsilon^{-1}
 \|\mathbf Pg\|_{L^{6/5,2}}.
\end{align*}
Thus, \eqref{G6.87} follows.

Next, we prove \eqref{G6.88}. On each dyadic annulus $|k|\sim2^j$, we obtain, from \eqref{G6.89}-\eqref{G6.91}, that
\begin{align}\label{G6.96}
 \|\dot\Delta_j b^{(5)}\|_2
 \lesssim&\,
 \varepsilon^{-1}2^{-2j}
 \|\dot\Delta_j\underline s^{(5)}\|_2
 +
 2^{-j}\|\dot\Delta_j s_0^{(5)}\|_2,
 \\ \label{G6.97}
 \|\dot\Delta_j P^{(5)}\|_2
 \lesssim&\,
 \varepsilon\|\dot\Delta_j s_0^{(5)}\|_2
 +
 2^{-j}\|\dot\Delta_j\underline s^{(5)}\|_2,
 \\ \label{G6.98}
 \|\dot\Delta_j c^{(5)}\|_2
 \lesssim&\,
 \varepsilon^{-1}2^{-2j}
 \big(
 \|\dot\Delta_j s_4^{(5)}\|_2
 +
 \|\dot\Delta_j s_0^{(5)}\|_2
 \big).
\end{align}
Since $ {\rm supp}\widehat s_i^{(5)}
\subset\{|k|\le2\}$, by using $2^{j}\lesssim 1$, we have
\begin{align*}
2^{-j}
 \lesssim
 \varepsilon^{-1}2^{-2j}.
\end{align*}
Then combining \eqref{G6.96}--\eqref{G6.98} together and using $a^{(5)}=P^{(5)}-c^{(5)}$, we deduce that
\begin{align*}
 2^{\frac{j}{2}}
 \big(
 \|\dot\Delta_j a^{(5)}\|_2
 +
 \|\dot\Delta_j b^{(5)}\|_2
 +
 \|\dot\Delta_j c^{(5)}\|_2
 \big) \lesssim
 \varepsilon^{-1}2^{-\frac{3j}{2}}
 \sum_{i=0}^4
 \|\dot\Delta_j s_i^{(5)}\|_2,
 \end{align*}
 which implies
 $$
 \|(a^{(5)},b^{(5)},c^{(5)})\|_{\dot{B}^{1/2}_{2,\infty}(\mathbb{R}^3)}\lesssim \varepsilon^{-1}\sum_{i=0}^4\|\widehat{s}_i^{(5)}\|_{\dot{B}^{-3/2}_{2,\infty}(\mathbb{R}^3)}.
 $$
Using the embedding 
$\dot B^{1/2}_{2,\infty}(\mathbb R^3)\hookrightarrow L^{3,\infty}(\mathbb R^3)$ in Lemma \ref{PropNZG3.2}, we conclude that
\begin{align*}
 \|\mathbf S_5f\|_{L^{3,\infty}}
 \lesssim&\,
 \|(a^{(5)},b^{(5)},c^{(5)}\|_{\dot B^{1/2}_{2,\infty}(\mathbb{R}^3)}
 \lesssim 
 \varepsilon^{-1}
 \|\mathbf{\widehat{s}}^{(5)}\|_{\dot B^{-3/2}_{2,\infty}(\mathbb{R}^3)}\lesssim \|\mathbf{1}_{\Omega^c} \mathbf Pg\|_{\dot{B}^{-3/2}_{2,\infty}(\mathbb R^3)},
\end{align*}
which proves \eqref{G6.88}.
\begin{comment}
Since $1-\zeta\in C_c^\infty(\mathbb R^3)$ and
$\dot B^{3/2}_{2,1}(\mathbb R^3)\hookrightarrow L^\infty(\mathbb R^3)$, for
$\varphi\in\mathcal S(\mathbb R^3)$, one has
\begin{align*}
 \|\zeta\varphi\|_{\dot B^{3/2}_{2,1}}
 \lesssim&\,
 \|\varphi\|_{\dot B^{3/2}_{2,1}}
 +
 \|(1-\zeta)\varphi\|_{\dot B^{3/2}_{2,1}}\\
 \lesssim&\,
 \big(1+\|1-\zeta\|_\infty\big)
 \|\varphi\|_{\dot B^{3/2}_{2,1}}
 +
 \|1-\zeta\|_{\dot B^{3/2}_{2,1}}\|\varphi\|_\infty\\
 \lesssim&\,
 \|\varphi\|_{\dot B^{3/2}_{2,1}}.
\end{align*}
Thus, through the dual argument in the homogeneous Besov space, we get
\begin{align}\label{G6.95}
 \|\zeta\mathbf Pg\|_{\dot B^{-3/2}_{2,\infty}}
 \lesssim 
 \|\mathbf Pg\|_{\dot B^{-3/2}_{2,\infty}}.
\end{align}
\end{comment}
\end{proof}

\subsection{Proof of Proposition \ref{P6.8}} Recall \eqref{G6.13}. Since $1-\zeta$ has  a  bounded support, it holds that
\begin{align}\label{G6.100}
 \|(1-\zeta)\mathbf Pf\|_3
 \lesssim
 \|\mathbf Pf\|_6.
\end{align}
From Lemmas \ref{L6.1} and \ref{L6.5}, one has
\begin{align}\label{G6.101}
 \varepsilon\|\mathbf S_1f+\mathbf S_3f\|_2
 \lesssim 
 \|\mathbf Pf\|_6
 +
 \|\{\mathbf I-\mathbf P\}f\|_\nu+
 \varepsilon\|\nu^{-\frac{1}{2}}g\|_{L_v^2(L^2_{x})}
 +
 \|\mathbf Pg\|_{L^{6/5,2}}.
\end{align}
Using the $L^6$ estimates for $\mathbf S_2f$, $\mathbf S_4f$, and $\mathbf S_5f$ derived in Lemmas \ref{L6.3}, \ref{L6.6}, and \ref{L6.7}, we have
\begin{align}\label{G6.102}
 \|\mathbf S_1f+\mathbf S_3f\|_6
 =&\,
 \|\zeta\mathbf Pf
       -\mathbf S_2f-\mathbf S_4f-\mathbf S_5f\|_6\nonumber\\
 \lesssim&\,
 \|\mathbf Pf\|_6
 +
 \|\mathbf S_2f\|_6
 +
 \|\mathbf S_4f\|_6
 +
 \|\mathbf S_5f\|_6.\nonumber\\
 \lesssim&\,
 \|\mathbf Pf\|_6
 +
 \varepsilon^{-1}
 \|\{\mathbf I-\mathbf P\}f\|_\nu
 +
 \|\nu^{-\frac{1}{2}}g\|_{L_v^2(L^2_{x})}\nonumber\\
& +
 \varepsilon^{-1}
 \|\mathbf Pg\|_{L^{6/5,2}}
 +
 \sqrt\varepsilon
 \|Z_{\gamma_-}(R)\|_{L^2(\partial\Omega)}.    
\end{align}
Then using \eqref{G6.101}, \eqref{G6.102}, H\"{o}lder's and Young's inequalities, we further obtain 
\begin{align}\label{G6.103}
   \sqrt\varepsilon
 \|\mathbf S_1f+\mathbf S_3f\|_3
 \lesssim&\,
 \big(
 \varepsilon\|\mathbf S_1f+\mathbf S_3f\|_2
 \big)^{\frac{1}{2}}
 \|\mathbf S_1f+\mathbf S_3f\|_6^{\frac{1}{2}}
 \nonumber\\
 \lesssim&\,
 \|\mathbf Pf\|_6
 +
 \varepsilon^{-1}
 \|\{\mathbf I-\mathbf P\}f\|_\nu
 +
 \|\nu^{-\frac{1}{2}}g\|_{L_v^2(L^2_{x})}
 \nonumber\\
 & +
 \varepsilon^{-1}
 \|\mathbf Pg\|_{L^{6/5,2}}
 +
 \sqrt\varepsilon
 \|Z_{\gamma_-}(R)\|_{L^2(\partial\Omega)}.   
\end{align}

Combining \eqref{G6.44}, \eqref{G6.72} and \eqref{G6.88} yields
\begin{align*}
 \sqrt\varepsilon
 \|\mathbf S_2f\|_{L^{3,\infty}}
 \lesssim&\,
 \varepsilon^{-\frac{1}{2}}
 \|\{\mathbf I-\mathbf P\}f\|_\nu
 +
 \varepsilon^{-\frac{1}{2}}
 \|\mathbf Pg\|_{L^{6/5,2}}
 +
 \varepsilon
 \|Z_\gamma(R)\|_{L^2(\partial\Omega)},
 \\
 \sqrt\varepsilon
 \|\mathbf S_4f\|_{L^{3,\infty}}
 \lesssim &\,
 \sqrt\varepsilon
 \|\nu^{-\frac{1}{2}}g\|_{L^2_v(L^{3/2,\infty}_{x})},
 \\
 \sqrt\varepsilon
 \|\mathbf S_5f\|_{L^{3,\infty}}
 \lesssim&\,
 \varepsilon^{-\frac{1}{2}}
 \|\mathbf{1}_{\Omega^c}\mathbf Pg\|_{\dot B^{-3/2}_{2,\infty}},
\end{align*}
which, together with \eqref{G6.103} and the embedding $L^3(\mathbb R^3)\hookrightarrow L^{3,\infty}(\mathbb R^3)$, lead to \eqref{G6.99}.
\qed\\

\subsection{Construction of linear solution} With Propositions \ref{prop2.6}, \ref{prop2.7}, \ref{Prop4.2} and \ref{P6.8} in hand, we are ready to establish the linear theory in Theorem \ref{Th linear}.

\begin{proof}[\bf Proof of Theorem \ref{Th linear}]
By \eqref{G2.27} and the embedding
$L^{6,2}(\mathbb R^3)\hookrightarrow L^6(\mathbb R^3)$, we have
\begin{align}\label{G6.104}
 \sqrt\varepsilon\|wf\|_\infty
 \lesssim
 \varepsilon^{-1}
 \|\{\mathbf I-\mathbf P\}f\|_\nu
 +
 \|\mathbf Pf\|_{L^{6,2}}
 +
 \sqrt\varepsilon|wR|_{\infty,-}
 +
 \varepsilon^{\frac{3}{2}}\|\nu^{-1}wg\|_\infty.
\end{align}
Combining \eqref{G6.104} with $L^2$-microscopic estimate \eqref{G2.16}, $L^{6,2}$-macroscopic estimate \eqref{G4.6}, and $L^{3,\infty}$-macroscopic estimate \eqref{G6.99}, we deduce that
\begin{align*} 
 \|f\|_{\mathcal X}^2
 \lesssim &\,\eta  \|f\|_{\mathcal X}^2+C_\eta \mathcal M(g,R),
\end{align*}
where $\eta\in (0,1)$ is arbitrary. Taking $\eta$ sufficiently small, we obtain \eqref{Th ineq}. Based on this a priori estimate, the existence of solution to the linear problem \eqref{linear problem} can be established by a similar iteration approach as in  \cite[Lemma 3.5]{DHWZ}. We omit the detail for brevity. The proof of Theorem \ref{Th linear} is therefore complete.
\end{proof}    

\section{Regularity estimates of Navier-Stokes flow}\label{sec6}
In this section, we construct the stationary solution to the following Navier-Stokes system in the 3D exterior domain with a small tangential velocity $u_b$ tangent to the boundary:\begin{align}\label{LNZA.1}
 u\cdot\nabla u+\nabla p
 =&\,\mathfrak v\Delta u,
 \qquad \nabla\cdot u=0
 \quad\text{in}\,\,\Omega^c,\\ \label{LNZA.2}
 u|_{\partial\Omega}
 =&\,u_b,\,\,
 \qquad
 \lim_{|x|\to\infty}u(x)=0.
\end{align}
Recall the solution spaces $\mathbb{Y}_{\rm NS}$ and  $\mathbb{Y}_{\rm L}$ defined in \eqref{Yns} and \eqref{KYsol} respectively. We first present the following well-posedness theory in $\mathbb{Y}_{\rm L}$ established by Kozono and Yamazaki \cite{HY-Math ann-1998}.

\begin{prop}[{\!\!\cite{HY-Math ann-1998}}]\label{LA.1}
Let 
$u_b\in C^{2,\alpha}(\partial\Omega )$ with $\alpha\in (0,1)$ satisfying
$u_b\cdot n=0$. If
$  \delta:=\|u_b\|_{C^{2,\alpha}(\partial\Omega)}$
is sufficiently small, then the Navier-Stokes equations \eqref{LNZA.1}--\eqref{LNZA.2}
admit a unique solution $(u,p)$ in  $\mathbb Y_{\rm L}$. Moreover, the solution satisfies
\begin{align}\label{LNZA.3}
 &\|u\|_{L^{3,\infty}\cap L^{6,2}}+\|(\nabla u,p)\|_{L^{3/2,\infty}\cap L^2}
 \lesssim \delta.
\end{align}
\end{prop}
\begin{rem}
From the Lorentz-H\"older inequality \eqref{PA2}, we have the following product estimates:
\begin{align}
\left\||u|^2\right\|_{L^{3/2,\infty}(\Omega^c)}+\left\||u||\nabla u\right|\|_{L^{6/5,2}(\Omega^c)}\lesssim \delta^2.\label{LNZA.3-1}
\end{align}
\end{rem}
\begin{proof}
Since $u_b\cdot n=0,$ then taking $\ell=1$ in \cite[Lemma 2.4]{KMT-CPDE-2012}, there exists a vector field $E$, supported in a bounded neighborhood of $\partial\Omega$, such that
\begin{align*}
 \nabla\cdot E=0,
 \qquad E|_{\partial\Omega}=u_b,
 \qquad
 \|E\|_{C^{1,\alpha}(\overline{\Omega^c})}\lesssim \delta.
\end{align*}
Since $E$ has a compact support, we have
\begin{align} \label{LNZA.4}
 \|E\|_{L^{3,\infty}\cap L^{6,2}}
 +\|\nabla E\|_{L^{3/2,\infty}\cap L^2}
 \lesssim\delta.
\end{align}

Let $\tilde{u}=u-E$. Then  $\tilde{u}$ satisfies
\begin{equation}
\left\{
\begin{aligned}\label{LNZA.1-2}
-\mathfrak v \Delta \tilde{u}+\nabla \tilde{p}
 =&\,\nabla \cdot \left[F_1(\tilde{u})+N(\tilde{u},\tilde{u})+F_2(E)
 \right],
 \quad \nabla\cdot \tilde{u}=0
 \quad\text{in}\,\,\Omega^c,\\
 \tilde{u}|_{\partial\Omega}
 =&\,0,\,\,
 \qquad
 \lim_{|x|\to\infty}\tilde{u}(x)=0,
\end{aligned}\right.
\end{equation}
where $F_1(\tilde{u})=-E\otimes \tilde{u}-\tilde{u}\otimes E$, $N(\tilde{u},\tilde{u})=-\tilde{u}\otimes \tilde{u}$, $F_2(E)=\mathfrak v \nabla E-E\otimes E.$ Applying the product estimate \eqref{PA2} and \eqref{LNZA.4} to $F_1(\tilde{u})$, we obtain
\begin{align}
 \|F_1(\tilde{u})\|_{L^{3/2,\infty}\cap L^2}&\lesssim \|\tilde{u}\otimes E\|_{L^{3/2,\infty}\cap L^2}\nonumber\\
  &\lesssim \|\tilde{u}\|_{L^{3,\infty}}\|E\|_{L^{3,\infty}\cap L^{6,2}}\lesssim \delta \|\tilde{u}\|_{L^{3,\infty}}.
  \label{F-1}
\end{align}
Similarly, we have
\begin{align}
\|N(\tilde{u},\tilde{u})\|_{L^{3/2,\infty}\cap L^2}+\|F_2(E)\|_{L^{3/2,\infty}\cap L^2}\lesssim \|\tilde{u}\|_{L^{3,\infty}\cap L^{6,2}}^2+\delta.\label{F-2}
\end{align}

To solve \eqref{LNZA.1-2}, we introduce the following approximate sequence:
\begin{equation}\label{LNZA.5-1} \left\{
\begin{aligned}
&-\mathfrak v\Delta u^{(\ell+1)}+\nabla p^{(\ell+1)}
 =-\nabla\cdot
      \left[F_1(u^{(\ell)})+N(u^{(\ell)},u^{(\ell)})+F_2(E)
 \right],
 \nonumber\\
& \nabla\cdot u^{(\ell+1)}=0
 \quad\text{in}\,\,\Omega^c,
 \qquad u^{(\ell+1)}|_{\partial\Omega}=0,
 \qquad \ell\ge0, \\
 &u^{(0)}=0.
\end{aligned}\right.
\end{equation}
Applying the bounds \eqref{F-1} and \eqref{F-2} with $\tilde{u}=u^{(\ell)}$, we obtain that
\begin{align}
&\|F_1(u^{(\ell)})\|_{L^{3/2,\infty}\cap L^2}+\|N(u^{(\ell)},u^{(\ell)})\|_{{L^{3/2,\infty}\cap L^2}}+\|F_2(E)\|_{L^{3/2,\infty}\cap L^2}\nonumber\\
&\qquad\lesssim \delta+\delta\|u^{(\ell)}\|_{L^{3,\infty}\cap L^{6,2}}+\|u^{(\ell)}\|_{L^{3,\infty}\cap L^{6,2}}^2.\label{F-3}
\end{align}
Then applying the Lorentz estimates in \cite[Corollary 2.1]{HY-Math ann-1998} with $(p,q) = \left(\frac{3}{2}, \infty\right)$ and $(p,q)=(2,2)$ respectively to $u^{(\ell+1)}$, we deduce that
\begin{align}
&\|u^{(\ell+1)}\|_{L^{3,\infty}\cap L^{6,2}}+\|(\nabla u^{(\ell+1)},p^{(\ell+1)} ) \|_{L^{3/2,\infty}\cap L^2}\nonumber\\
&\qquad\lesssim \|F_1(u^{(\ell)})\|_{L^{3/2,\infty}\cap L^2}+\|N(u^{(\ell)},u^{(\ell)})\|_{{L^{3/2,\infty}\cap L^2}}+\|F_2(E)\|_{L^{3/2,\infty}\cap L^2}\nonumber\\
&\qquad \lesssim \delta+\delta\|u^{(\ell)}\|_{L^{3,\infty}\cap L^{6,2}}+\|u^{(\ell)}\|_{L^{3,\infty}\cap L^{6,2}}^2,\label{F-4}
\end{align}
where we have used \eqref{F-3} in the last inequality. By taking $\delta\in (0,1)$ suitably small, we deduce, from \eqref{F-4}, the following uniform bounds on $(u^{(\ell)},p^{(\ell)})$:
$$
\|u^{(\ell)}\|_{L^{3,\infty}\cap L^{6,2}}+\|(\nabla u^{(\ell)},p^{\ell})\|_{L^{3/2,\infty}\cap L^2}\lesssim \delta.
$$ 
Similarly, we can show that $(u^{(\ell)},p^{(\ell)})$ is a Cauchy sequence in the function space
$\mathbb{Y}_{\rm L}$, which has a limit $(\tilde{u},\tilde{p})=\lim\limits_{\ell\rightarrow \infty}(u^{(\ell)},p^{(\ell)}).$ It is straightforward to see that $(\tilde{u}+E,\tilde{p})$ is the solution to the Navier-Stokes equations \eqref{LNZA.1}--\eqref{LNZA.2}, and satisfies the bound \eqref{LNZA.3}. The proof of Proposition \ref{LA.1} is complete.
\end{proof}

Next, we derive the higher-order regularity estimates of the Kozono-Yamazaki solution.
\begin{prop}\label{LA.4}
Let $(u,p)\in \mathbb{Y}_{\rm L}$ be the solution constructed in Proposition \ref{LA.1}. Then $(u,p)\in \mathbb Y_{\rm NS}$ and satisfies
\begin{align}\label{NJKA.11}
 &\|u\|_\infty+\|(\nabla u,p)\|_{ L^\infty}+\|(\nabla^2u,\nabla p)\|_{L^{6/5,2}\cap L^\infty}
 \lesssim \delta.
\end{align}
\end{prop}
\begin{rem}
By interpolations $ {\left(L^{6/5,2}, L^{\infty}\right)_{1/5,\infty}}=L^{3/2,\infty}$ and  {$\left(L^{2}, L^\infty \right)_{2/3,2}=L^{6,2}$}, we also obtain
\begin{align}
\|(\nabla^2u,\nabla p)\|_{L^{3/2,\infty}}+\|(\nabla u,p)\|_{L^{6,2}}\lesssim \delta.\label{NJKA.11-1}
\end{align}
\end{rem}
The proof of Proposition \ref{LA.4} is based on a combination of the interior Schauder estimates and the exterior $W^{2,q}$ estimates.

\begin{lem}[Interior Schauder estimates]\label{LZA1}
Let $(u,p)$ be the solution constructed in Proposition \ref{LA.1}. Choose $R>0$ sufficiently large such that $\bar{\Omega}\subset B_R$. Then it holds that
\begin{align}
\|u\|_{C^{2,\alpha}(\overline{\Omega^c\cap B_{3R}})}+\|p\|_{C^{1,\alpha}(\overline{\Omega^c\cap B_{3R}})}\lesssim \delta.\label{se}
\end{align}
\end{lem}
The proof is based on the $W^{2,p}$ estimates and Schauder estimates on linear Stokes equations, and a standard bootstrap argument. We postpone it into the Appendix \ref{App2}.

\begin{lem}[Exterior $W^{2,q}$ estimates]\label{LZA2}
Let $1<q<\infty$, and $(u,p)$ be the solution constructed in Proposition \ref{LA.1}. It holds that
\begin{align}
\|\nabla^2 (\zeta u)\|_{L^{q}(\mathbb{R}^3)}+\|\nabla(\zeta p)\|_{L^{q}(\mathbb{R}^3)}\lesssim \|u\cdot\nabla u\|_{L^q(\Omega^c)}+\delta,\label{w2q}
\end{align}
where $\zeta\in C^{\infty}(\mathbb{R}^3)$ is a cut-off function satisfying 
\begin{align*}
 0\le\zeta\le1,
 \qquad
 \zeta=0\quad\text{on}\,\,B_R,
 \qquad
 \zeta=1\quad\text{on}\,\,\mathbb R^3\setminus B_{2R}.
\end{align*}
\end{lem}
\begin{proof} Set $A:=B_{2R}\setminus\overline B_R$.
Then, we have $ {\rm supp}(\nabla^k\zeta)
 \subset\overline A$ for any $k\geq 1$,
and by Lemma \ref{LZA1}
\begin{align}
 \|u\|_{C^{2,\alpha}(\overline A)}
 +\|p\|_{C^{1,\alpha}(\overline A)}
 \lesssim\delta.\label{hol2}
\end{align}
From \eqref{LNZA.1},  we derive the following equations for $(\zeta u,\zeta p)$:
\begin{equation}\label{LNZA.14} \left\{
\begin{aligned}
 -\mathfrak v\Delta(\zeta u)+\nabla(\zeta p)
 =&\,-\zeta(u\cdot\nabla u)+F_3\quad \text{in}\,\,\mathbb R^3,
 \\
 \nabla\cdot(\zeta u)
 =&\,\nabla\zeta\cdot u \quad \text{in}\,\,\mathbb R^3,
\end{aligned}\right.
\end{equation}
where $F_3=-2\mathfrak v\sum_{k=1}^3
        (\partial_k\zeta)\partial_k u
 -\mathfrak v(\Delta\zeta)u
   +p\nabla\zeta$.
For any $1<q<\infty$, it holds that
\begin{align}\label{w2q2}
\|F_3\|_{L^q(\mathbb{R}^3)}+\|\nabla\zeta\cdot u\|_{W^{1,q}(\mathbb R^3)}
 &\lesssim  
 \|u\|_{W^{2,q}(A)}
 +\|p\|_{L^{q}(A)}\nonumber\\
 & \lesssim
 |A|^{\frac{1}{q}}
 \big (
 \|u\|_{C^2(\overline A)}
 +\|p\|_{C^0(\overline A)}
 \big ) \lesssim \delta.
\end{align}
Applying the Stokes estimate \cite[Theorem IV.2.1]{Galdi-Book-2011} to $(\zeta u,\zeta p)$, we obtain
\begin{align}
 \|\nabla^2(\zeta u)\|_{L^q(\mathbb R^3)}
 +\|\nabla(\zeta p)\|_{L^q(\mathbb R^3)}
 \lesssim &\,
 \|\zeta(u\cdot\nabla u)\|_{L^q(\mathbb R^3)}+\|F_3\|_{L^q(\mathbb{R}^3)} +\|\nabla\zeta\cdot u\|_{W^{1,q}(\mathbb{R}^3)}
 \nonumber\\
 \lesssim &\,
 \|u\cdot\nabla u\|_{L^q(\Omega^c)}+\delta,\nonumber
\end{align}
where we have used \eqref{w2q2} in the last inequality. The proof of Lemma \ref{LZA2} is complete.
\end{proof}

\noindent{\bf Proof of Proposition \ref{LA.4}:} We divide the proof into the following two steps.\\
\noindent \underline{\it Step 1. Lebesgue estimate.}  We first establish $\|u\|_{W^{2,\infty}(\Omega^c)}$ and $\|p\|_{W^{1,\infty}(\Omega^c)}$. Let $\zeta(x)$ be the cut-off function given in Lemma \ref{LZA2}. %By \eqref{LNZA.3} and compactness of support of
%$\nabla\zeta$, we have
%\begin{align*}
 %\|\zeta u\|_{L^6(\mathbb R^3)}+\|\nabla(\zeta u)\|_{L^2(\mathbb R^3)}+\|\zeta p\|_{L^2(\mathbb R^3)}
% &\lesssim
 %\|u\|_{L^6(\Omega^c)}+\|\nabla u\|_{L^2(\Omega^c)}+\|p\|_{L^2(\Omega^c)}
 %\lesssim\delta.
%\end{align*}
Taking $q=3/2$ in $W^{2,q}$-estimate in \eqref{w2q}, we obtain
\begin{align*}
 \|\nabla^2(\zeta u)\|_{L^{3/2}(\mathbb{R}^3)}
 &\lesssim
 \|u\cdot\nabla u\|_{3/2}+\delta  \lesssim
 \|u\|_{6}\|\nabla u\|_{2}+\delta
 \lesssim\delta.
\end{align*}
Then by the embedding $\dot{W}^{1,3/2}(\mathbb{R}^3)\hookrightarrow L^3(\mathbb{R}^3)$, we obtain
\begin{align*}
 \|\nabla(\zeta u)\|_{L^3(\mathbb R^3)}
 &\lesssim
 \|\nabla^2(\zeta u)\|_{L^{3/2}(\mathbb R^3)}
 \lesssim\delta,
\end{align*}
which together with interior Schauder estimate \eqref{se} yields
\begin{align*}
 \|\nabla u\|_{L^3(\Omega^c)}
& \lesssim 
 \|\nabla(\zeta u)\|_{L^3(\mathbb R^3)}
 +\|\nabla((1-\zeta)u)\|_{3}\\
 &\lesssim 
 \|\nabla(\zeta u)\|_{L^3(\mathbb R^3)}+\|\nabla u\|_{L^\infty(\Omega^c\cap B_{3R})}
 \lesssim\delta.
\end{align*}
%Thus, we further obtain
%\begin{align*}
 %\|u\cdot\nabla u\|_2
 % \lesssim
 %\|u\|_6\|\nabla u\|_3
 %\lesssim\delta^2.
%\end{align*}
Then using $W^{2,q}$ estimate  \eqref{w2q} with $q=2$ and embedding $\dot{H}^1(\mathbb{R}^3)\hookrightarrow L^6(\mathbb{R}^3)$, we deduce that
\begin{align}
\|\nabla(\zeta u)\|_{L^6(\mathbb{R}^3)}+&\|\zeta p\|_{L^6(\mathbb{R}^3)}+ \|\nabla^2(\zeta u)\|_{L^2(\mathbb {R}^3)}+\|\nabla(\zeta p)\|_{L^2(\mathbb R^3)}\nonumber\\
  &\lesssim
 \|u\cdot\nabla u\|_{2}+\delta\lesssim \|u\|_{6}\|\nabla u\|_{3}\lesssim \delta.\label{w2q3}
\end{align}
Thanks to the embedding
$W^{1,6}(\mathbb R^3)\hookrightarrow L^\infty(\mathbb R^3)$, one gets
\begin{align}
 \|\zeta u\|_\infty
 &\lesssim
 \|\zeta u\|_{L^6(\mathbb{R}^3)}+\|\nabla(\zeta u)\|_{L^6(\mathbb{R}^3)}
 \lesssim\delta.\label{w2q4}
\end{align}
Combining \eqref{w2q3} and \eqref{w2q4} with the interior Schauder estimate \eqref{se}, we obtain that
\begin{align}\label{LNZA.17}
  \|u\|_\infty+\|\nabla u\|_{6}
 +\|\nabla^2u\|_{2}+\|p\|_{6}+\|\nabla p\|_{2}
 \lesssim \delta.
\end{align}

Next, we bound $\|\nabla u\|_{\infty}$.  Using $W^{2,q}$ estimate \eqref{w2q} with $q=6$, we obtain that
\begin{align*}
 \|\nabla^2(\zeta u)\|_{L^6(\mathbb R^3)}+\|\nabla(\zeta p)\|_{L^6(\mathbb R^3)}
  &\lesssim
 \|u\cdot\nabla u\|_{6}+\delta \lesssim\|u\|_{\infty}\|\nabla u\|_{6}+\delta\lesssim \delta,
\end{align*}
where we have used \eqref{LNZA.17} in the last inequality.
 Then using $W^{1,6}(\mathbb R^3)\hookrightarrow
L^\infty(\mathbb R^3)$ again,  we deduce that
\begin{align*}
 \|\nabla(\zeta u)\|_\infty+ \|\zeta p\|_\infty
 \lesssim 
 \|\nabla(\zeta u)\|_{W^{1,6}(\mathbb R^3)}+\|\zeta p\|_{W^{1,6}(\mathbb R^3)} \lesssim\delta.
\end{align*}
Combining the above two bounds with interior Schauder estimate \eqref{se} yields
\begin{align}\label{LNZA.18}
 \|\nabla u\|_\infty+\|\nabla^2u\|_{6}+\|p\|_\infty+\|\nabla p\|_{6}
 \lesssim\delta.
\end{align}

Now we bound $\|\nabla^2u\|_{\infty}$. Differentiating \eqref{LNZA.14}  yields
\begin{equation}\label{NJK4} \left\{
\begin{aligned}
&-\mathfrak v\Delta\partial_i(\zeta u)
 +\nabla\partial_i(\zeta p)
 = -\partial_i\left[\zeta(u\cdot\nabla u)\right]+\partial_iF_{3},\\
 &\nabla\cdot\partial_i(\zeta u)
 = \partial_i(\nabla\zeta\cdot u).
\end{aligned}\right.
\end{equation}
We estimate the right-hand sides of \eqref{NJK4}. Using \eqref{LNZA.3}, \eqref{LNZA.17} and \eqref{LNZA.18}, we obtain
\begin{align*}
\|\nabla (\nabla\zeta \cdot u)\|_{W^{1,6}(\mathbb R^3)}+ \|\nabla[\zeta(u\cdot\nabla u)]\|_{L^6(\mathbb R^3)}
 \lesssim&\,(1+\|u\|_{W^{1,\infty}(\Omega^c)})\|u\|_{W^{2,6}(\Omega^c)}
 \lesssim\delta,
\end{align*}
and 
\begin{align*}
 \|\nabla F_3\|_{L^6(\mathbb R^3)} &\lesssim
 \|u\|_{W^{2,6}(\Omega^c)}
 +\|p\|_{W^{1,6}(\Omega^c)}
 \lesssim\delta.
\end{align*}
Applying the Stokes estimate \cite[Theorem IV.2.1]{Galdi-Book-2011} with $q=6$ for $(\nabla(\zeta u),\nabla (\zeta p))$, we further obtain
\begin{align*}
 \|\nabla^3(\zeta u)\|_{L^6(\mathbb R^3)}&+\|\nabla^2 (\zeta p)\|_{L^6(\mathbb R^3)}\nonumber\\
 &\lesssim
 \|\nabla[\zeta(u\cdot\nabla u)]\|_{L^6(\mathbb R^3)}+\|\nabla F_3\|_{L^6(\mathbb R^3)}+\|\nabla (\nabla \zeta \cdot u)\|_{W^{1,6}(\mathbb R^3)}
 \lesssim\delta,
\end{align*}
which together with  the embedding $W^{1,6}(\mathbb R^3)\hookrightarrow
L^\infty(\mathbb R^3)$ yields
 \begin{align}\label{LNZA.22}
 \|\nabla^2(\zeta u)\|_\infty+\|\nabla (\zeta p)\|_{\infty}
 &\lesssim
 \|\nabla^2(\zeta u)\|_{W^{1,6}(\mathbb{R}^3)}+\|\nabla(\zeta p)\|_{W^{1,6}(\mathbb R^3)}
 \lesssim\delta.
\end{align}
Combining \eqref{LNZA.22} with interior Schauder estimate \eqref{se} leads to
\begin{align}\label{LNZA.23}
 \|\nabla^2u\|_\infty+\|\nabla p\|_\infty
 \lesssim\delta.
\end{align}
\noindent\underline{\it Step 2. The Lorentz estimate.} We now estimate $\|\nabla^2u\|_{L^{6/5,2}}$. Recall thet $(\zeta u,\zeta p)$ solves \eqref{LNZA.14}. 
By using $W^{2,q}$-estimate for the Stokes equations
\cite[Theorem IV.2.1]{Galdi-Book-2011} with $q=9/8$ and $3/2$ and 
the following  interpolation:
 \begin{align*}
  \big(L^{9/8}(\mathbb R^3),
        L^{3/2}(\mathbb R^3)\big)_{1/4,2}
  =L^{6/5,2}(\mathbb R^3), 
\end{align*}
we deduce that
\begin{align}
\|\nabla^2(\zeta u)\|_{L^{6/5,2}(\mathbb{R}^3)}&+\|\nabla(\zeta p)\|_{L^{6/5,2}(\mathbb R^3)}\nonumber\\
&\lesssim \|\zeta u\cdot \nabla u\|_{L^{6/5,2}(\mathbb{R}^3)}+\|F_3\|_{L^{6/5,2}(\mathbb{R}^3)}+\|\nabla \zeta\cdot u\|_{W^{1,(6/5,2)}(\mathbb{R}^3)}.\label{le}
\end{align}
Since $\nabla \zeta$ is supported in $B_{2R}\setminus \overline{B_R}$, we obtain
$$\|F_3\|_{L^{6/5,2}(\mathbb{R}^3)}+\|\nabla \zeta\cdot u\|_{W^{1,(6/5,2)}(\mathbb{R}^3)}\lesssim \|u\|_{C^{1}(B_{2R}\setminus \overline{B_R})}+\|p\|_{C^0(B_{2R}\setminus \overline{B_R})}\lesssim \delta.
$$
Moreover, using the product estimate \eqref{PA2}, we obtain
$$
\|\zeta u\cdot\nabla u\|_{L^{6/5,2}(\mathbb{R}^3)}\lesssim \|u\|_{L^{3,\infty}}\|\nabla u\|_{2}\lesssim \delta^2,
$$
where we have used \eqref{LNZA.3} in the last inequality. Plugging these two bounds into \eqref{le} yields
\begin{align*}
 \|\nabla^2(\zeta u)\|_{L^{6/5,2}(\mathbb R^3)}+\|\nabla(\zeta p)\|_{L^{6/5,2}(\mathbb{R}^3)}
 \lesssim\delta.
\end{align*}
The remaining part $(1-\zeta)(u,p)$ is supported in
$\overline{\Omega^c\cap B_{2R}}$. By using interior Schauder estimate \eqref{se}, we obtain
\begin{align*}
 \|\nabla^2((1-\zeta)u)\|_{L^{6/5,2}}&+ \|\nabla((1-\zeta)p)\|_{L^{6/5,2}}\\
&\lesssim
 |B_{2R}|^{5/6}
\left( \|\nabla^2((1-\zeta)u)\|_{\infty}+\|\nabla((1-\zeta)p)\|_{\infty}\right)
\\
&\lesssim
 \|u\|_{C^2(\overline{\Omega^c\cap B_{2R}})}+ \|p\|_{C^1(\overline{\Omega^c\cap B_{2R}})}
 \lesssim\delta.
\end{align*}
Splitting $(u,p)=\zeta (u,p)+(1-\zeta)(u,p)$, we conclude that
\begin{align}\label{LNZA.27}
 \|\nabla^2u\|_{L^{6/5,2}}+ \|\nabla p\|_{L^{6/5,2}}
 \lesssim\delta.
\end{align}

Finally, combining the estimates \eqref{LNZA.17}, \eqref{LNZA.18}, \eqref{LNZA.23} and \eqref{LNZA.27} together, we obtain \eqref{NJKA.11}. The proof of Proposition \ref{LA.4} is therefore complete.\qed

\section{Construction of the Boltzmann solution}\label{sec7}

\subsection{Derivation of the remainder equation}
We first reformulate the original equation \eqref{I1} in order to construct a nonnegative Boltzmann solution. Decompose $ F=F^+-F^-$, where
$F^+=\max\{F,0\}$ and $F^-=\max\{-F,0\}$. As in  \cite{AN-JSP-2006,EGM-2018-CMP}, we introduce the following auxiliary system:
\begin{equation}\label{G7.1}\left\{
\begin{aligned}
&v\cdot\nabla_xF
  =
 \varepsilon^{-1}
 \big\{
 Q(F^+,F^+)-Q(\mu,F^-)-Q(F^-,\mu)
 \big\}
 \quad\text{in}\,\,\Omega^c, \\
&  F|_{\gamma_-}
  =
 P_\gamma^w(F^+|_{\gamma_+}),\\
 &F\rightarrow\mu, \qquad \qquad \qquad \qquad \qquad \qquad \qquad \qquad \qquad \qquad |x|\rightarrow\infty.
\end{aligned}\right.
\end{equation}
\begin{lem}[{\!\!\cite{EGM-2018-CMP}}]\label{prop7.1}
Let $F\in L^\infty$ be a mild solution of
\eqref{G7.1}.  
Then $F^-=0$   and $F=F^+$
solves the  Boltzmann equation.
\end{lem}

We now construct a solution of \eqref{G7.1}.
Let $(u,p)$ be the Navier-Stokes solution constructed on
Proposition \ref{LA.1}. We introduce the leading-order term $f_1$ and higher-order corrections $f_2$:
\begin{align}\label{G7.2}
 f_1(x,v)
 =&\,
 (u(x)\cdot v)\sqrt\mu(v),\\ \label{G7.3}
 f_2(x,v)
 =&\,
 -\sum_{i,j=1}^3
 \mathscr B_{ij}(v)\partial_j u_i(x)+
 \Big[
 \frac12\big ((u(x)\cdot v)^2-|u(x)|^2\big )
 +p(x)
 \Big]\sqrt\mu(v),
\end{align}
where $\mathscr B_{ij}$ is the Burnett function defined in \eqref{bur}.
Through a direct calculation, we have
\begin{align}\label{G7.4}
 Lf_1=0,
 \qquad
 Lf_2
 =
 \Gamma(f_1,f_1)-v\cdot\nabla_x f_1,
 \qquad
 \mathbf P(v\cdot\nabla_x f_2)=0.
\end{align}
Here $\Gamma(\cdot\,,\cdot\,)$ is the nonlinear collision operator defined as
$$
\Gamma(f,g)=\frac{1}{\sqrt{\mu}}Q^{+}(\sqrt{\mu}f,\sqrt{\mu}g)-\frac{1}{\sqrt{\mu}}Q^{-}(\sqrt{\mu}f,\sqrt{\mu}g):=\Gamma^+(f,g)-\Gamma^{-}(f,g).
$$

The first two identities in \eqref{G7.4} follow from the definition of $\mathscr B_{ij}$ and the incompressibility condition $\nabla\cdot u=0$. 
In fact, we have
\begin{align*}
L   \bigg( \sum_{i,j=1}^3
\mathscr B_{ij}(v)\partial_j u_i  \bigg)=&\, \sum_{i,j=1}^3 \Big(v_{i}v_{j}-\frac{1}{3}|v|^2\delta_{ij}\Big)\sqrt{\mu}\partial_j u_i \nonumber\\
=&\, \sum_{i,j=1}^3v_{i}v_{j}\partial_{j}u_{i} \sqrt{\mu} \nonumber\\
=&\, v\cdot\nabla_{x}f_1,
\end{align*}
and
\begin{align*}
&L  \Big[
 \frac12\big ((u \cdot v)^2-|u |^2\big )
 +p(x)
 \Big]\sqrt\mu=\frac{1}{2} L \big[(u\cdot v)^2\big]\nonumber\\
 =&\,\frac{\sqrt{\mu}}{2}\int_{\mathbb R^3}\int_{\mathbb S^2}
 |(v-v_*)\cdot\omega| \mu_{*}\big[(u\cdot v)^2+(u\cdot v_{*})^2-(u\cdot v^\prime )^2-(u\cdot v^\prime_{*})^2 \big] \,{\rm d}\omega\,{\rm d}v_*\nonumber\\
 =&\, \sqrt{\mu} \int_{\mathbb R^3}\int_{\mathbb S^2}|(v-v_*)\cdot\omega| \mu_{*}\big[ (u\cdot v^\prime)(u\cdot v^\prime_{*})-(u\cdot v)(u\cdot v_*) \big]\,{\rm d}\omega\,{\rm d}v_*\nonumber\\
 =&\, \Gamma(f_1,f_1).
\end{align*}
To obtain the last equality,  we used $f_2(x,-v)=f_2(x,v)$ and
\begin{align*}
 %\int_{\mathbb R^3}
 %v_i v_j f_2\sqrt\mu\,{\rm d}v
 %=&\,
 %u_i u_j+p\delta_{ij}
 %-\mathfrak v
 %\bigl(\partial_j u_i+\partial_i u_j\bigr),
 %\\
 \sum_{j=1}^3
 \partial_j
 \int_{\mathbb R^3}
 v_i v_j f_2\sqrt\mu\,{\rm d}v
 =&\,
 u\cdot\nabla u_i+\partial_i p
 -\mathfrak v\Delta u_i
 =0.
\end{align*}

Following \cite[Section 6.1]{EGM-2018-CMP}, we introduce
the velocity cutoff function
\begin{align}\label{G7.5}
 \chi(v)
 =
 \mathbf1_{\{|v|<\varepsilon^{-m}\}},
 \qquad
 \bar\chi(v)
 =
 \mathbf1_{\{|v|\geq\varepsilon^{-m}\}}
 =
 1-\chi(v),
\end{align}
where $m>0$ is fixed and sufficiently small.
Using the $W^{1,\infty}$ bounds \eqref{NJKA.11} on $(u,p)$, we obtain
\begin{align*}
 |f_1(x,v)|
 \lesssim
  \delta\langle v\rangle\sqrt\mu(v),\qquad
 |f_2(x,v)|
 \lesssim \delta\langle v\rangle^s\sqrt\mu(v),
\end{align*}
for $s\geq2$. Choose $ 0<m<\min\big\{1,\frac2s\big\}.$
For $|v|<\varepsilon^{-m}$, it holds that
\begin{align*}
 \bigg|
 \varepsilon\frac{f_1}{\sqrt\mu}
 +\varepsilon^2\frac{f_2}{\sqrt\mu}
 \bigg| \lesssim \delta
 \big(
 \varepsilon\langle v\rangle
 +\varepsilon^2\langle v\rangle^s
 \big ) \lesssim
  \delta
 \big (
 \varepsilon^{1-m}
 +\varepsilon^{2-ms}
 \big )
 \leq\frac12,
\end{align*}
which implies
\begin{align}\label{G7.6}
 \mu+\varepsilon\sqrt\mu\,
 \chi(f_1+\varepsilon f_2)
 \geq\frac12\mu>0.
\end{align}
\begin{comment}
Define
\begin{align}\label{G7.7}
 \phi_\varepsilon(x,v)
 =
 \frac{
 \mu(v-\varepsilon u(x))
 -\mu(v)
 -\varepsilon\sqrt\mu(v)f_1(x,v)
 }{
 \varepsilon^2\sqrt\mu(v)
 },
\end{align}
then it holds
\end{comment} 

Define the approximate Boltzmann solution
\begin{align}
 \mathscr Q=f_1+\varepsilon \chi f_2+\varepsilon \bar{\chi} \phi_{\varepsilon},\label{BEQ}
 \end{align}
where $\phi_{\varepsilon}$ is given by the relation \begin{align}\label{G7.8}
 0\leq \mu(v-\varepsilon u)
 =
 \mu+\varepsilon\sqrt\mu f_1
 +\varepsilon^2\sqrt\mu\phi_\varepsilon.
\end{align}
From \eqref{G7.6} and \eqref{G7.8}, we deduce that
\begin{align}
\mu+\varepsilon \sqrt{\mu}\mathscr Q\geq 0.\nonumber
\end{align}

\begin{comment}
Introduce $\phi_\varepsilon$ satisfying
\begin{align}\label{G7.8}
 \mu(v-\varepsilon u)
 =
 \mu+\varepsilon\sqrt\mu f_1
 +\varepsilon^2\sqrt\mu\phi_\varepsilon,
\end{align}
and define 
\begin{align*} 
 \mathscr Q
 =
 f_1+\varepsilon
 \big (\chi f_2+\bar\chi\phi_\varepsilon\big ).
\end{align*}
it follows from \eqref{G7.6} and \eqref{G7.8} that
\begin{align}\label{G7.9}
 \mu+\varepsilon\sqrt\mu\mathscr Q
 =&\,
 \chi
 \big(
 \mu+\varepsilon\sqrt\mu f_1
 +\varepsilon^2\sqrt\mu f_2
 \big)
 +\bar\chi\mu(v-\varepsilon u)
 \nonumber\\
 \geq&\,
 \frac12\chi\mu
 +\bar\chi\mu(v-\varepsilon u)
 >0.
\end{align}

\end{comment}

Now we construct the Boltzmann solution $F$ in the form of
\begin{align}\label{G7.10}
 F
 =
 \mu+\varepsilon\sqrt\mu\mathscr Q
 +\varepsilon^{\frac{3}{2}}\sqrt\mu f_R.
\end{align}
For convenience, we define
\begin{align}\label{G7.11}
 \bar f_R
 &=
 \begin{cases}
 f_R,
 &\text{if}\,\,\mu+\varepsilon\sqrt{\mu}\mathscr Q+\varepsilon^{\frac{3}{2}}\sqrt\mu f_R\geq0,
 \\ 
 -\varepsilon^{-\frac32}(\sqrt{\mu}+\varepsilon \mathscr Q),
 &{\rm otherwise}.
 \end{cases}
\end{align}
Clearly, $|\bar f_{R}|\leq |f_R|$. Denote $\tilde{f}_{R}=\bar f_{R}-f_R$.
%where   $\widetilde R=\bar R-R$.
Then it follows that
\begin{align}\label{G7.12}
 F^+
 = 
 \mu+\varepsilon\sqrt\mu\mathscr Q
 +\varepsilon^{3/2}\sqrt\mu\,\bar f_R,\qquad
 F^-
 = 
 \varepsilon^{3/2}\sqrt\mu\tilde{f}_{R}.
\end{align}
Substituting \eqref{BEQ}, \eqref{G7.10} and \eqref{G7.12} into \eqref{G7.1}, we obtain the equation
for remainder $f_R$:
\begin{equation}\label{G7.25}
 \left\{
 \begin{aligned}
& v\cdot\nabla_xf_R+\varepsilon^{-1}Lf_R
 =
 2\widetilde\Gamma(\mathscr Q,\bar f_R)
 +\sqrt\varepsilon\,\Gamma(\bar f_R,\bar f_R)
 +
 \sqrt\varepsilon\,\bar A_u,
 \qquad (x,v)\in\Omega^c\times\mathbb R^3,
 \\
& f_R|_{\gamma_-}
 =
 P_\gamma f_R+\sqrt\varepsilon\,R,
 \\
& f_R(x,v)
 \longrightarrow0
 \quad\text{as}\quad|x|\longrightarrow\infty.
 \end{aligned}
 \right.
\end{equation}
Here
$\tilde{\Gamma}(f,g)=\frac{1}{2}(\Gamma(f,g)+\Gamma(g,f))$. The error terms in the bulk and on the boundary are respectively given as follows:
\begin{align}\label{au}
 \bar A_u
 =&\,
 -v\cdot\nabla_x
 \big (\chi f_2+\bar\chi\phi_\varepsilon\big )
 +
 2\widetilde\Gamma
 \big (f_1,\chi f_2+\bar\chi\phi_\varepsilon\big )
 -
 L\big [\bar\chi(\phi_\varepsilon-f_2)\big ]  \nonumber\\
 &+\varepsilon\Gamma
 \big (
 \chi f_2+\bar\chi\phi_\varepsilon,\,
 \chi f_2+\bar\chi\phi_\varepsilon
 \big ),
\end{align}
and
\begin{align*} 
 R
 =
 \bar R
 +\varepsilon^{-\frac{1}{2}}
 (P_\gamma^u-P_\gamma)f_R
 +\varepsilon^{-\frac{1}{2}}
 P_\gamma^u\tilde{f}_{R},
\end{align*}
where
\begin{align}\label{G7.17}
 \bar R
 =
 P_\gamma^u\bigl[\chi(f_2-\phi_\varepsilon)\bigr]
 -\chi(f_2-\phi_\varepsilon).
\end{align}
Here the boundary operators $P_\gamma$ and $P_\gamma^u$ are defined in \eqref{p_gamma} and \eqref{p_gammau} respectively.
\begin{comment}
We further record the macroscopic and microscopic
parts of $\bar A_0$.
By the collision invariants, it holds
\begin{align*}
 \mathbf P_0L_0h=0,
 \qquad
 \mathbf P_0\Gamma_0(h,h)=0,
 \qquad
 \mathbf P_0\widetilde\Gamma_0(h_1,h_2)=0.
\end{align*}
which together with 
\begin{align*}
 \chi f_2+\bar\chi\phi_\varepsilon
 =
 f_2+\bar\chi(\phi_\varepsilon-f_2),
 \qquad
 \mathbf P_0(v\cdot\nabla_xf_2)=0,
\end{align*}
\end{comment}
Thanks to our choice \eqref{G7.3} of $f_2$, we further obtain
\begin{align}\label{NJK10}
 \mathbf P\bar A_u
 =& \,
 -\mathbf P
 \big [
 v\cdot\nabla_x
\big \{\bar\chi(\phi_\varepsilon-f_2)\big \}
 \big ],
\end{align}
and
\begin{align}
 \{\mathbf I-\mathbf P\}\bar A_u
 =&\,
 -\{\mathbf I-\mathbf P_u\}
 \left[
 v\cdot\nabla_x
 \big (\chi f_2+\bar\chi\phi_\varepsilon\big )
 \right]
  +
 2\widetilde\Gamma
 \big (f_1,\chi f_2+\bar\chi\phi_\varepsilon\big )\nonumber
 \\
 &+
 \varepsilon\Gamma
 \big (
 \chi f_2+\bar\chi\phi_\varepsilon,\,
 \chi f_2+\bar\chi\phi_\varepsilon
 \big )
 -
 \varepsilon^{-1}
 L\big [\bar\chi(\phi_\varepsilon-f_2)\big].\label{NJK10-1}
\end{align}

\begin{lem}\label{L7.3}
The boundary error term $\bar R$ defined in
\eqref{G7.17} satisfies
\begin{align}\label{G7.19}
 Z_{\gamma_-}(\bar R)=0
 \qquad\text{on}\,\,\partial\Omega.
\end{align}
\end{lem}

\begin{proof}
Since $u_b\cdot n=0$, we have $$\int_{n(x)\cdot v<0}M^\omega(x,v)|n(x)\cdot v |{\rm d}v=\int_{n(x)\cdot (v-u_b)<0}M^{\omega}(x,v)|n(x)\cdot(v-u_b)|{\rm d}v=1.$$
Thus, we obtain
\begin{align}\label{G7.20}
 Z_{\gamma_-}(\bar R)
  =&\,
 \int_{n(x)\cdot v<0}
 \bar R(x,v)\sqrt\mu(v)
 |n(x)\cdot v|\,{\rm d}v
 \nonumber\\
 =&\,
 \int_{\mathbb R^3}
 \chi(v)
 \big (f_2(x,v)-\phi_\varepsilon(x,v)\big )
 \sqrt\mu(v)\,
\{ n(x)\cdot v\}\,{\rm d}v.
\end{align}
Since $f_2(x,-v)=f_2(x,v)$ and $\chi$ is radial,  we have
\begin{align}\label{G7.21}
 \int_{\mathbb R^3}
 \chi(v)f_2(x,v)\sqrt\mu(v)\,
 n(x)\cdot v\,{\rm d}v
 =0.
\end{align}

Now we deal with the integration of $\phi_{\varepsilon}$ in \eqref{G7.20}. Notice that $u=u_b$ on
$\partial\Omega$ and $u_b\cdot n=0$. It then holds that
$
 u_b\cdot\bigl(v-2(n\cdot v)n\bigr)
  =
 u_b\cdot v
$ and
$
 \big|v-2(n\cdot v)n\big|=
 |v|.
$
Thus, from  \eqref{G7.8}, one has
\begin{align*}
 \phi_\varepsilon
 \bigl(x,v-2(n\cdot v)n\bigr)
 =
 \phi_\varepsilon(x,v),
 \qquad 
 \chi\big (v-2(n\cdot v)n\big )=
 \chi(v).
\end{align*}
By changing of variable
$v\mapsto v-2(n\cdot v)n$,  we obtain
\begin{align}\label{G7.22}
 \int_{\mathbb R^3}
 \chi(v)\phi_\varepsilon(x,v)\sqrt\mu(v)\,
 n(x)\cdot v\,{\rm d}v
 =0.
\end{align}
Inserting \eqref{G7.21} and \eqref{G7.22} into \eqref{G7.20}  gives
\eqref{G7.19}.
\end{proof}
\begin{comment}
Lemma \ref{L7.3} implies that the background
$\mu+\varepsilon\sqrt\mu\,\mathscr Q$
has zero normal mass flux on $\partial\Omega$.
Indeed, since $u_b\cdot n=0$, we have
\begin{align*}
  \int_{\mathbb R^3}
 \bigl(\mu+\varepsilon\sqrt\mu\,\mathscr Q\bigr)
 n\cdot v\,{\rm d}v
 =&\,
 \int_{\mathbb R^3}
 \mu(v-\varepsilon u_b)n\cdot v\,{\rm d}v
 +\varepsilon^2
 \int_{\mathbb R^3}
 \chi(f_2-\phi_\varepsilon)\sqrt\mu\,
 n\cdot v\,{\rm d}v
 \\
 =&\,
 \varepsilon u_b\cdot n
 +\varepsilon^2z_\gamma(\bar r)
 =0.
\end{align*}
On the other hand, the boundary condition for $F$
and the normalization of $P_\gamma^w$ gives
\begin{align*}
 \int_{\mathbb R^3}F\,n\cdot v\,{\rm d}v
 =&\,
 \int_{n\cdot v>0}F\,n\cdot v\,{\rm d}v
 -
 \int_{n\cdot v<0}
 P_\gamma^w(F^+|_{\gamma_+})
 |n\cdot v|\,{\rm d}v
 \\
 =&\,
 \int_{n\cdot v>0}
 (F-F^+)\,n\cdot v\,{\rm d}v
 \\
= &\,
 -\int_{n\cdot v>0}
 F^-\,n\cdot v\,{\rm d}v,
\end{align*}
which together with   \eqref{G7.10} and \eqref{G7.12} gives rise to
\begin{align*}
 \varepsilon^{\frac{3}{2}}
 \int_{\mathbb R^3}
 R\sqrt\mu\,n\cdot v\,{\rm d}v
  =
 \int_{\mathbb R^3}
 F\,n\cdot v\,{\rm d}v
  =
 -\varepsilon^{\frac{3}{2}}
 \int_{n\cdot v>0}
 \widetilde R\sqrt\mu\,
 n\cdot v\,{\rm d}v.
\end{align*}
Thus, we have
\begin{align}\label{G7.23}
 \int_{\mathbb R^3}
 R\sqrt\mu\,n\cdot v\,{\rm d}v
 =
 -\int_{n\cdot v>0}
 \widetilde R\sqrt\mu\,
 n\cdot v\,{\rm d}v.
\end{align}
\end{comment}

Now we derive estimates on error terms $\bar{A}_u$ and $\bar R$ defined in \eqref{au} and \eqref{G7.17} respectively.

\begin{lem}\label{prop7.5}
Let $(u,p)\in \mathbb Y_{\rm NS}$ be the Navier-Stokes solution constructed in Section \ref{sec6}. Then for $0<\varepsilon\ll 1$, we have the following estimates:
\begin{align}\label{G7.38}
 \|\mathbf P\bar A_u\|_{ L ^{6/5,2} }
 +
 \|\mathbf1_{\Omega^c}\mathbf P\bar A_u
   \|_{ \dot B^{-3/2}_{2,\infty}  }
 \lesssim&\,
 \delta\varepsilon^\infty,\\\label{G7.39}
 \|\nu^{-1/2}
   \bar A_u\|_{L_{v}^2(L^2_{x})}
 +
 \|\nu^{-1/2}
  \bar A_u
   \|_{ L^2_v( L_{x}^{3/2,\infty}) }
 +
 \|w\nu^{-1}\bar A_u\|_\infty
 \lesssim&\,\delta,
\end{align}
and
\begin{align}\label{G7.40}
|\bar R|_{2,-}
 +
 |w\bar R|_{\infty,-}
 \lesssim\delta,
\end{align}
where $\varepsilon^\infty:=\exp[-\varepsilon^{-\beta}]$ with some $\beta>0$. In particular, we have
\begin{align}\label{G7.44}
 \mathcal M(\sqrt\varepsilon\,\bar A_u,\bar R)
 \lesssim\delta^2,
\end{align}
where functional $\mathcal{M}$ is defined in \eqref{Th defn}.
\end{lem}

\begin{proof}
\begin{comment}
By using Taylor's formula, we have
\begin{align*}
 \phi_\varepsilon
 =
 \int_0^1
 (1-\theta)
 \left\{
 [u\cdot(v-\theta\varepsilon u)]^2-|u|^2
 \right\}
 \frac{\mu(v-\theta\varepsilon u)}{\sqrt\mu(v)}
 \,{\rm d}\theta,
\end{align*}
with
\begin{align*}
 \frac{\mu(v-\theta\varepsilon u)}{\sqrt\mu(v)}
 =
 \sqrt\mu(v)
 e^{\theta\varepsilon u\cdot v
      -\theta^2\varepsilon^2|u|^2/2}.
\end{align*}
\end{comment}
Recall from  \eqref{G7.2} and \eqref{G7.3} the definitions $f_1$ and $f_2$ respectively. Using Gaussian bounds of Burnett functions $\mathscr{B}_{ij}$, we arrive at 
\begin{align}
 |f_1(x,v)|
 \lesssim&\,
 |u(x)|e^{-|v|^2/8},\label{f1}
 \\
 |f_2(x,v)|+|\phi_\varepsilon(x,v)|
 \lesssim&\,
 \big (
     |\nabla u(x)|+|p(x)|+|u(x)|^2
 \big )e^{-|v|^2/8},\label{f2}
 \\
 |\nabla_xf_2(x,v)|
 +|\nabla_x\phi_\varepsilon(x,v)|
 \lesssim&\,
 \big (
     |\nabla^2u(x)|+|\nabla p(x)|
     +|u(x)|\,|\nabla u(x)|
 \big )e^{-|v|^2/8}.\label{df}
\end{align}
Since
$\bar\chi=\mathbf1_{\{|v|\geq\varepsilon^{-m}\}}$, we have
\begin{align*}
 \bar\chi(v)e^{-|v|^2/8}
  \leq
 e^{-\varepsilon^{-2m}/16}e^{-|v|^2/16}.
\end{align*}
\begin{comment}
Fix $0<\sigma<2m$ in the definition
$\varepsilon^\infty=e^{-\varepsilon^{-\sigma}}$.
For any fixed $N\geq0$ and $c>0$, it holds that
\begin{align*}
 \varepsilon^{-N}e^{-c\varepsilon^{-2m}}
 \lesssim
 e^{-\varepsilon^{-\sigma}}
 =
 \varepsilon^\infty.
\end{align*}
\end{comment}

We first prove \eqref{G7.38}. Recall \eqref{NJK10} the formula of $\mathbf P\bar{A}_u$. Using the bounds \eqref{f1}-\eqref{df}, we deduce that
\begin{align*}
 |\mathbf P\bar A_u(x)|
 \lesssim&\,
 \varepsilon^\infty
 \bigl(
     |\nabla^2u(x)|+|\nabla p(x)|
     +|u(x)|\,|\nabla u(x)|
 \bigr)
 \\
 \left|
 \mathbf P
 \left[
 v_j\bar\chi(\phi_\varepsilon-f_2)
 \right](x)
 \right|
 \lesssim&\,
 \varepsilon^\infty
 \big (
     |\nabla u(x)|+|p(x)|+|u(x)|^2
 \big ),
\end{align*}
for $1\leq j\leq 3$.
Using the bounds \eqref{LNZA.3}, \eqref{LNZA.3-1} and \eqref{NJKA.11} on $(u,p)$,  we further obtain 
 \begin{align}\label{G7.45}
 \|\mathbf P \bar A_u\|_{L^{6/5,2}}
  \lesssim
 \varepsilon^\infty\left(
 \|\nabla^2u\|_{L^{6/5,2}}+\|\nabla p\|_{L^{6/5,2}}+\||u|\,|\nabla u|\|_{L^{6/5,2}}\right)
 \lesssim
 \delta\varepsilon^\infty.
\end{align}

For the Besov estimate, we use the spatial cutoff function
$\zeta$ defined in \eqref{cut}. Since $\zeta=0$ on $\partial\Omega$, while both $1-\zeta$ and $\nabla\zeta$ have compact supports, we have
\begin{align*}
 \mathbf1_{\Omega^c}\mathbf P\bar A_u
 =&\,
 -\sum_{j=1}^3
 \partial_j
 \left\{
 \zeta\mathbf P
 \left[
 v_j\bar\chi(\phi_\varepsilon-f_2)
 \right]
 \right\}
 +
 \mathbf1_{\Omega^c}
 \sum_{j=1}^3
 (\partial_j\zeta)\mathbf P
 \left[
 v_j\bar\chi(\phi_\varepsilon-f_2)
 \right]
 \\
 &-
 \mathbf1_{\Omega^c}(1-\zeta)\mathbf P
 \left[
 v\cdot\nabla_x
 \bigl\{\bar\chi(\phi_\varepsilon-f_2)\bigr\}
 \right].
\end{align*}
By the embeddings $L^1 (\mathbb R^3)\hookrightarrow \dot B_{2,\infty}^{-3/2}(\mathbb R^3)$ and $L^{3/2,\infty}(\mathbb R^3)\hookrightarrow \dot B_{2,\infty}^{-1/2}(\mathbb R^3)$, we further obtain
\begin{align}\label{G7.46}
  \|\mathbf1_{\Omega^c}\mathbf P\bar A_u
   \|_{\dot B^{-3/2}_{2,\infty}}
 \lesssim&\,
 \sum_{j=1}^3
 \left\|
 \zeta\mathbf P
 \left[
 v_j\bar\chi(\phi_\varepsilon-f_2)
 \right]
 \right\|_{\dot B^{-1/2}_{2,\infty}}
 +
 \sum_{j=1}^3
 \left\|
 (\partial_j\zeta)\mathbf P
 \left[
 v_j\bar\chi(\phi_\varepsilon-f_2)
 \right]
 \right\|_{L_v^2(L_x^1)}
 \nonumber\\
 & \quad+
 \left\|
 (1-\zeta)\mathbf P
 \left[
 v\cdot\nabla_x
 \big \{\bar\chi(\phi_\varepsilon-f_2)\big \}
 \right]
 \right\|_{L_v^2(L_x^1)}
 \nonumber\\
 \lesssim&\, \sum_{j=1}^3
 \left\|
 \zeta\mathbf P
 \left[
 v_j\bar\chi(\phi_\varepsilon-f_2)
 \right]
 \right\|_{L^{3/2,\infty}}
 +
 \sum_{j=1}^3
 \left\|
 (\partial_j\zeta)\mathbf P
 \left[
 v_j\bar\chi(\phi_\varepsilon-f_2)
 \right]
 \right\|_{L_v^2(L_x^1)}
 \nonumber\\
 & \quad+
 \left\|
 (1-\zeta)\mathbf P
 \left[
 v\cdot\nabla_x
 \big \{\bar\chi(\phi_\varepsilon-f_2)\big \}
 \right]
 \right\|_{L_v^2(L_x^1)}
\nonumber\\
 \lesssim&\,
 \varepsilon^\infty
 \Big[
 \big\|
     |\nabla u|+|p|+|u|^2
 \big\|_{L^{3/2,\infty}}
 +
 \big\|
     |\nabla^2u|+|\nabla p|
     +|u|\,|\nabla u|
 \big\|_{L^{6/5,2}}
\Big]
\nonumber \\
 \lesssim&\,
 \delta\varepsilon^\infty,
\end{align}
where we have used \eqref{f1}-\eqref{df} in the third inequality, and the bounds  \eqref{LNZA.3}, \eqref{LNZA.3-1} and \eqref{NJKA.11} on $(u,p)$ and ${\rm supp}(1-\zeta), {\rm supp}\nabla \zeta \subset\subset \Omega^c$ in the last inequality.  Combining \eqref{G7.45} and \eqref{G7.46} yields \eqref{G7.38}.

Next, we show \eqref{G7.39}. By the Gaussian bounds in $v$ of  $f_1$, $f_2$ and $\phi_\varepsilon$, we obtain that
\begin{align*}
 \|w\nu^{-1}\bar A_u(x,\cdot)\|_{L^\infty_v}+\|\nu^{-\frac12}\bar A_u(x,\cdot)\|_{L^2_v}
 \lesssim&\,
 |\nabla^2u|+|\nabla p|+|u|\,|\nabla u|
 +
 |u|\bigl(|\nabla u|+|p|+|u|^2\bigr)
 \\
 &+
 \varepsilon
 \big (|\nabla u|+|p|+|u|^2\big )^2
 +
 \varepsilon^\infty
 \bigl(|\nabla u|+|p|+|u|^2\bigr)
 \\
 \lesssim &\,
 |\nabla^2u|+|\nabla p|
  +|\nabla u|+|p|+|u|^2.
\end{align*}
 From  the bounds \eqref{LNZA.3}, \eqref{LNZA.3-1}, \eqref{NJKA.11} and \eqref{NJKA.11-1} on $(u,p)$ and Minkovski inequality, we further obtain
\begin{align*}
 &\|\nu^{-1/2}\bar A_u\|_{L_{v}^2(L^2_{x})}
 +
 \|\nu^{-1/2} \bar A_u\|_{L^2_v(L^{3/2,\infty}_{x})}
 +
 \|w\nu^{-1}\bar A_u\|_\infty
 \lesssim\delta,
\end{align*}
which is the desired estimate \eqref{G7.39}.

Now we establish \eqref{G7.40}. From \eqref{G7.17}  and \eqref{f2}, we obtain that
\begin{align*}
 |\bar R|_{2,-}
 +|w\bar R|_{\infty,-}
 \lesssim&\,
 \sum_{\pm}
 \left\{
 |\chi(f_2-\phi_\varepsilon)|_{2,\pm}
 +
 |w\chi(f_2-\phi_\varepsilon)|_{\infty,\pm}
 \right\}
 \\
 \lesssim&\,
     \|\nabla u\|_{L^\infty(\partial\Omega)}+\|p\|_{L^\infty(\partial\Omega)}+\|u\|_{L^\infty(\partial\Omega)}
 \lesssim \delta,
\end{align*}
where we have used \eqref{NJKA.11} in the last inequality. Thus, the estimate \eqref{G7.40} follows.

\begin{comment}
We now prove \eqref{G7.41}--\eqref{G7.43}.
Through direct calculation, one gets
\begin{align*}
 |\mathscr Q(x,v)|
 \lesssim
 \left[
 |u(x)|
 +
 \varepsilon
 \big  (
     |\nabla u(x)|+|p(x)|+|u(x)|^2
 \big )
 \right]e^{-|v|^2/8}.
\end{align*}
by using Lemmas \ref{LA.1}--\ref{LA.2} yields
\begin{align*}
 \|\nu^{1/2}\mathscr Q\|_{L^{3,\infty}}
 +\|w\mathscr Q\|_\infty
 \lesssim&\,
 \|u\|_{L^{3,\infty}(\Omega^c)\cap L^\infty(\Omega^c)}
  +
 \varepsilon
 \big\|
     |\nabla u|+|p|+|u|^2
 \big\|_{L^{3,\infty}(\Omega^c)\cap L^\infty(\Omega^c)}
 \lesssim \delta.
\end{align*}
Owing to Proposition \ref{PropNZG3.1} and Lemmas  \ref{LA.1}--\ref{LA.2}, we arrive at
 \begin{align*}
 \|\nu^{-1/2}
   2\widetilde\Gamma_0(\mathscr Q,\bar R)\|_2
 \lesssim&\,
 \|\nu^{1/2}\mathscr Q\|_{L^{3,\infty}}
 \|\nu^{1/2}\bar R\|_{L^{6,2}}
 \lesssim
 \delta\|\nu^{1/2}R\|_{L^{6,2}},
 \\
 \|\nu^{-1/2}
   2\widetilde\Gamma_0(\mathscr Q,\bar R)
   \|_{L^{3/2,\infty}}
 \lesssim&\,
 \|\nu^{1/2}\mathscr Q\|_{L^{3,\infty}}
 \|\nu^{1/2}\bar R\|_{L^{3,\infty}}
 \lesssim
 \delta\|\nu^{1/2}R\|_{L^{3,\infty}}.
\end{align*}
Similarly,
\begin{align*}
 \|w\nu^{-1}
   2\widetilde\Gamma_0(\mathscr Q,\bar R)\|_\infty
  \lesssim
 \|w\mathscr Q\|_\infty
 \|w\bar R\|_\infty
  \lesssim
 \delta\|wR\|_\infty.
\end{align*}
Hence, we complete the proof of \eqref{G7.41}--\eqref{G7.43}.
\end{comment}

Finally, substituting $g=\sqrt\varepsilon\,\bar A_u$
and $R=\bar R$ into the functional $\mathcal M$ defined in \eqref{Th defn}, we obtain 
\begin{align*}
 \mathcal M(\sqrt\varepsilon\,\bar A_u,\bar R)
 \lesssim&\,
 \varepsilon\|\nu^{-1/2}\bar A_u\|_{L_{v}^2(L^2_{x})}^2
 +
 \varepsilon^2
 \|\nu^{-1/2}\bar A_u\|_{L^2_v(L^{3/2,\infty}_{x})}^2
 +
 \varepsilon^4
 \|w\nu^{-1}\bar A_u\|_\infty^2
 +
 \varepsilon^{-1}
 \|\mathbf P\bar A_u\|_{L^{6/5,2}}^2
 \\
 &+ 
 \|\mathbf1_{\Omega^c}\mathbf P\bar A_u
   \|_{\dot B^{-3/2}_{2,\infty}}^2+
 |\bar R|_{2,-}^2
 +
 \varepsilon|w\bar R|_{\infty,-}^2
 +
 \varepsilon^{-1}
 \|Z_{\gamma_-}(\bar R)\|_{L^2(\partial\Omega)}^2
 \\
 \lesssim&\,
 \delta^2
 \big(
 1+\varepsilon+\varepsilon^2+\varepsilon^4
 +(\varepsilon^{-1}+1)\varepsilon^{\infty}
 \big)
 \lesssim  
 \delta^2,
\end{align*}
which is the desired estimate \eqref{G7.44}. The proof of Lemma \ref{prop7.5} is therefore complete.
\end{proof}

To control nonlinear terms in \eqref{G7.25}, we need the following bounds on boundary operator
$P_\gamma^u\widetilde f_R$ and collision terms
involving $\bar f_R$.

\begin{lem}[{\!\!\cite{EGM-2018-CMP}}, Proposition 6.5]\label{prop7.4}
 Let $w(v)$ be the weight function given in \eqref{weight}. If $\delta=\|u_b\|_{C^{2,\alpha}(\partial\Omega)}$ and $\varepsilon$ are  sufficiently small, the following assertions hold:
\begin{itemize}
\item[(a)]
The boundary correction satisfies
\begin{align}
 |P_\gamma^u\widetilde f_R|_{2,-}+\|Z_{\gamma_+}(\tilde{f}_{R})\|_{L^2(\Omega)}
 \lesssim&\,
 \left[
 \varepsilon
 \left(
 \delta+\sqrt\varepsilon\|wf_R\|_\infty
 \right)
 \right]^{1+\beta}
 |f_R|_{2,+},
 \label{G7.27}
 \\
 |wP_\gamma^u\widetilde f_R|_{\infty,-}
 \lesssim&\,
 \left[
 \varepsilon
 \left(
 \delta+\sqrt\varepsilon\|wf_R\|_\infty
 \right)
 \right]^{1+\beta}
 |wf_R|_{\infty,+}.
 \label{G7.28}
\end{align}

\item[(b)]
  For the difference estimates, we have  
\begin{align}
  |P_\gamma^u(\widetilde  f_{R_1}-\widetilde f_{R_2})|_{2,-}
  \lesssim&\,
 \left[
 \varepsilon
 \left(
 \delta+\sqrt\varepsilon
 \max_{i=1,2}\|wf_{R_i}\|_\infty
 \right)
 \right]^{1+\beta}
 |f_{R_1}-f_{R_2}|_{2,+},
 \label{G7.29}
 \\
  |wP_\gamma^u(\widetilde f_{R_1}-\widetilde f_{R_2})|_{\infty,-}
  \lesssim&\,
 \left[
 \varepsilon
 \left(
 \delta+\sqrt\varepsilon
 \max_{i=1,2}\|wf_{R_i}\|_\infty
 \right)
 \right]^{1+\beta}
 |w(f_{R_1}-f_{R_2})|_{\infty,+}.
 \label{G7.30}
\end{align}

\item[(c)]
The gain and loss terms satisfy the pointwise estimates
\begin{align}
 \big|\Gamma^\pm(\bar f_R,\bar f_R)\big|
 \leq&\,
 \Gamma^\pm(|f_R|,|f_R|),
 \label{G7.31}
 \\
  \big|
 \Gamma^\pm(\bar f_{R_1},\bar f_{R_1})
 -
 \Gamma^\pm(\bar f_{R_2},\bar f_{R_2})
 \big|
 \leq&\,
 2\widetilde\Gamma^\pm
 \big (
 |f_{R_1}|+|f_{R_2}|,\,
 |f_{R_1}-f_{R_2}|
 \big ).
 \label{G7.32}
\end{align}
\end{itemize}
 \end{lem}

\begin{lem}[Nonlinear estimates] \label{prop7.7}
We have
\begin{align}
\label{G7.49}
 \sqrt\varepsilon
 \|\nu^{-1/2}
   \Gamma (\bar f_R,\bar f_R)\|_{L_v^2(L^2_{x})}
 \lesssim&\,\|f_R\|_{\mathcal X}^2,\\
 \label{G7.50}
 \sqrt\varepsilon
 \|\nu^{-1/2}
   \Gamma(\bar f_R,\bar f_R)\|_{L^2_v(L^{3/2,\infty}_{x})}
 \lesssim&\,
 \varepsilon^{-1/2}\|f_R\|_{\mathcal X}^2,
 \\
 \label{G7.51}
 \sqrt\varepsilon
 \|w\nu^{-1}
   \Gamma(\bar f_R,\bar f_R)\|_\infty
 \lesssim&\,
 \varepsilon^{-1/2}\|f_R\|_{\mathcal X}^2,\\
 \label{G7.41}
 \|\nu^{-1/2}
   \widetilde\Gamma(\mathscr Q,\bar f_R)\|_{L_v^2(L^2_{x})}
 \lesssim&\,
 \delta
 \|\nu^{1/2}f_R\|_{ L_{v}^2(L ^{6,2}_{x})},
 \\\label{G7.42}
 \|\nu^{-1/2}
   \widetilde\Gamma(\mathscr Q,\bar f_R)
   \|_{ L^2_v(L ^{3/2,\infty}_{x})}
 \lesssim&\,
 \delta
 \|\nu^{1/2}f_R\|_{ L_{v}^2(L ^{3,\infty}_{x}) },\\ \label{G7.43}
 \|w\nu^{-1}
   \widetilde\Gamma(\mathscr Q,\bar f_R)\|_\infty
 \lesssim&\,
 \delta\|wf_R\|_\infty.
\end{align}
\end{lem}

\begin{proof} We first show \eqref{G7.49}-\eqref{G7.51}. From the interpolation \eqref{PA4}, we have
\begin{align*}
 \|\nu^{1/2}
   \{\mathbf I-\mathbf P\}f_R\|_{L^2_v(L^{6,2}_{x})}
 \lesssim&\,
 \|\{\mathbf I-\mathbf P\}f_R\|_\nu^{\frac{1}{3}}
 \|wf_R\|_\infty^{\frac{2}{3}}
 \\
 \lesssim&\,
 \big (\varepsilon\|f_R\|_{\mathcal X}\big )^{\frac{1}{3}}
 \big (\varepsilon^{-\frac{1}{2}}\|f_R\|_{\mathcal X}\big )^{\frac{2}{3}}
 \lesssim
 \|f_R\|_{\mathcal X},
 \\
 \|\nu^{1/2}
   \{\mathbf I-\mathbf P\}f_R\|_{L^2_v(L^{3,\infty}_{x})}
 \lesssim&\,
 \|\{\mathbf I-\mathbf P\}f_R\|_\nu^{\frac{2}{3}}
 \|wf_R\|_\infty^{\frac{1}{3}}
 \\
 \lesssim&\,
 \big (\varepsilon\|f_R\|_{\mathcal X}\big )^{\frac{2}{3}}
 \big (\varepsilon^{-\frac{1}{2}}\|f_R\|_{\mathcal X}\big )^{\frac{1}{3}}
  \lesssim
 \sqrt\varepsilon\,\|f_R\|_{\mathcal X}.
\end{align*}
By the definition of $\mathbf{P}$, we also have
\begin{align*}
 \|\nu^{1/2}\mathbf Pf_R\|_{L^2_v(L^{6,2}_{x})}+\sqrt\varepsilon
 \|\nu^{1/2}\mathbf Pf_R\|_{L^2_v(L^{3,\infty}_{x})}
 \lesssim
\|f_R\|_{\mathcal X}.
\end{align*}
Combining these bounds together, we have
\begin{align}\label{G7.52}
 \|\nu^{1/2}f_R\|_{L^2_v(L^{6,2}_{x})}
 +
 \sqrt\varepsilon
 \|\nu^{1/2}f_R\|_{L^2_v(L^{3,\infty}_{x})}
 \lesssim
\|f_R\|_{\mathcal X}.
\end{align}

By applying \eqref{G7.31} and the product estimate \eqref{PA2} to $\Gamma(\bar f_{R},\bar f_{R})$ and using \eqref{G7.52}, we obtain  
\begin{align*}
 \sqrt\varepsilon
 \|\nu^{-1/2}\Gamma(\bar f_R,\bar f_R)\|_{L_{v}^2(L^2_{x})}
\lesssim &\,
 \sqrt\varepsilon
 \|\nu^{1/2}f_R\|_{L^2_v(L^{3,\infty}_{x})}
 \|\nu^{1/2}f_R\|_{L^2_v(L^{6,2}_{x})}
 \lesssim
\|f_R\|_{\mathcal X}^2,
 \\
 \sqrt\varepsilon
 \|\nu^{-1/2}
   \Gamma(\bar f_R,\bar f_R)\|_{L^2_v(L^{3/2,\infty}_{x})}
 \lesssim&\,
 \sqrt\varepsilon
 \|\nu^{1/2}f_R\|_{L^2_v(L^{3,\infty}_{x})}^2
 \lesssim
 \varepsilon^{-1/2}\|f_R\|_{\mathcal X}^2.
\end{align*}
Here we have used the following standard bilinear estimate (cf. \cite[Theorem 1.2.3]{UY}) for the collision operator
$$\|\nu^{-\frac12}\Gamma^{\pm}(f,g)\|_{L^2_v}\leq C\|\nu^{\frac12}f\|_{L^2_v}\|g\|_{L^2_v}+C\|\nu^{\frac12}g\|_{L^2_v}\|f\|_{L^2_v}.
$$
By the weighted $L^\infty$ estimate $\|\nu^{-1}w\Gamma(f,g)\|_{L^\infty_v}\leq C\|wf\|_{L^\infty_v}\|wg\|_{L^\infty_v}$ in \cite[Lemma 9]{Gy-2010-ARMA}, we obtain
\begin{align*}
 \sqrt\varepsilon
 \|w\nu^{-1}\Gamma(\bar f_R,\bar f_R)\|_\infty
  \lesssim
 \sqrt\varepsilon\,\|w\bar f_R\|_\infty^2
 \lesssim
 \sqrt\varepsilon\,\|wf_R\|_\infty^2
 \lesssim
 \varepsilon^{-1/2}\|f_R\|_{\mathcal X}^2.
\end{align*}
Thus, we complete the proof of \eqref{G7.49}--\eqref{G7.51}. The proof of \eqref{G7.41}--\eqref{G7.43} are similar by noting that
$$\|\nu^{-1/2}\mathscr Q\|_{L^2_v(L^{3,\infty}_{x})}+\|\nu^{1/2}\mathscr Q\|_{L^2_v(L^{6,2}_{x})}+\|w\nu^{-1}\mathscr Q\|_{\infty}\lesssim \|(u,\nabla u,p)\|_{L^{3,\infty}\cap L^{6,2}\cap L^\infty}\lesssim \delta,
$$
where we  used \eqref{LNZA.3}, \eqref{NJKA.11} and \eqref{NJKA.11-1} in the last inequality. The proof of Lemma \ref{prop7.7} is complete.
\end{proof}

\subsection{Proof of Theorem \ref{T1.1}} We now construct the solution to \eqref{G7.25} by the following iteration scheme:
\begin{equation}\label{iter}
 \left\{
 \begin{aligned}
 &v\cdot\nabla_x f_{R}^{(\ell+1)}
 +\varepsilon^{-1}Lf_{R}^{(\ell+1)}
 =
 g^{(\ell)},
 \qquad(x,v)\in\Omega^c\times\mathbb R^3,
 \\
& f_{R}^{(\ell+1)}|_{\gamma_-}
 =
 P_\gamma f_{R}^{(\ell+1)}
 +\sqrt\varepsilon\,R^{(\ell)},
 \end{aligned}
 \right.
\end{equation}
where $f_{R}^{(0)}=0$, and 
\begin{align*}
 g^{(\ell)}
 =&\, \sqrt\varepsilon\,\bar A_u+
 2\widetilde\Gamma(\mathscr Q,\bar f_{R}^{(\ell)}
 +
 \sqrt\varepsilon\,
 \Gamma(\bar f_{R}^{(\ell)},\bar f_{R}^{(\ell)}),
 \\
 R^{(\ell)}
 =&\,
 \bar R
 +
 \varepsilon^{-1/2}
 (P_\gamma^u-P_\gamma)f_{R}^{(\ell)}
 +
 \varepsilon^{-1/2}
 P_\gamma^u\widetilde f_{R}^{(\ell)}.
\end{align*}
Here, $\bar f_{R}^{(\ell)}$ and $\widetilde f_R^{(\ell)}$ are defined in terms of $f_{R}^{(\ell)}$ via \eqref{G7.11}.

\begin{comment}
From Lemma \ref{L7.3} and   \eqref{G7.26}, one gets
\begin{align}\label{G7.48}
 \mathbf Pg_\ell
  =
 \sqrt\varepsilon\,\mathbf P_0\bar A_0,
 \qquad
 z_\gamma(r_\ell)
 =
 \varepsilon^{-1/2}
 z_{\gamma_+}(\widetilde R_\ell).
\end{align}
For notational simplicity, throughout this subsection, we denote \begin{align*} 
[[f]]=[[f]]_{\beta,\beta'}.
\end{align*}
\end{comment}
Now we establish the uniform bounds and convergence of the sequence $\{f_{R}^{(\ell)}\}_{\ell\geq0}$. Recall the norm $\|\cdot\|_{\mathcal X}$ defined in \eqref{f-norm}.

\begin{prop}\label{thm7.6}
Let $0<\varepsilon\ll 1$.   {There exists $\delta_0>0$, such that if $\delta\in (0,\delta_0)$, the approximate sequence $\{f_R^{(\ell)}\}_{\ell=0}^\infty$} satisfies the following bounds:
\begin{align}\label{G7.53}
 \sup_{\ell\geq0}
 \bigl(
 \|f_{R}^{(\ell)}\|_{\mathcal X}+|f_{R}^{(\ell)}|_{2,+}
 \bigr)
 \leq C_0\delta,
\end{align}
and  
\begin{align}\label{G7.54}
\|f_{R}^{(\ell+1)}-f_{R}^{(\ell)}\|_{\mathcal X}
 +
 |f_{R}^{(\ell+1)}-f_{R}^{(\ell)}|_{2,+}
\leq
C_0\delta
 \big (
 \|f_{R}^{(\ell)}-f_{R}^{(\ell-1)}\|_{\mathcal X}
 +
 |f_{R}^{(\ell)}-f_{R}^{(\ell-1)}|_{2,+}
 \big ).
\end{align}
Here $C_0$ is an universal constant and does not depend either on $\varepsilon$ or $\delta.$
\end{prop}
\begin{comment}
Moreover, there exists $R$ such that
\begin{align*}
 \|R_\ell-R\|_{\mathcal x}
 +
 |R_\ell-R|_{2,+}
 \longrightarrow0
 \quad\text{as}\quad\ell\longrightarrow\infty.
\end{align*}
and
\begin{align*}
 \|R\|_{\mathcal X}+|R|_{2,+}\leq C_0\delta.
\end{align*}
Here, $C_0$ is independent of $\varepsilon$ and $\delta$.
\end{comment}
\begin{proof}
We first show \eqref{G7.53}. From linear estimate \eqref{Th ineq} and trace estimate \eqref{G2.5}, we obtain
\begin{align}\label{G7.55}
 \|f_{R}^{(\ell+1)}\|_{\mathcal X}+|f_{R}^{(\ell+1)}|_{2,+}
 \lesssim
 \mathcal M(g^{(\ell)},R^{(\ell)})^{1/2}.
\end{align}
By applying \eqref{G7.41}–\eqref{G7.43} from Lemma \ref{prop7.7}, one obtains
\begin{align}\label{NJK11}
 &\|\nu^{-1/2}
   2\widetilde\Gamma(\mathscr Q,\bar f_{R}^{(\ell)})\|_{L_v^2(L^2_{x})}
 +
 \sqrt\varepsilon
 \|\nu^{-1/2}
   2\widetilde\Gamma(\mathscr Q,\bar f_{R}^{(\ell)})
   \|_{L^2_v(L^{3/2,\infty}_{x})}
 +
 \varepsilon^{3/2}
 \|w\nu^{-1}
   2\widetilde\Gamma(\mathscr Q,\bar f_{R}^{(\ell)})\|_\infty
 \nonumber\\
 &\quad\lesssim
 \delta
 \big\{
 \|\nu^{1/2}f_{R}^{(\ell)}\|_{L^2_v(L^{6,2}_{x})}
 +
 \sqrt\varepsilon
 \|\nu^{1/2}f_{R}^{(\ell)}\|_{L^2_v(L^{3,\infty}_{x})}
 +
 \varepsilon^{3/2}\|wf_{R}^{(\ell)}\|_\infty
 \big\}
 \lesssim
 \delta\|f_{R}^{(\ell)}\|_{\mathcal X}.
\end{align}
Similarly, using \eqref{G7.49}--\eqref{G7.51} in Lemma \ref{prop7.7} yields
\begin{align}\label{NJK12}
  \sqrt\varepsilon
 \|\nu^{-1/2}
   \Gamma(\bar  f_{R}^{(\ell)},\bar f_{R}^{(\ell)})\|_{L_{v}^2(L^2_{x})}
 &+
 \varepsilon
 \|\nu^{-1/2}
   \Gamma(\bar f_{R}^{(\ell)},\bar f_{R}^{(\ell)})
   \|_{L^2_v(L^{3/2,\infty}_{x})}\nonumber\\
&+
 \varepsilon^2
 \|w\nu^{-1}
   \Gamma(\bar f_{R}^{(\ell)},\bar f_{R}^{(\ell)})\|_\infty
 \lesssim
\|f_{R}^{(\ell)}\|_{\mathcal X}^2.
\end{align}
Combining \eqref{NJK11} and \eqref{NJK12} together yields
\begin{align}
\mathcal{M}(g^{(\ell)}-\sqrt{\varepsilon}\bar{A}_u,0)\lesssim \|f_{R}^{(\ell)}\|_{\mathcal X}(\delta+ \|f_{R}^{(\ell)}\|_{\mathcal X}).\label{NJK12-1}
\end{align}

We now estimate boundary terms.
Using  $ P_\gamma^uf
 =
 P_\gamma f\,
 e^{\varepsilon u_b\cdot v
    -\varepsilon^2|u_b|^2/2}$
and the  condition $u_b\cdot n=0$, we have
\begin{align*}
 |(P_\gamma^u-P_\gamma)f_{R}^{(\ell)}|_{2,-}
 \lesssim 
 \varepsilon\delta\,|f_{R}^{(\ell)}|_{2,+},
 |w(P_\gamma^u-P_\gamma)f_{R}^{(\ell)}|_{\infty,-}
 \lesssim 
 \varepsilon\delta\,|wf_{R}^{(\ell)}|_{\infty,+},
 Z_{\gamma_-}
 \big((P_\gamma^u-P_\gamma)f_{R}^{(\ell)}\big)
 = 0.
\end{align*}
On the other hand, it follows from Lemma \ref{prop7.4} that
\begin{align*}
  |P_\gamma^u\widetilde f_{R}^{(\ell)}|_{2,-}
 +
 \|Z_{\gamma_+}(\widetilde f_{R}^{(\ell)})
   \|_{L^2(\partial\Omega)}
 \lesssim&\,
 \left[
 \varepsilon
 \big (
 \delta+\sqrt\varepsilon\,\|wf_{R}^{(\ell)}\|_\infty
 \big )
 \right]^{1+\beta}
 |f_{R}^{(\ell)}|_{2,+},
 \nonumber\\
  |wP_\gamma^u\widetilde f_{R}^{(\ell)}|_{\infty,-}
  \lesssim&\,
 \left[
 \varepsilon
 \bigl(
 \delta+\sqrt\varepsilon\,\|wf_{R}^{(\ell)}\|_\infty
 \bigr)
 \right]^{1+\beta}
|wf_{R}^{(\ell)}|_{\infty,+}.
\end{align*}
Owing to Lemma \ref{L7.3}, we have
\begin{align*}
 \varepsilon^{-\frac{1}{2}}
 \|Z_\gamma(R^{(\ell)}-\bar R)\|_{L^2(\partial\Omega)}
  =
 \varepsilon^{-1}
 \|Z_{\gamma_+}(\widetilde f_{R}^{(\ell)})
   \|_{L^2(\partial\Omega)}
  \lesssim
 \varepsilon^\beta
 \big(
 \delta+\sqrt\varepsilon\,\|wf_{R}^{(\ell)}\|_\infty
 \big)^{1+\beta}
 |f_{R}^{(\ell)}|_{2,+}.
\end{align*}
Consequently, we arrive at
\begin{align}\label{G7.57}
  \mathcal M(0,R^{(\ell)}-\bar R)^{1/2}
\lesssim&\,
 |R^{(\ell)}-\bar R|_{2,-}
 +
 \sqrt\varepsilon
 |w(R^{(\ell)}-\bar R)|_{\infty,-}
 +
 \varepsilon^{-\frac{1}{2}}
 \|Z_\gamma(R^{(\ell)}-\bar R)\|_{L^2(\partial\Omega)}
 \nonumber\\
 \lesssim&\,
 \Big[
 \sqrt\varepsilon\,\delta
 +
 \varepsilon^\beta
 \big (\delta+\|f_{R}^{(\ell)}\|_{\mathcal X}\big )^{1+\beta}
 \Big]
 \big (
\|f_{R}^{(\ell)}\|_{\mathcal X}+|f_{R}^{(\ell)}|_{2,+}
 \big ).
\end{align}

Combining \eqref{G7.44}, \eqref{NJK12-1} and \eqref{G7.57},
we obtain that
\begin{align}\label{G7.58}
 \mathcal M(g^{(\ell)},R^{(\ell)})^{1/2}
 \lesssim&\,
 \mathcal M
 \big(\sqrt\varepsilon\,\bar A_u,\bar R\big)^{1/2}
 +
 \mathcal M
 \big(g^{(\ell)}-\sqrt\varepsilon\,\bar A_u,0\big)^{1/2}
 +
 \mathcal M
 \big (0,R^{(\ell)}-\bar R\big )^{1/2}
 \nonumber\\
 \lesssim &\,
 \delta+\delta\|f_{R}^{(\ell)}\|_{\mathcal X}+\|f_{R}^{(\ell)}\|_{\mathcal X}^2
 +
 \Big[
 \sqrt\varepsilon\,\delta
 +
 \varepsilon^\beta
 \big(\delta+\|f_{R}^{(\ell)}\|_{\mathcal X}\big)^{1+\beta}
 \Big]
 \big (
 \|f_{R}^{(\ell)}\|_{\mathcal X}+|f_{R}^{(\ell)}|_{2,+}
 \big ).
\end{align}

Suppose that
\begin{align*}
 \|f_{R}^{(\ell)}\|_{\mathcal X}+|f_{R}^{(\ell)}|_{2,+}\leq C_0\delta.
\end{align*}
Then substituting \eqref{G7.58} into \eqref{G7.55}, we further obtain
\begin{align*}
 \|f_{R}^{(\ell+1)}\|_{\mathcal X}+|f_{R}^{(\ell+1)}|_{2,+}
 \lesssim&\,
 \mathcal M(g^{(\ell)},R^{(\ell)})^{1/2}
 \\
  \leq&\,
 C\delta
 +
 CC_0\delta
 \big[
 (2+C_0)\delta
 +
 \big ((1+C_0)\delta\big )^{1+\beta}
 \big],
\end{align*}
where we used $0<\varepsilon\ll1$. Thus, the uniform bound \eqref{G7.53} follows by choosing $\delta$ sufficiently small 
\begin{comment}
such that
\begin{align*}
 C\big[
 (2+C_0)\delta
 +
 \big((1+C_0)\delta\big )^{1+\beta}
 \big]
 \leq\frac12,
\end{align*}
we obtain
\begin{align*}
\|R_{\ell+1}\|_{\mathcal X}+|R_{\ell+1}|_{2,+}
 \leq
 \frac12C_0\delta+\frac12C_0\delta
 =
 C_0\delta.
\end{align*}
The uniform bound \eqref{G7.53} follows from
\end{comment}
and an induction argument. The contraction estimate \eqref{G7.54} can be obtained similarly, by using the difference estimates \eqref{G7.29}, \eqref{G7.30} and \eqref{G7.32}. The proof of Proposition \ref{thm7.6} is complete.
\end{proof}

Now we prove the main result.

\begin{proof}[\bf Proof of Theorem \ref{T1.1}]
By Proposition \ref{thm7.6}, for sufficiently small $\delta$, the iteration scheme \eqref{iter} converges in the space $\mathcal X$. Therefore, there exists a mild solution $f_R$ to the nonlinear
problem \eqref{G7.25} satisfying
\begin{align*}
 \|f_R\|_{\mathcal X}+|f_R|_{2,+}\lesssim\delta.
\end{align*}
\begin{comment}
\begin{align*}
 F^\varepsilon
 =
 \mu+\varepsilon\sqrt\mu\,\mathscr Q
 +\varepsilon^{3/2}\sqrt\mu\,R.
\end{align*}
Then, $F^\varepsilon$ is a mild solution of
the modified Boltzmann system \eqref{G7.1}.
Moreover,
\begin{align*}
 \left\|
 w\frac{F^\varepsilon-\mu}{\sqrt\mu}
 \right\|_\infty
 \leq
 \varepsilon\|w\mathscr Q\|_\infty
 +
 \varepsilon^{3/2}\|wR\|_\infty
  \lesssim
 \varepsilon\delta.
\end{align*}
In particular, $F^\varepsilon\in L^\infty$.
Proposition \ref{prop7.1} therefore gives
\begin{align*}
 (F^\varepsilon)^-=0,
 \qquad
 F^\varepsilon=(F^\varepsilon)^+\geq0.
\end{align*}
Consequently, we have
\begin{align*}
 \widetilde R
 =
 \frac{(F^\varepsilon)^-}
      {\varepsilon^{3/2}\sqrt\mu}
 =0,
 \qquad
 \bar R=R.
\end{align*}
Subsequently, the system   \eqref{G7.1} can be transformed into
\begin{align*}
 v\cdot\nabla_xF^\varepsilon
 =
 \varepsilon^{-1}Q(F^\varepsilon,F^\varepsilon),
 \qquad
 F^\varepsilon|_{\gamma_-}
 =
 P_\gamma^w(F^\varepsilon|_{\gamma_+}).
\end{align*}
\end{comment}
By Lemma \ref{prop7.1}, $F^\varepsilon= \mu+\varepsilon\sqrt\mu\,\mathscr Q
 +\varepsilon^{3/2}\sqrt\mu\,f_R$ is a nonnegative mild
solution of the nonlinear Boltzmann equation \eqref{I1}.

Now we define
$
f_R^\varepsilon=f_R+\sqrt{\varepsilon}\bar{\chi}(\phi_\varepsilon-f_2),
$
where $\bar{\chi}$ is the velocity cut-off function given by \eqref{G7.5}. Then it holds that  
 $$F^{\varepsilon}=\mu+\sqrt{\mu}\left(\varepsilon f_1+\varepsilon^2f_2+\varepsilon^{\frac32} f_R^{\varepsilon}\right).$$

\begin{comment}
Next, we concentrate on the original expansion and the error estimate. Using the definition of $\mathscr Q$, we have
\begin{align*}
 \mathscr Q
  =
 f_1+\varepsilon
 \bigl(\chi f_2+\bar\chi\phi_\varepsilon\bigr)
  =
 f_1+\varepsilon f_2
 +
 \varepsilon\bar\chi(\phi_\varepsilon-f_2),
\end{align*}
which implies that
\begin{align*}
 F^\varepsilon
  =&\,
 \mu+\varepsilon\sqrt\mu\,f_1
 +\varepsilon^2\sqrt\mu\,f_2
 +
 \varepsilon^{\frac{3}{2}}\sqrt\mu
 \left[
 R+\sqrt\varepsilon\,
 \bar\chi(\phi_\varepsilon-f_2)
 \right]\nonumber\\
 =&\,  
 \mu+\sqrt\mu
 \big(
 \varepsilon f_1+\varepsilon^2f_2
 +\varepsilon^{\frac{3}{2}}R^\varepsilon
 \big).
\end{align*}
\end{comment}
 From \eqref{f2}, we deduce that
\begin{align*}
  |\bar\chi(\phi_\varepsilon-f_2)(x,v)|
 \lesssim
 \bigl(
 |\nabla u(x)|+|p(x)|+|u(x)|^2
 \bigr)
 e^{-|v|^2/8}
 \mathbf1_{\{|v|\geq\varepsilon^{-m}\}},
\end{align*}
which together with  bounds \eqref{LNZA.3} and \eqref{LNZA.3-1} on $(u,p)$ yields
\begin{align*}
 \sqrt\varepsilon\|
 \bar\chi(\phi_\varepsilon-f_2)\|_{\mathcal X}
 \lesssim
 \delta \varepsilon^{\infty}
 \lesssim\delta.
\end{align*}
Therefore, the estimate \eqref{LNZT1.4} follows.

We now prove \eqref{LNZT1.5}.  For any $3<p\leq 6,$ from real interpolations
$$\left(L^{3,\infty},L^{6,2}\right)_{(2p-6)/p,p}=\left(L^{2},L^\infty\right)_{(p-2)/2}=L^{p},$$
we obtain
\begin{align*}
 \|\mathbf Pf_R^\varepsilon\|_{p}\lesssim \|\mathbf{P}f_R^\varepsilon\|_{L^{3,\infty}}^{\frac{6-p}{p}}\|\mathbf{P}f_R^\varepsilon\|_{6}^{\frac{2p-6}{p}}\lesssim \delta \varepsilon^{-\frac{6-p}{2p}},
\end{align*}
and
\begin{align*}
 \|\{\mathbf I-\mathbf P\}f_R^\varepsilon\|_p
  \lesssim
 \|\{\mathbf I-\mathbf P\}f_R^\varepsilon\|_2^{\frac{2}{p}}
 \|wf_R^\varepsilon\|_\infty^{\frac{p-2}{p}}
 \lesssim\delta \varepsilon^{\frac{6-p}{2p}}.
\end{align*}
Combining these two bounds yields
\begin{align}
 \|f_R^\varepsilon\|_p\lesssim\delta \varepsilon^{-\frac{6-p}{2p}}.\nonumber
\end{align}
Moreover,  it follows from \eqref{f2}, \eqref{LNZA.3} and \eqref{NJKA.11-1} that 
\begin{align}%\label{ZZ2}
 \|f_2\|_p
 \lesssim
 \bigl\|
 |\nabla u|+|p|+|u|^2
 \bigr\|_{p}
 \lesssim\delta.\nonumber
\end{align}
We then conclude that
\begin{align*}
 \left\|
 \frac{F^\varepsilon-\mu}{\varepsilon\sqrt\mu}
 -(u\cdot v)\sqrt\mu
 \right\|_p
 \leq
 \varepsilon\|f_2\|_p
 +
 \sqrt\varepsilon\|f_R^\varepsilon\|_p
  \lesssim
 \delta\varepsilon^{\frac{p-3}{p}},
\end{align*}
which yields \eqref{LNZT1.5}. The proof of Theorem \ref{T1.1} is therefore complete.
\begin{comment}
Let $F_1^\varepsilon$ and $F_2^\varepsilon$
be two mild solutions of \eqref{I1} with
remainders satisfying
$[[R_j^\varepsilon]]\leq C_0\delta$, $j=1,2$. From Theorem \ref{Th linear}, we can prove that
\begin{align*}
 [[R_1^\varepsilon-R_2^\varepsilon]]
 \leq&\,
 C\big (
 \delta+[[R_1^\varepsilon]]+[[R_2^\varepsilon]]
 +\sqrt\varepsilon\,\delta
 \big )
 [[R_1^\varepsilon-R_2^\varepsilon]]
 \\
 \leq&\,
 C(1+2C_0+\sqrt\varepsilon)\delta\,
 [[R_1^\varepsilon-R_2^\varepsilon]]
 \\
 \leq&\,
 \frac12[[R_1^\varepsilon-R_2^\varepsilon]],
\end{align*}
where we used the smallness of $\delta$. Therefore, we obtain $R_1^\varepsilon=R_2^\varepsilon$ and
$F_1^\varepsilon=F_2^\varepsilon$, which gives the uniqueness of 
our solution. 
\end{comment}
\end{proof}

\section{Appendix}

\subsection{Estimates on \texorpdfstring{$b$}{} and \texorpdfstring{$c$}{} in Proposition \ref{Prop4.2}}\label{App1} 

\noindent

\underline{\it  Estimate of $\|b^i\|_{L^{6,2}(\Omega^c)}$.} Let
$h_i\in C_c^\infty(\Omega^c)$ and $\varphi_b^i$ solves
\begin{align*}
 -\Delta\varphi_b^i=h_i
 \quad\text{in}\,\,\Omega^c,
 \qquad
 \varphi_b^i=0
 \quad\text{on}\,\,\partial\Omega.
\end{align*}
By virtue of Lemma \ref{L4.1}, we deduce that
\begin{align}\nonumber
 &\|\varphi_{b}^i\|_{L^{6,2}}+\|\nabla\varphi_b^i\|_2
 +\|\nabla^2\varphi_b^i\|_{L^{6/5,2}}
 +\|\nabla\varphi_b^i\|_{L^{4/3,2}(\partial\Omega)}
 \lesssim
 \|h_i\|_{L^{6/5,2}}.
\end{align}
We first choose
\begin{align*}
 \psi=\psi_b^{j,i}
 :=
 (v_j^2-1)\sqrt{\mu}\,
 \partial_i\varphi_b^i,
 \qquad j=1,2,3,
\end{align*}
and substitute it into the weak formulation \eqref{G4.1}. By a direct computation, we obtain
\begin{align}\label{G4.22}
 \iint_{\Omega^c\times\mathbb R^3}
 \mathbf Pf\,v\cdot\nabla_x\psi_b^{j,i}
 \,{\rm d}x\,{\rm d}v 
 =&\,
 \sum_{k,l=1}^3
 \int_{\Omega^c}
 b_k\,\partial_l\partial_i\varphi_b^i
 \bigg[
 \int_{\mathbb R^3}
 (v_j^2-1)v_kv_l\mu(v)\,{\rm d}v
 \bigg]\,{\rm d}x\nonumber\\
 \quad=&\,
 2\int_{\Omega^c}
 b_j\,\partial_j\partial_i\varphi_b^i\,{\rm d}x.
\end{align}
\begin{comment}
Here, we used the fact that the contributions of $a$ and $c$ to  $\iint_{\Omega^c\times\mathbb R^3}\mathbf P_0f\,v\cdot\nabla_x\psi_b^{j,i}\,{\rm d}x\,{\rm d}v$ vanish due to  oddness, and we leveraged the inequality
\begin{align*}
  \int_{\mathbb R^3} (v_j^2-1)v_kv_l\mu(v)\,{\rm d}v =2\delta_{jk}\delta_{jl}.
\end{align*}
\end{comment}
Similar to \eqref{G4.9}--\eqref{G4.11}, we have
\begin{align}\label{G4.23}
  \bigg|
 \iint_{\Omega^c\times\mathbb R^3}
 \{\mathbf I-\mathbf P\}f\,
 v\cdot\nabla_x\psi_b^{j,i}
 \,{\rm d}x\,{\rm d}v
 \bigg| \lesssim&\,
\left(  {\eta\sqrt\varepsilon\|wf\|_\infty}+ {C_{\eta}}\varepsilon^{-1}
 \|\{\mathbf I-\mathbf P\}f\|_\nu\right)\|h_i\|_{L^{6/5,2}},\\
\label{G4.24}
  \varepsilon^{-1}
 \bigg|
 \iint_{\Omega^c\times\mathbb R^3}
 (Lf)\psi_b^{j,i}\,{\rm d}x\,{\rm d}v
 \bigg|  
  \lesssim&\,
 \varepsilon^{-1}
 \|\{\mathbf I-\mathbf P\}f\|_\nu
 \|h_i\|_{L^{6/5,2}}, \\ 
 \label{G4.25}
 \bigg|
 \iint_{\Omega^c\times\mathbb R^3}
 g\psi_b^{j,i}\,{\rm d}x\,{\rm d}v
 \bigg|
 \lesssim&\,
 \|\nu^{-\frac{1}{2}}g\|_{L_v^2(L^2_{x})}
 \|h_i\|_{L^{6/5,2}}.
\end{align}
Now we estimate the boundary terms. Similar to   \eqref{G4.13}, we write  
\begin{align}\label{G4.26}
 &\int_{\gamma_+}
 f\psi_b^{j,i}\,{\rm d}\gamma
 -
 \int_{\gamma_-}
 (P_\gamma f+\sqrt\varepsilon\,R)
 \psi_b^{j,i}\,{\rm d}\gamma \nonumber\\
 =&\,
 \int_{\partial\Omega}\int_{\mathbb R^3}
 P_\gamma f\,\psi_b^{j,i}\,
 n(x)\cdot v\,{\rm d}v\,{\rm d}S_x +
 \int_{\gamma_+}
 (1-P_\gamma)f\,\psi_b^{j,i}\,{\rm d}\gamma
 -
 \sqrt\varepsilon
 \int_{\gamma_-}
 R\psi_b^{j,i}\,{\rm d}\gamma 
:=\sum_{i=1}^{3}J_{i}.
\end{align}
The first term $J_1$ vanishes by evenness in $v$ of $\psi_{b}^{j,i}$:
\begin{align}\label{G4.27}
 J_1 =    \sqrt{2\pi}
 \int_{\partial\Omega}
 Z_{\gamma_+}(f)\,
 \partial_i\varphi_b^i\,\int_{\mathbb R^3}(n\cdot v)(v_{j}^2-1)\mu(v)\,{\rm d}v\,{\rm d}S_x =0.  
\end{align}
Similar to the estimates of $I_2$ and $I_3$ in \eqref{G4.17} and \eqref{G4.18}, we obtain
\begin{align}\label{G4.28}
J_2\lesssim&\, \big(
 {\eta \sqrt\varepsilon\|wf\|_\infty }
 + {C_{\eta}}\varepsilon^{-\frac{1}{2}}|(1-P_\gamma)f|_{2,+}\big)
 \|h_i\|_{L^{6/5,2}},\\ \label{G4.29}
 J_3\lesssim&\,  
 \sqrt\varepsilon\,|wR|_{\infty,-}
 \|h_i\|_{L^{6/5,2}}.
\end{align} 
Substituting  \eqref{G4.27}--\eqref{G4.29} into \eqref{G4.26}, and combining the resulting inequalities with the bounds \eqref{G4.22} to \eqref{G4.25}, we end up with
\begin{align}\label{G4.30}
  \bigg|
 \int_{\Omega^c}
 b_j\,\partial_j\partial_i\varphi_b^i\,{\rm d}x
 \bigg|  \lesssim&\,
 \big ( {\eta \sqrt\varepsilon\|wf\|_\infty} +
  {C_{\eta}}\varepsilon^{-1}
 \|\{\mathbf I-\mathbf P\}f\|_\nu
 + {C_{\eta}}
 \varepsilon^{-\frac{1}{2}}|(1-P_\gamma)f|_{2,+}
 \nonumber\\
 & +
 \sqrt\varepsilon\,|wR|_{\infty,-}
 + \|\nu^{-\frac{1}{2}}g\|_{L_v^2(L^2_{x})}
 \big )\times
 \|h_i\|_{L^{6/5,2}},
\end{align}
for $j=1,2,3$.

For $j\ne i$, we choose the test function
$
 \psi=\bar\psi_b^{i,j}
 :=
 |v|^2v_iv_j\sqrt{\mu}\,
 \partial_j\varphi_b^i
$
and substitute it into the weak formulation \eqref{G4.1}. Through a direct calculation, we obtain
\begin{align}\label{G4.31}
 \iint_{\Omega^c\times\mathbb R^3}
 \mathbf Pf\,
 v\cdot\nabla_x\bar\psi_b^{i,j}
 \,{\rm d}x\,{\rm d}v =
 7\int_{\Omega^c}
 \big(
 b_i\,\partial_j^2\varphi_b^i
 +
 b_j\,\partial_i\partial_j\varphi_b^i
 \big)\,{\rm d}x,
\end{align}
and
 \begin{align*}
 & \int_{\partial\Omega}\int_{\mathbb R^3}
 P_\gamma f\,\bar\psi_b^{i,j}\,
 n(x)\cdot v\,{\rm d}v\,{\rm d}S_x =
 \sqrt{2\pi}
\int_{\partial\Omega}
 Z_{\gamma_+}(f)\,
 \partial_i\varphi_b^i\,\int_{\mathbb R^3}(n\cdot v)|v|^2 v_{i}v_{j}\mu(v)\,{\rm d}v\,{\rm d}S_x=0.
\end{align*}
Consequently, we have
\begin{align}\label{G4.32}
  \bigg|
 \int_{\Omega^c}
 \big(
 b_i\,\partial_j^2\varphi_b^i
 +
 b_j\,\partial_i\partial_j\varphi_b^i
 \big)\,{\rm d}x
 \bigg| 
  \lesssim&\,
  \big ( {\eta \sqrt\varepsilon\|wf\|_\infty} +
 {C_{\eta}}\varepsilon^{-1}
 \|\{\mathbf I-\mathbf P\}f\|_\nu
 + {C_{\eta}}
 \varepsilon^{-\frac{1}{2}}|(1-P_\gamma)f|_{2,+}
 \nonumber\\
 & +
 \sqrt\varepsilon\,|wR|_{\infty,-}
 + \|\nu^{-\frac{1}{2}}g\|_{L_v^2(L^2_{x})}
 \big )\times
 \|h_i\|_{L^{6/5,2}}.
\end{align}

Combining \eqref{G4.22} and \eqref{G4.31} yields
\begin{align*}
 &\frac12
 \iint_{\Omega^c\times\mathbb R^3}
 \mathbf Pf\,
 v\cdot\nabla_x\psi_b^{i,i}
 \,{\rm d}x\,{\rm d}v\\
 &\quad+
 \sum_{j\ne i}
 \bigg\{
 \frac17
 \iint_{\Omega^c\times\mathbb R^3}
 \mathbf Pf\,
 v\cdot\nabla_x\bar\psi_b^{i,j}
 \,{\rm d}x\,{\rm d}v 
 -
 \frac12
 \iint_{\Omega^c\times\mathbb R^3}
 \mathbf Pf\,
 v\cdot\nabla_x\psi_b^{j,i}
 \,{\rm d}x\,{\rm d}v
 \bigg\}\\
 &\quad\quad=
 \int_{\Omega^c}
 b_i\,\Delta\varphi_b^i\,{\rm d}x
 =
 -\int_{\Omega^c}
 b_i h_i\,{\rm d}x,
\end{align*}
which together with \eqref{G4.30} and \eqref{G4.32}  gives
\begin{align}\label{G4.33}
\bigg|
 \int_{\Omega^c}b_i h_i\,{\rm d}x
 \bigg|
 \lesssim&\,    \big ( {\eta \sqrt\varepsilon\|wf\|_\infty} +
 {C_{\eta}}\varepsilon^{-1}
 \|\{\mathbf I-\mathbf P\}f\|_\nu
 + {C_{\eta}}
 \varepsilon^{-\frac{1}{2}}|(1-P_\gamma)f|_{2,+}
 \nonumber\\
 & +
 \sqrt\varepsilon\,|wR|_{\infty,-}
 + \|\nu^{-\frac{1}{2}}g\|_{L_v^2(L^2_{x})}
 \big )\times
 \|h_i\|_{L^{6/5,2}}.
\end{align}
By the duality and \eqref{G4.33}, we deduce that
\begin{align} 
\|b_i\|_{L^{6,2}}
 =
\sup_{\substack{
 0\neq h_i\in C^\infty_0(\Omega^c)}}
 \frac{
 \left| \int_{\Omega^c}
 b_i h_i\,{\rm d}x\right|
 }{
 \|h_i\|_{L^{6/5,2}}
 }
 \lesssim&\, {\eta \sqrt\varepsilon\|wf\|_\infty}+ {C_{\eta}}
 \varepsilon^{-1}
 \|\{\mathbf I-\mathbf P\}f\|_\nu
+ {C_{\eta}}
 \varepsilon^{-\frac{1}{2}}|(1-P_\gamma)f|_{2,+} \nonumber\\
 &+
 \|\nu^{-\frac{1}{2}}g\|_{L_v^2(L^2_{x})} +
 \sqrt\varepsilon\,|wR|_{\infty,-}.\label{G4.34}
\end{align}

\underline{\it Estimate of $a$.}
Let $h_a\in C_c^\infty(\Omega^c)$ be arbitrary, and 
$\varphi_a$ be the solution of
\begin{align*}
 -\Delta\varphi_a
 =
 h_a
 \quad\text{in}\,\,\Omega^c,\qquad
 \partial_n\varphi_a=
 0
 \quad\text{on}\,\,\partial\Omega.
\end{align*}
By Lemma \ref{L4.1}, we obtain
\begin{align*} 
 &\|\varphi_a\|_{L^{6,2}}+\|\nabla\varphi_a\|_2
 +\|\nabla^2\varphi_a\|_{L^{6/5,2}}
 +\|\nabla\varphi_a\|_{L^{4/3,2}(\partial\Omega)}
 \lesssim
 \|h_a\|_{L^{6/5,2}}.
\end{align*}
Then, we  test 
$
 \psi_a(x,v)
 =
 (|v|^2-10)
  v\cdot\nabla_x\varphi_a(x)\sqrt\mu(v)
$
against the weak formulation \eqref{G4.1}. By a direct computation, we obtain
\begin{align}\label{G4.35}
  \iint_{\Omega^c\times\mathbb R^3}
 \mathbf Pf\,
 v\cdot\nabla_x\psi_a\,
 {\rm d}x\,{\rm d}v
  = 
 -5\int_{\Omega^c}
 a\,\Delta\varphi_a\,{\rm d}x
 =
 5\int_{\Omega^c}
 a\,h_a\,{\rm d}x.
\end{align}
Similar to the previous estimates on $b$ and $c$, we deduce that
\begin{align}\label{G4.36}
 \bigg|
 \iint_{\Omega^c\times\mathbb R^3}
 \{\mathbf I-\mathbf P\}f\,
 v\cdot\nabla_x\psi_a\,
 {\rm d}x\,{\rm d}v
 \bigg|\lesssim&\,
 \left( 
  {\eta\sqrt\varepsilon\|wf\|_\infty}+ {C_{\eta}}\varepsilon^{-1}
 \|\{\mathbf I-\mathbf P\}f\|_\nu\right)
 \|h_a\|_{L^{6/5,2}},\\  \label{G4.37}
  \varepsilon^{-1}
 \bigg|
 \iint_{\Omega^c\times\mathbb R^3}
 (Lf)\psi_a\,
 {\rm d}x\,{\rm d}v
 \bigg|\lesssim&\,
 \varepsilon^{-1}
 \|\{\mathbf I-\mathbf P\}f\|_\nu
 \|h_a\|_{L^{6/5,2}}, \\ \label{G4.38}
 \bigg|
 \iint_{\Omega^c\times\mathbb R^3}
 g\psi_a\,
 {\rm d}x\,{\rm d}v
 \bigg| \lesssim&\,
 \|\nu^{-\frac{1}{2}}g\|_{L_v^2(L^2_{x})}
 \|h_a\|_{L^{6/5,2}}.
\end{align}
To estimate the boundary terms, we rewrite
\begin{align}\label{G4.39}
 &\int_{\gamma_+}f\psi_a\,{\rm d}\gamma
 -
 \int_{\gamma_-}
 (P_\gamma f+\sqrt\varepsilon\,R)
 \psi_a\,{\rm d}\gamma\nonumber\\
 =&\,
 \int_{\partial\Omega}\int_{\mathbb R^3}
 P_\gamma f\,\psi_a\,
 n(x)\cdot v\,{\rm d}v\,{\rm d}S_x+
 \int_{\gamma_+}
 (1-P_\gamma )f\,\psi_a\,{\rm d}\gamma
 -
 \sqrt\varepsilon
 \int_{\gamma_-}R\psi_a\,{\rm d}\gamma\nonumber\\
 \equiv:&\, K_1+K_2+K_3.
\end{align}
For each $1\leq i\leq 3$, one has
\begin{align*}
 \int_{\mathbb R^3}
 (n\cdot v)v_i(|v|^2-10)
 \mu(v )\,{\rm d}v
  = -5 n_i,
\end{align*}
which together with Neumann boundary condition $\partial_n \varphi_a|_{\partial \Omega}=0$ yields that
\begin{align}\label{G4.40}
K_1=-5
 \sqrt{2\pi}
 \int_{\partial\Omega}
 Z_{\gamma_+}(f)\,
 \partial_n\varphi_a\,{\rm d}S_x
 =
 0.   
\end{align}
Similar to  \eqref{G4.17}--\eqref{G4.18} and  \eqref{G4.28}--\eqref{G4.29}, we deduce that
\begin{align}\label{G4.41}
K_2\lesssim&\, \big(
  {\eta\sqrt\varepsilon\|wf\|_\infty }+ {C_{\eta}} \varepsilon^{-\frac{1}{2}}|(1-P_\gamma)f|_{2,+}
 \big)
 \|h_a\|_{L^{6/5,2}},\\ \label{G4.42}
 K_3\lesssim&\,  
 \sqrt\varepsilon\,|wR|_{\infty,-}
 \|h_a\|_{L^{6/5,2}}.
\end{align} 
Putting the estimates \eqref{G4.40}–\eqref{G4.42} into \eqref{G4.39} and combining them with   \eqref{G4.35}--\eqref{G4.38}, we obtain 
\begin{align*}
 \bigg|
 \int_{\Omega^c}a\,h_a\,{\rm d}x
 \bigg|
\lesssim&\,    \big( {\eta\sqrt\varepsilon\|wf\|_\infty} + {C_{\eta}}
 \varepsilon^{-1}
 \|\{\mathbf I-\mathbf P\}f\|_\nu
 +
 {C_{\eta}}\varepsilon^{-\frac{1}{2}}|(1-P_\gamma)f|_{2,+}
\nonumber\\
 & +
 \sqrt\varepsilon\,|wR|_{\infty,-}
  +
 \|\nu^{-\frac{1}{2}}g\|_{L_v^2(L^2_{x})}
 \big)\times
 \|h_a\|_{L^{6/5,2}},
\end{align*}
which implies that 
\begin{align}\nonumber
\|a\|_{L^{6,2}}
 =
\sup_{\substack{
 0\neq h_a\in C^\infty_0(\Omega^c)}}
 \frac{
 \left| \int_{\Omega^c}
a h_a\,{\rm d}x\right|
 }{
 \|h_a\|_{L^{6/5,2}}
 }
 \lesssim&\, {\eta \sqrt\varepsilon\|wf\|_\infty}+
 {C_{\eta}}\varepsilon^{-1}
 \|\{\mathbf I-\mathbf P\}f\|_\nu
+{C_{\eta}}\varepsilon^{-\frac{1}{2}}|(1-P_\gamma)f|_{2,+} \nonumber\\
 &+
 \|\nu^{-\frac{1}{2}}g\|_{L_v^2(L^2_{x})} +
 \sqrt\varepsilon\,|wR|_{\infty,-}.      \nonumber
\end{align}
The estimates on $\|a\|_{L^{6,2}}$ and $\|b\|_{L^{6,2}}$ are complete.

\subsection{Proof of Lemma \ref{LZA1}} \label{App2} We set
$
 G_j:=\Omega^c\cap B_{(4-j/5)R},\, j=0,\ldots,5.
$
Then it holds that
\begin{align*}
 G_5=\Omega^c\cap B_{3R}
 \subset G_4\subset\cdots\subset G_0
 =\Omega^c\cap B_{4R}.
\end{align*}
Fix $1 < q < \infty$. By virtue of the compactness and regularity of $\partial\Omega$, we have  
\begin{align*}
 \|u_b\|_{W^{2-1/q,q}(\partial\Omega)}
 \lesssim 
 \|u_b\|_{W^{2,q}(\partial\Omega)} 
 \lesssim 
 \|u_b\|_{C^{2,\alpha}(\partial\Omega)}
 \lesssim\delta.
\end{align*}
Applying the interior Stokes estimates 
\cite[Theorems IV.4.1 and IV.5.1]{Galdi-Book-2011} on $G_{j+1}$, we obtain 
\begin{align}\label{LNZA.10}
 \|u\|_{W^{2,q}(G_{j+1})}
 +\|p\|_{W^{1,q}(G_{j+1})}
 \lesssim&\,
 \|u\cdot\nabla u\|_{L^q(G_j)}
 +\|u\|_{W^{1,q}(G_j)}
 +\|p\|_{L^q(G_j)}
 +\|u_b\|_{W^{2-1/q,q}(\partial\Omega)}\nonumber\\
  \lesssim&\,
 \|u\cdot\nabla u\|_{L^q(G_j)}
 +\|u\|_{W^{1,q}(G_j)}
 +\|p\|_{L^q(G_j)}+\delta,
\end{align}
for $j=0,1,2,3$.

\underline{\it Step 1. $W^{1,\infty}$-estimate}: From \eqref{LNZA.3}, one has
\begin{align*}
 \|u\|_{L^6(G_0)}
 +\|\nabla u\|_{L^2(G_0)}
 +\|p\|_{L^2(G_0)}
 \lesssim\delta.
\end{align*}
Then, by boundedness of $G_0$ and H\"older's inequality, we obtain
\begin{align*}
 \|u\cdot\nabla u\|_{L^{3/2}(G_0)}
 \lesssim &\,
 \|u\|_{L^6(G_0)}
 \|\nabla u\|_{L^2(G_0)}
 \lesssim\delta^2,\\
 \|u\|_{W^{1,3/2}(G_0)}
 +\|p\|_{L^{3/2}(G_0)}
 \lesssim&\,
 \|u\|_{L^6(G_0)}
 +\|\nabla u\|_{L^2(G_0)}
 +\|p\|_{L^2(G_0)}
 \lesssim\delta.
\end{align*}
Substituting these bounds into \eqref{LNZA.10} with $q=3/2$ gives
\begin{align*}
 \|u\|_{W^{2,3/2}(G_1)}
 +\|p\|_{W^{1,3/2}(G_1)}
 \lesssim\delta.
\end{align*}
Thanks to  the embedding
\begin{align*}
 W^{2,3/2}(G_1)
 \hookrightarrow W^{1,3}(G_1)\hookrightarrow W^{1,12/5}(G_1)
 \hookrightarrow L^{12}(G_1),\quad
 W^{1,3/2}(G_1)
  \hookrightarrow L^3(G_1),
\end{align*}
we get
\begin{align*}
 \|u\|_{L^{12}(G_1)}
 +\|\nabla u\|_{L^3(G_1)}
 +\|p\|_{L^3(G_1)} \lesssim
 \|u\|_{W^{2,3/2}(G_1)}
 +\|p\|_{W^{1,3/2}(G_1)}
 \lesssim\delta.
\end{align*}

Now we use boundedness of $G_1$ and H\"older's inequality again to deduce that
\begin{align*}
 \|u\cdot\nabla u\|_{L^{12/5}(G_1)}
 \lesssim&\,
 \|u\|_{L^{12}(G_1)}
 \|\nabla u\|_{L^3(G_1)}
 \lesssim\delta^2,\\
 \|u\|_{W^{1,12/5}(G_1)}
 +\|p\|_{L^{12/5}(G_1)}
 \lesssim&\,
 \|u\|_{L^{12}(G_1)}
 +\|\nabla u\|_{L^3(G_1)}
 +\|p\|_{L^3(G_1)}
 \lesssim\delta.
\end{align*}
Using the Stokes estimates \eqref{LNZA.10} again (with $q=12/5$) gives
\begin{align*}
 \|u\|_{W^{2,12/5}(G_2)}
 +\|p\|_{W^{1,12/5}(G_2)}
 \lesssim&\,\delta,\\
 \|u\|_{L^\infty(G_2)}
 +\|\nabla u\|_{L^{12}(G_2)}
 +\|p\|_{L^{12}(G_2)}
 \lesssim&\,\delta,
\end{align*}
where we used $W^{1,12/5}(G_1)\hookrightarrow L^{12}(G_1)$ and Morrey's inequality (see \cite[Section 5.6]{Evans-Book}).

Since
\begin{align*}
 \|u\cdot\nabla u\|_{L^{12}(G_2)}
 \lesssim&
 \|u\|_{L^\infty(G_2)}
 \|\nabla u\|_{L^{12}(G_2)}
 \lesssim\delta^2,\\
 \|u\|_{W^{1,12}(G_2)}
 +\|p\|_{L^{12}(G_2)}
 \lesssim&\,
 \|u\|_{L^\infty(G_2)}
 +\|\nabla u\|_{L^{12}(G_2)}
 +\|p\|_{L^{12}(G_2)}
 \lesssim\delta,
\end{align*}
we use the Stokes estimate \eqref{LNZA.10} with $q=12$ to obtain
\begin{align}\label{LNZA.11}
 \|u\|_{W^{2,12}(G_3)}
 +\|p\|_{W^{1,12}(G_3)}
 &\lesssim\delta,\nonumber\\
 \|u\|_{L^\infty(G_3)}
 +\|\nabla u\|_{L^\infty(G_3)}
 +\|p\|_{L^\infty(G_3)}
 &\lesssim\delta,
\end{align}
where we used the embedding $W^{1,12}(G_{3})\hookrightarrow C^{0,3/4}(G_{3})\hookrightarrow L^\infty(G_{3})$.

\underline{\it Step 2. $C^{1,\alpha}$-estimate:} Fix
$q>\max\big\{12,\frac{3}{1-\alpha}\big\}$ with $1-\frac3q>\alpha.$ Then using \eqref{LNZA.11}, we obtain
 \begin{align*}
 \|u\cdot\nabla u\|_{L^q(G_3)}
 \lesssim&\,
 |G_3|^{\frac{1}{q}}
 \|u\|_{L^\infty(G_3)}
 \|\nabla u\|_{L^\infty(G_3)}
 \lesssim \delta^2,\\
 \|u\|_{W^{1,q}(G_3)}
 +\|p\|_{L^q(G_3)}
 \lesssim&\,
 |G_3|^{\frac{1}{q}}
 \big(
 \|u\|_{L^\infty(G_3)}
 +\|\nabla u\|_{L^\infty(G_3)}
 +\|p\|_{L^\infty(G_3)}
 \big)
 \lesssim \delta.
\end{align*}
Applying the Stokes estimate \eqref{LNZA.10} again,
we obtain
\begin{align*}
 \|u\|_{W^{2,q}(G_4)}
 +\|p\|_{W^{1,q}(G_4)}
 &\lesssim \delta.
 \end{align*}
Combining this with Morrey's inequality yields
\begin{align}
 \|u\|_{C^{1,\alpha}(\overline G_4)}
 +\|p\|_{C^{0,\alpha}(\overline G_4)}\nonumber
 &\lesssim\delta.
\end{align}

\underline{\it Step 3. $C^{2,\alpha}$-estimate:} Choose $\eta\in C_c^\infty(B_{16R/5})$ satisfying
\begin{align*}
 0\le\eta\le1, \quad \text{and}\quad
  \eta=1\quad\text{on}\,\, B_{3R}.
\end{align*}
Since $G_4=\Omega^c\cap B_{16R/5}$, we have
\begin{equation}\label{LNZA.12} \left\{
\begin{aligned}
 &-\mathfrak v\Delta(\eta u)+\nabla(\eta p)
 =\tilde{F}
 \qquad\text{in}\,\,G_4,\\
 &\nabla\cdot(\eta u)
 =\nabla\eta\cdot u
 \qquad\text{in}\,\,G_4,\\
 &(\eta u)|_{\partial\Omega}
 =u_b,
 \qquad
 (\eta u)|_{\partial B_{16R/5}}=0,
\end{aligned}\right.
\end{equation}
where $\tilde{F}=-\eta(u\cdot\nabla u)
 -2\mathfrak v\sum_{k=1}^3
       (\partial_k\eta)\partial_k u-\mathfrak v(\Delta\eta)u+p\nabla\eta.$
Moreover, it holds that
\begin{align*}
 \int_{G_4}\nabla\eta\cdot u\,  {\rm d}x
 =
 \int_{\partial G_4}\eta u\cdot n\,{\rm d}S
 =0.
\end{align*}
By a straightforward computation, we deduce that
 \begin{align*}
\|\tilde{F}\|_{C^{0,\alpha}(\overline G_4)}&+
  \|\nabla\eta\cdot u\|_{C^{1,\alpha}(\overline G_4)}
 +\|(\eta u)|_{\partial G_4}\|
       _{C^{2,\alpha}(\partial G_4)} \\
       &\lesssim
 \|u\|_{C^{1,\alpha}(\overline G_4)}(1+ \|u\|_{C^{1,\alpha}(\overline G_4)})+ \|p\|_{C^{0,\alpha}(\overline G_4)}
 +\|u_b\|_{C^{2,\alpha}(\partial\Omega)}
 \lesssim\delta.
\end{align*}
Then applying the Schauder estimate 
\cite[Theorem IV.7.1 and Remark IV.7.1]{Galdi-Book-2011} to the Stokes equation \eqref{LNZA.12}, we obtain the following $C^{2,\alpha}$ bounds on $(\eta u,\eta p)$:
\begin{align*}
 &\|\eta u\|_{C^{2,\alpha}(\overline G_4)}
 +\inf_{c^*\in\mathbb R}
   \|\eta p-c^*\|_{C^{1,\alpha}(\overline G_4)}\nonumber\\
&\quad \lesssim 
\|\tilde{F}\|_{C^{0,\alpha}(\overline G_4)}+
  \|\nabla\eta\cdot u\|_{C^{1,\alpha}(\overline G_4)}
 +\|(\eta u)|_{\partial G_4}\|
       _{C^{2,\alpha}(\partial G_4)} \lesssim \delta.
\end{align*}

Note that $\eta=1$ on $G_5=\Omega^c\cap B_{3R}$.  For any
$c^*\in\mathbb R$, it holds that
\begin{align*}
 \|p\|_{C^{1,\alpha}(\overline G_5)}
\lesssim &\,
 \|p\|_{L^\infty(G_5)}
 +\|\nabla p\|_{C^{0,\alpha}(\overline G_5)}\\
 =&\,
 \|p\|_{L^\infty(G_5)}
 +\|\nabla(\eta p-c^*)\|
       _{C^{0,\alpha}(\overline G_5)}\\
 \lesssim&\,
 \|p\|_{L^\infty(G_5)}
 +\|\eta p-c^*\|_{C^{1,\alpha}(\overline G_4)}.
\end{align*}
 Taking the infimum over  $c^*\in\mathbb R$, we obtain that
\begin{align}\nonumber
  \|u\|_{C^{2,\alpha}(\overline{\Omega^c\cap B_{3R}})}
 +\|p\|_{C^{1,\alpha}(\overline{\Omega^c\cap B_{3R}})}
 \lesssim&\,
 \|\eta u\|_{C^{2,\alpha}(\overline G_4)}
 +\inf_{c^*\in\mathbb R}
   \|\eta p-c^*\|_{C^{1,\alpha}(\overline G_4)}
 +\|p\|_{L^\infty(G_5)}
 \nonumber\\
 \lesssim&\,
  \delta
 +\|p\|_{C^{0,\alpha}(\overline G_4)}
 \lesssim \delta.\nonumber
\end{align}
The proof of Lemma \ref{LZA1} is therefore complete.\qed

\bigskip 

\noindent\textbf{Acknowledgements.}
The research of Z. Zhang was supported by the Early Career Scheme (No. 25303523) of the Hong Kong Research Grants Council and Research Center for Nonlinear Analysis (No. P0046121), HK PolyU.

\vspace{2mm}

\noindent\textbf{AI-use disclosure.} The authors declare that no AI model has been used in the paper.

\vspace{2mm}

\noindent\textbf{Conflict of interest.} The authors declare no conflicts of interest.

\vspace{2mm}

\noindent\textbf{Data availability statement.}
No dataset was generated or analyzed during the current study.

\bibliographystyle{plain}

\begin{thebibliography}{aaa}

%\bibitem{AGZ-CPDE-2025} 
%H. Abidi,  G. Gui, P. Zhang: Global refined Fujita-Kato solution of 3-D inhomogeneous incompressible Navier-Stokes equations with large density,
%{\it Comm. Partial Differential Equations} {\bf 50 (6)} (2025)  841--873.

\bibitem{AF-CJM-1978} R. Adams, and J. Fournier:
Real interpolation of Sobolev spaces on subdomains of $\mathbb R^n$,
{\it Canadian J. Math.} {\bf 30 (1)} (1978)  190--214.


\bibitem{AEMN-2010} L. Arkeryd, R. Esposito, R. Marra, and A. Nouri: Stability for Rayleigh-Benard convective solutions of
the Boltzmann equation, {\it Arch. Ration. Mech. Anal.} {\bf 198}  (2010) 125--187.

%\bibitem{LN-AFCTM-2000} L. Arkeryd and A. Nouri:
%$L^1$ solutions to the stationary Boltzmann equation in a slab,
%{\it Ann. Fac. Sci. Toulouse Math. (6)} {\bf 9 (3)} (2000) 375--413.

\bibitem{AN-JSP-2006} L. Arkeryd and A. Nouri: 
On a Taylor-Couette type bifurcation for the stationary nonlinear Boltzmann equation,
{\it J. Stat. Phys.} {\bf 124 (2--4)} (2006) 401--443.

%\bibitem{BGL-JSP-1991} C. Bardos,  F. Golse, D. Levermore:
%Fluid dynamic limits of kinetic equations. I. Formal derivations.
%{\it J. Statist. Phys.} {\bf 63 (1--2)} (1991).
\bibitem{BCD2011} H. Bahouri, J.-Y. Chemin, and R. Danchin: {\it Fourier Analysis and Nonlinear Partial Differential Equations}, Grundlehren der mathematischen Wissenschaften, Vol. 343, Springer, 2011.

\bibitem{BGL-CPAM-1993} C. Bardos,  F. Golse and  D. Levermore: 
Fluid dynamic limits of kinetic equations. II. Convergence proofs for the Boltzmann equation,
{\it Comm. Pure Appl. Math.} {\bf 46 (5)} (1993)  667--753.

\bibitem{BU-M3AS-1991} C. Bardos and  S. Ukai:  
The classical incompressible Navier-Stokes limit of the Boltzmann equation,
{\it Math. Models Methods Appl. Sci.} {\bf 1 (2)} (1991)  235--257.

%\bibitem{BM-KRM-2008} A. V. Bobylev, E. Mossberg, 
%On some properties of linear and linearized Boltzmann collision operators for hard spheres,
%{\it Kinet. Relat. Models} {\bf 1 (4)} (2008)  521--555.


\bibitem{Bergh-Book-1976} J. Bergh and J. L\"{o}fstr\"{o}m:  
{\it Interpolation spaces. An introduction.}
Springer-Verlag, Berlin-New York, 1976. 

\bibitem{BM-ACTA-1995} W. Borchers and T. Miyakawa: On stability of exterior stationary Navier-Stokes flows, {\it Acta Math.}  {\bf 174 (2)} (1995) 311--382.


%\bibitem{CIP-Book-1994} C. Cercignani,  R. Illner,  M. Pulvirenti,  
%{\it The mathematical theory of dilute gases}, Springer,
%Berlin (1994).
\bibitem{CGT} K. Carrapatoso, I. Gallagher and I. Tristani: The Navier-Stokes limit of kinetic equations for low regularity data,{\it Tunis. J. Math.} {\bf 8 (3)} (2026) 497--538.

\bibitem{CDH} I-Kun Chen, C. H. Hsia, and D. Kawagoe:
On the existence and regularity of weakly nonlinear stationary Boltzmann equations: a Fredholm alternative approach, {\it J. Differential Equations} {\bf 484} (2026)  Paper No. 114775.

\bibitem{DEL-CPAM-1989}  
A. De Masi, R. Esposito and  J. L. Lebowitz: 
Incompressible Navier-Stokes and Euler limits of the Boltzmann equation,
{\it Comm. Pure Appl. Math.} {\bf 42 (8)} (1989)  1189--1214.

\bibitem{DYZ}
H. Dong, T. Yang and M. Zhong: Exterior problem of the linear Vlasov-Poisson-Boltzmann system, {\it SIAM J. Math. Anal.} {\bf 51 (3)} (2019)  1792--1823.

\bibitem{DHWZ}
R. Duan, F. Huang, Y. Wang and Z. Zhang:
Effect of soft interaction and non-isothermal boundary upon long-time dynamics of rarefied gas, {\it Arch. Ration. Mech. Anal.} {\bf 234} (2019) 925-1006.


%\bibitem{DL-ann Math-1989} R. J. DiPerna, P.-L. Lions, 
%On the Cauchy problem for Boltzmann equations: global existence and weak stability,
%{\it Ann. of Math. (2)} {\bf 130 (2)} (1989)  321--366.

\bibitem{EGKM-2013-CMP}  
R. Esposito,  Y. Guo,  C. Kim and R. Marra: 
Non-isothermal boundary in the Boltzmann theory and Fourier law,
{\it  Comm. Math. Phys.} {\bf 323 (1)} (2013)  177--239.

\bibitem{EGKM-2018-AnnPDE} R. Esposito,  Y. Guo,  C. Kim and R. Marra: 
Stationary solutions to the Boltzmann equation in the hydrodynamic limit,
{\it Ann. PDE} {\bf 4 (1)} (2018)  Paper No. 1.


 
\bibitem{EGM-2018-CMP}
R. Esposito,  Y. Guo and R. Marra: 
Hydrodynamic limit of a kinetic gas flow past an obstacle,
{\it Comm. Math. Phys.} {\bf 364 (2)} (2018)  765--823.

\bibitem{EGMW-CPAM} R. Esposito, Y. Guo, R. Marra, and L. Wu: Ghost effect from Boltzmann theory, {\it Comm. Pure Appl. Math.}  {\bf 79 (3)} (2026) 558--675.


\bibitem{ELM-CMP-1994} R. Esposito,  J. L.  Lebowitz and R. Marra: 
Hydrodynamic limit of the stationary Boltzmann equation in a slab,
{\it Comm. Math. Phys.} {\bf 160 (1)} (1994)  49--80.

%\bibitem{ELM-JSP-1995} R. Esposito,  J. L.  Lebowitz and  R. Marra:  
%The Navier-Stokes limit of stationary solutions of the nonlinear Boltzmann equation,
%{\it J. Statist. Phys.} {\bf 78} (1995)  389--412.


%\bibitem{EM-JSP-2020} R. Esposito and R. Marra, Stationary non equilibrium states in kinetic theory, {\it J. Stat. Phys.} {\bf 180} (2020), 773--809.


\bibitem{Evans-Book} L. C. Evans:  
{\it Partial differential equations} 
American Mathematical Society, Providence, RI, 1998.


\bibitem{F} R. Finn: On the exterior stationary problem for the Navier-Stokes equations, and associated perturbation problems, {\it Arch. Ration. Mech. Anal.} {\bf 19} (1965) 363--406.

\bibitem{Fu} M. Fujii: Ill-Posedness of the Two-Dimensional Stationary Navier-Stokes Equations on the Whole Plane. {\it Ann. PDE} {\bf 10 (1)} (2024) Paper No. 10.

\bibitem{Galdi-Book-2011} G.-P. Galdi:  
{\it An introduction to the mathematical theory of the Navier-Stokes equations}, Second edition,
  Springer, New York, 2011.  
  
  
  
\bibitem{GT} I. Gallagher and I. Tristani: On the convergence of smooth solutions from Boltzmann to Navier-Stokes, {\it Ann. Henri Lebesgue} {\bf 3} (2020) 561--614.
 
\bibitem{GS-IM-2004} F. Golse and  L. Saint-Raymond: 
The Navier-Stokes limit of the Boltzmann equation for bounded collision kernels,
{\it Invent. Math.} {\bf 155 (1)} (2004)  81--161.
 
\bibitem{Grafakos-250} L. Grafakos:  {\it Classical Fourier Analysis,} GTM 249,
New York: Springer, 2014.


\bibitem{Gy-CPAM-2006} Y. Guo:  
Boltzmann diffusive limit beyond the Navier-Stokes approximation,
{\it Comm. Pure Appl. Math.} {\bf 59 (5)} (2006)  626--687.

\bibitem{Gy-2010-ARMA} Y. Guo: 
Decay and continuity of the Boltzmann equation in bounded domains,
{\it Arch. Ration. Mech. Anal.} {\bf 197 (3)} (2010)  713--809.

\bibitem{GJJ-2010-CPAM} Y. Guo, J. Jang and N. Jiang, Acoustic limit for the Boltzmann equation in optimal scaling, {\it Comm. Pure Appl. Math.} {\bf 63 (3)} (2010) 337--361.

\bibitem{GJ-2024} Y. Guo and J. Jung: Diffusive expansion of the Boltzmann equation for the flow past an obstacle, arXiv:2410.22503.

\bibitem{GW-ARMA-2017} Y. Guo and L. Wu, Geometric correction in diffusive limit of neutron transport equation in 2D convex domains, {\it Arch. Ration. Mech. Anal.} {\bf 226 (1)} (2017)  321--403.



\bibitem{HW} M. Hillairet and P. Wittwer: On the existence of solutions to the planar exterior Navier-Stokes system, {\it J. Differential Equations} {\bf 255 (10)}  (2013) 2996--3019.

\bibitem{H2018} T. Hishida: {\it Stationary Navier-Stokes Flow in Exterior Domains and Landau Solutions, in Handbook of Mathematical Analysis in Mechanics of Viscous Fluids}, Y. Giga and A. Novotny (eds.), Springer, Cham, 2018.
%\bibitem{GS-JMPA-2009} F. Golse,  L. Saint-Raymond, 
%The incompressible Navier--Stokes limit of the Boltzmann equation for hard cutoff potentials,
%{\it J. Math. Pures Appl. (9)} {\bf 91 (5)} (2009) 508--552.


\bibitem{JK-2021} J. Jang and C. Kim:  Incompressible Euler limit from Boltzmann equation with diffuse boundary condition for analytic data, {\it Ann. PDE} {\bf 7 (2)} (2021) Paper No. 22.

\bibitem{JM-CPAM-2017} N. Jiang and  N. Masmoudi: 
Boundary layers and incompressible Navier-Stokes-Fourier limit of the Boltzmann equation in bounded domain I,
{\it Comm. Pure Appl. Math.} {\bf 70 (1)} (2017)  90--171.

\bibitem{JJ2025} J. Jung: Global diffusive expansion of Boltzmann equation in exterior domain, {\it SIAM J. Math. Anal.} {\bf  57 (2)}   (2025)  1781--1831.

\bibitem{KKS-2019} K. Kaneko, H. Kozono and S. Shimizu: Stationary solution to the Navier-Stokes equations in the scaling invariant Besov space and its regularity, {\it Indiana Univ. Math. J.} {\bf 68 (3)} (2019)  857--880.

\bibitem{KMT-CPDE-2012} K. Kang, H. Miura and  T.-P. Tsai:  
Asymptotics of small exterior Navier-Stokes flows with non-decaying boundary data,
{\it Comm. Partial Differential Equations} {\bf 37 (10)} (2012)   1717--1753.



\bibitem{KL} C. Kim and  J. La: Vorticity convergence from Boltzmann to 2D incompressible Euler equations below Yudovich class, {\it SIAM J. Math. Anal.} {\bf 56} (2024)  3144--3202.

\bibitem{KLe} C. Kim and D. Lee: H\"older regularity of the Boltzmann past an obstacle, {\it Comm. Pure Appl. Math.} {\bf 77 (4)} (2024) 2331--2386.


\bibitem{KN1} C. Kim and T. Nguyen: Asymptotics of Helmholtz-Kirchhoff Point-Vortices in the Phase Space, {\it Comm. Math. Phys.} {\bf 406 (4)} (2025) Paper No. 90. 

\bibitem{KN2} C. Kim and T. Nguyen: Validity of Prandtl's boundary layer from the Boltzmann theory, arXiv:2410.16160.


\bibitem{KS-2011} A. Korolev and V. \v{S}ve\'rak. On the large-distance asymptotics of steady state solutions of the Navier-Stokes equations in 3D exterior domains, {\it Ann. Inst. H. Poinca\'re C Anal. Non Li\'neaire} {\bf 28 (2)} (2011)  303--313.

\bibitem{HY-Math ann-1998} H. Kozono and M. Yamazaki: 
Exterior problem for the stationary Navier-Stokes equations in the Lorentz space,
{\it Math. Ann.} {\bf 310 (2)} (1998)  279--305.





\bibitem{L-Book-1969} O. Ladyzhenskaya:  {\it Mathematical Theory of Viscous Incompressible Flow}, Gordon and Breach, Philadelphia, 1969.

\bibitem{Leoni-Book-2009} G. Leoni: {\it A First Course in Sobolev Space}, AMS Graduate Student in Mathematics, 2009.

\bibitem{L1933} J. Leray: Etude de diverses \'equations int\'egrales non lin\'eaires et de quelques prob\`emes que pose l'hydrodynamique, {\it J. Math. Pures Appl.} {\bf 12} (1933)  1--82.


\bibitem{LM1-2021}
P.-L. Lions and N. Masmoudi: From the Boltzmann equations to the equations of incompressible fluid mechanics. I, {\it Arch. Ration. Mech. Anal.} {\bf 158 (3)} (2001)  173--193.
 
\bibitem{LM2-2021} 
 P.-L. Lions and N. Masmoudi: From the Boltzmann equations to the equations of incompressible fluid mechanics. II, {\it Arch. Ration. Mech. Anal.} {\bf 158 (3)} (2001)  195--211.

\bibitem{Mae2017}
Y. Maekawa: On stability of steady circular flows in a two-dimensional exterior disk, {\it Arch. Ration. Mech. Anal.} {\bf 225 (1)} (2017)  287--374.

\bibitem{MT2023}
Y. Maekawa and H. Tsurumi: Existence of the stationary Navier-Stokes flow in $\mathbb{R}^2$ around a radial flow, {\it J. Differential Equations} \textbf{350} (2023)  202--227.

\bibitem{M-Book-1993} N. Maslova: {\it Nonlinear Evolution Equations}, World Scientific, Singapore, 1993.

\bibitem{MS-CPAM-2003}
N. Masmoudi and L. Saint-Raymond: 
From the Boltzmann equation to the Stokes-Fourier system in a bounded domain,
{\it Comm. Pure Appl. Math.} {\bf 56 (9)} (2003)  1263--1293.


%\bibitem{Or-DMJ-1963} R. O'Neil: 
%Convolution operators and $L^{p,q}$ spaces,
%{\it Duke Math. J.} {\bf 30} (1963)  129--142.


%\bibitem{S-2011} V. \v{S}vrer\'ak: On Landau's solution of the Navier-Stokes equations. {\it J. Math. Sci.} {\bf 179}, 208--228. 

\bibitem{UA-ARMA-1983} S. Ukai and  K. Asano: 
Steady solutions of the Boltzmann equation for a gas flow past an obstacle. I. Existence,
{\it Arch. Rational Mech. Anal.} {\bf 84 (3)} (1983) 249--291.


\bibitem{UA-PRIMS-1986}  S. Ukai and K. Asano: 
Steady solutions of the Boltzmann equation for a gas flow past an obstacle. II. Stability,
{\it Publ. Res. Inst. Math. Sci.} {\bf 22 (6)} (1986)  1035--1062.

\bibitem{UY} S. Ukai and T. Yang: Mathematical Theory of Boltzmann equation, Lecture Notes Series, No. 8, Liu Bie Ju Center for Mathematical Sciences, City University of Hong Kong, 2006.


\bibitem{UYZ-DCDS-2009}S. Ukai, T. Yang and  H. Zhao: 
Stationary solutions to the exterior problems for the Boltzmann equation. I. Existence,
{\it Discrete Contin. Dyn. Syst.} {\bf 23 (1--2)} (2009) 495--520.

\bibitem{UYZ-CPAA-2009} S. Ukai, T. Yang and  H. Zhao:
Exterior problem of Boltzmann equation with temperature difference,
{\it Commun. Pure Appl. Anal.} {\bf 8 (1)} (2009)  473--491.

\bibitem{W} L. Wu: Boundary layer of the Boltzmann equation in 2-dimensional convex domains, {\it Anal. PDE} {\bf 14 (5)} (2021) 1363--1428.

\bibitem{Y} S.-H. Yu: Hydrodynamic limits with shock waves of the Boltzmann equation, {\it Comm. Pure Appl. Math.} {\bf 58 (3)} (2005) 409--443.

\end{thebibliography}

\end{document}